\documentclass[10pt]{article}
\makeatletter

\usepackage{enumitem}
\usepackage{lineno}

\usepackage{xcolor}
\usepackage{booktabs}
\usepackage{graphicx}
\usepackage{subcaption}
\usepackage{float}
\usepackage{amssymb,amsmath,amsthm,bm}
\usepackage{mathrsfs}
\usepackage{graphicx,epstopdf}
\usepackage[margin=1.0in]{geometry}
\usepackage{float}
\usepackage{lscape,nameref}
\usepackage{multirow}
\allowdisplaybreaks
\modulolinenumbers[5]
\newcommand{\singlespacing}{\let\CS=\@currsize\renewcommand{\baselinestretch}{1}\tiny\CS}
\newcommand{\oneandahalfspacing}{\let\CS=\@currsize\renewcommand{\baselinestretch}{1.25}\tiny\CS}
\newcommand{\doublespacing}{\let\CS=\@currsize\renewcommand{\baselinestretch}{1.35}\tiny\CS}

\newtheorem{proposition}{Proposition}[section]
\newtheorem{remark}{Remark}[section]

\newtheorem{theorem}{Theorem}[section]

\newtheorem{corollary}{Corollary}[section]
\newtheorem{definition}{Definition}[section]

\newtheorem{rule-def}[theorem]{Rule}

\begin{document}
\newcommand{\la}{\lambda}
\newcommand{\si}{\sigma}
\newcommand{\te}{\theta}
\newcommand{\ol}{1-\lambda}
\newcommand{\be}{\begin{equation}}
\newcommand{\ee}{\end{equation}}
\newcommand{\bea}{\begin{eqnarray}}
\newcommand{\eea}{\end{eqnarray}}
\newcommand{\nn}{\nonumber}
\newcommand{\mc}{\multicolumn}
\newcommand{\bee}{\begin{eqnarray*}}
\newcommand{\eee}{\end{eqnarray*}}
\newcommand{\lb}{\label}
\newcommand{\D}{${\bf{D~}}$}
\newcommand{\C}{${\bf{C~}}$}
\newcommand{\nii}{\noindent}
\newcommand{\ii}{\indent}
\newcommand{\0}{${\bf 0}$}
\newcommand{\bpi}{\mbox{\boldmath$\pi$}}
\newcommand{\w}{\omega}
\newcommand{\bw}{\mbox{\boldmath$\omega$}}
\newcommand{\bet}{\mbox{\boldmath$\beta$}}
\newcommand{\al}{\mbox{\boldmath$\alpha$}}
\newcommand{\n}{\mbox{\boldmath$\nu$}}
\doublespacing
\title{ A Wald-type test statistic for testing queueing model based on minimum density power divergence}

\noindent \author{Sitaram Barik$^{\mbox{1}}$\thanks{Corresponding
		author's Tel. +91-9735722589.  \newline E-mail
		addresses:  sitarambarik1994@gmail.com (S. Barik);
		 }		
	\\
	$^{\mbox{1}}${\it Department of Mathematical Sciences, Indian Institute of Science Education and Research, Mohali}\\
	{\it Sector 81, SAS Nagar, Manauli, Mohali - 140306, Punjab, India}\\
}

\maketitle
\begin{abstract}
	In real-life scenarios, we often encounter infinite-buffer queueing systems where clients arrive randomly (following a Poisson process) and are served by signal server.
	In this paper, we aim to estimate the arrival rate, service rate and traffic intensity of such an $M/M/1$ queueing system, when the arrival rate and service rate contain the outlier or contaminated value. Also, we discussed the Wald-test statistics of the arrival rate, service rate and most impotently the traffic intensity. Then, we discussed the influence function of the minimum density power divergence estimator (MDPDE) and the Wald-test statistics corresponding to arrival rate service rate and plot the MDPDE of the estimating function. Also, we discussed the level and power of the influence function under the null and contagious alternative. Lastly, we verified the result using the Monte Carlo simulation and the managerial side of this model as an application in hospital blood collection. 
\\
{\it Keywords:} $M/M/1$ queue; Minimum density power divergence estimation; Robust estimation; Wald-type testing; Influence function; Level and power; Contiguous alternatives; Managerial application.
\end{abstract}
\section{Introduction}
In many practical service systems, such as call centers, healthcare facilities, telecommunication networks and manufacturing systems. The queueing process is naturally observed at service completion epochs. Consider an $M/M/1$ queue in which customers arrive according to a Poisson process with arrival rate $\lambda$, and service times are independent and exponentially distributed with service rate $\mu$. During the service period of the $k-$th customer, the number of customers arriving into the system is recorded. Let $X_k$ denote the number of arrivals during the $k-$th service period, and let $S_k$ denote the corresponding service time, for $k=1,2,\ldots, n$. Thus, the observed data consist of the independent and identically distributed pairs $(X_1,S_1), (X_2,S_2)\ldots, (X_n,S_n)$.
Thus, the joint probability mass--density function of the random pair $(X,S)$ is given by (see, Ross \cite{ross2019introduction})
\begin{equation}
	f_{\lambda,\mu}(x,s)
	=
	\frac{(\lambda s)^x}{x!}e^{-\lambda s}\,\mu e^{-\mu s},
	\qquad x=0,1,2,\ldots,\; s>0,  \label{ro1} 
\end{equation}
where $\lambda>0$ and $\mu>0$ denote the arrival and service rates, respectively. 
\noindent Let $\boldsymbol{m}:\boldsymbol{\Theta}\rightarrow\boldsymbol{\mathbb{{R}}}^r$ be a continuously differentiable vector-valued function, where $r\leq2$, and let $\boldsymbol{m}_0\in\boldsymbol{\mathbb{R}}^r$ be a specified vector of constants. We consider testing the general hypothesis

$$H_0:\; \boldsymbol{m}(\boldsymbol\theta)=\boldsymbol m_0,$$

against the alternative

$$H_1:\; \boldsymbol m(\boldsymbol\theta)\neq \boldsymbol m_0,$$

where $\boldsymbol\theta=(\lambda,\mu)^T$ denotes the vector of unknown arrival and service rates.
\section{Minimum density power divergence estimator for the $M/M/1$ queue}\lb{id2}

Let $x_1,x_2,\ldots,x_n$ and $s_1,s_2,\ldots,s_n$ denote the observed values of the random variables $X_1,X_2,\ldots,X_n$ and $S_1,S_2,\ldots,S_n$, respectively. Then, the likelihood function based on the joint probability mass--density function of the observations is given by
\begin{equation}
{\mathcal{L}}(\boldsymbol\theta)
=
\prod_{i=1}^{n}
f_{\lambda,\mu}(x_i,s_i)
=
\prod_{i=1}^{n}
\frac{(\lambda s_i)^{x_i}}{x_i!}
e^{-\lambda s_i}
\mu e^{-\mu s_i},   \label{ro2}
\end{equation} 
where $\boldsymbol\theta=(\lambda,\mu)^T$. The maximum likelihood estimator (MLE) of $\boldsymbol\theta$, denoted by $\widehat{\boldsymbol\theta}_{\rm MLE}$, is obtained by maximizing the likelihood function, or equivalently, by minimizing the negative log-likelihood function over the parameter space

$$\boldsymbol\Theta
=
\left\{
(\lambda,\mu):
0<\lambda<\mu<\infty
\right\}.$$

\noindent We consider the empirical distribution of the observed sample

$$(X_1,S_1),(X_2,S_2),\ldots,(X_n,S_n),$$
\noindent where $(X_i,S_i)$ are independent and identically distributed random pairs taking values in $\mathbb{N}_0\times(0,\infty)$. The empirical distribution $P_n$ is defined by
\[
P_n(\boldsymbol A)
=
\frac{1}{n}
\sum_{i=1}^{n}
I\!\left\{
(X_i,S_i)\in\boldsymbol A
\right\},
\qquad
\boldsymbol A\subseteq \mathbb{N}_0\times(0,\infty),
\]
where $I(\cdot)$ denotes the indicator function. The Kullback--Leibler (KL) divergence between the empirical distribution $P_n$ and the model distribution $P_{\boldsymbol\theta}$, with joint probability mass--density function $f_{\boldsymbol\theta}(x,s)$, is defined by
\begin{equation} 
D_{\mathrm{KL}}(P_n,f_{\boldsymbol\theta})
=
\sum_{x=0}^{\infty}
\int_{0}^{\infty}
\log\left(
\frac{dP_n(x,s)}
{f_{\boldsymbol\theta}(x,s)}
\right)
\,dP_n(x,s),  \label{ro3}
\end{equation}

\noindent where $\boldsymbol \theta=(\lambda,\mu)^T$.
Using the definition of the empirical distribution and after straightforward algebraic simplification, the above expression can be written as
\begin{equation}
D_{\mathrm{KL}}(P_n,P_{\boldsymbol\theta})
=
C
-
\frac{1}{n}\log \mathcal{L}(\boldsymbol\theta), \label{ro4}
\end{equation}
where $C$ is a constant independent of the parameter $\boldsymbol\theta$, and $\mathcal{L}( \boldsymbol\theta )$ denotes the likelihood function, which is given by equation (\ref{ro2}). Consequently, minimizing the KL divergence is equivalent to maximizing the likelihood function. Therefore, the MLE of $\boldsymbol\theta   $ can be defined by 
\begin{equation}
	\widehat{\boldsymbol\theta }= \arg\min_{\boldsymbol\theta  \in \boldsymbol\theta } D_{KL}(P_n,f_{\boldsymbol\theta }) \label{ro5}
\end{equation} 
Based on (\ref{ro5}), any divergence measure between the empirical distribution $P_n$ and the model distribution $f_{\boldsymbol\theta }$ can be used to define a minimum divergence estimator of the parameter $\boldsymbol\theta =(\lambda,\mu)^T$. In this paper, we adopt the density power divergence (DPD) introduced by Basu et al.~\cite{basu1998robust}, as the corresponding minimum density power divergence estimator (MDPDE) provides an attractive balance between robustness and efficiency. Its robustness and asymptotic properties have been extensively studied in the literature; see, for example, Basu et al.~\cite{basu1998robust}, Basu et al.~\cite{basu2011statistical}, and Ghosh et al.~\cite{ghosh2014robustness, ghosh2016influence}.
The density power divergence (DPD) between the empirical distribution $P_n$ and the model with joint probability mass--density function $f_{\boldsymbol\theta }(x,s)$ is defined by
\begin{equation}
	d_{\alpha}(P_n, f_{\boldsymbol\theta} (x,s))=\sum_{x=0}^{\infty}\int_{0}^{\infty}f_{\boldsymbol\theta }^{1+\alpha}(x,s)ds-\left(1+\frac{1}{\alpha}\right)\sum_{x=0}^{\infty}\int_{0}^{\infty}P_n(x_i,s_i)f_{\boldsymbol\theta} ^{\alpha}(x,s)ds+\frac{1}{\alpha}\sum_{x=0}^{\infty}\int_{0}^{\infty}P^{1+\alpha}_n(x_i,s_i)ds. \label{ro6}
\end{equation}
For $\alpha>0$, the estimating equation is given by (\ref{ro6}). In the limiting case as $\alpha \to 0$, equation (\ref{ro6}) reduces to
\begin{equation*}
	d_0(P_n, f_{\boldsymbol\theta} (x,s))=\lim_{\alpha\to 0}d_{\alpha}(P_n, f_{\boldsymbol\theta} (x,s))=D_{KL}(P_n, f_{\boldsymbol\theta} (x,s)).
\end{equation*} 
Using equations (\ref{ro5}) and (\ref{ro6}), we define the minimum density power divergence estimator as follows.
\begin{definition}
The minimum density power divergence estimator (MDPDE) of the parameter $\boldsymbol\theta $ is defined by
\begin{equation*}
	\widehat{\boldsymbol\theta }_{\alpha}
	=
	\arg\min_{\boldsymbol\theta  \in \boldsymbol\Theta }
	d_{\alpha}(P_n,f_{\boldsymbol\theta }(x,s)),
\end{equation*}
where $d_{\alpha}(P_n,f_{\boldsymbol\theta })$ denotes the density power divergence between the empirical distribution $P_n$ and the model density $f_{\boldsymbol\theta }$.
\end{definition}
 \noindent Thus, the objective function associated with the density power divergence (DPD) is given by
 \begin{equation}
 	H_n(\boldsymbol\theta )
 	=
 	\sum_{x=0}^{\infty}\int_{0}^{\infty}
 	f_{\boldsymbol\theta} (x,s)^{1+\alpha}\,ds
 	-
 	\left(1+\frac{1}{\alpha}\right)
 	\frac{1}{n}
 	\sum_{i=1}^{n}
 	f_{\boldsymbol\theta}^{\alpha}(X_i,S_i).  \label{ro7}
 \end{equation}
Now, differentiating equation (\ref{ro7}) with respect to $\lambda$ and $\mu$, where $\boldsymbol\theta=(\lambda,\mu)$, and after some algebraic simplification, we obtain
\begin{equation}
	\sum_{x=0}^{\infty}\int_{0}^{\infty}\left(\frac{x}{\lambda}-s\right)
	f_{\boldsymbol\theta}^{1+\alpha}(x,s)\,ds
	-
	\frac{1}{n}\sum_{i=1}^{n}
	\left(\frac{x_i}{\lambda}-s_i\right)
	f_{\boldsymbol\theta}^{\alpha}(x_i,s_i)
	=0,
	\label{ro8}
\end{equation}

and

\begin{equation}
	\sum_{x=0}^{\infty}\int_{0}^{\infty}\left(\frac{1}{\mu}-s\right)
	f_{\boldsymbol\theta}^{1+\alpha}(x,s)\,ds
	-
	\frac{1}{n}\sum_{i=1}^{n}
	\left(\frac{1}{\mu}-s_i\right)
	f_{\boldsymbol\theta}^{\alpha}(x_i,s_i)
	=0.
	\label{ro9}
\end{equation}

\noindent Combining equations (\ref{ro8}) and (\ref{ro9}), we obtain the estimating equation for $\alpha>0$
\begin{equation}
	\sum_{x=0}^{\infty}\int_{0}^{\infty}
\boldsymbol 	U_{\boldsymbol\theta}(x,s)\,
	f_{\boldsymbol\theta}^{1+\alpha}(x,s)\,ds
	-
	\frac{1}{n}\sum_{i=1}^{n}
\boldsymbol	U_{\boldsymbol\theta}(x_i,s_i)\,
	f_{\boldsymbol\theta}^{\alpha}(x_i,s_i)
	=0, \label{ro10}
\end{equation}
where

$$\boldsymbol U_{\boldsymbol\theta}(x,s)
=
\left(
\frac{x}{\lambda}-s,\,
\frac{1}{\mu}-s
\right)^{T}.$$

That means the equation (\ref{ro10}) can be written as in the form of 
\begin{equation}
\frac{1}{n}\sum_{i=0}^{n}\boldsymbol\Psi_\alpha(X_i,S_i;\boldsymbol\theta)=0, \label{Nro11}
\end{equation}
where, $\boldsymbol\Psi_\alpha(X_i,S_i;\boldsymbol\theta)=\boldsymbol\xi_\alpha-\boldsymbol U_\theta(x_i,s_i)f_{\boldsymbol\theta}^\alpha(X_i,S_i)$ and $\boldsymbol\xi_\alpha= 	\sum_{x=0}^{\infty}\int_{0}^{\infty}
\boldsymbol U_{\boldsymbol\theta}(x,s)\,
f_{\boldsymbol\theta}^{1+\alpha}(x,s)\,ds$.
If, we consider $\alpha=0$ in equation (\ref{ro10})  we get the estimating equations for the MLE as 

\begin{equation}
	\frac{1}{n}\sum_{i=1}^{n}
	\boldsymbol U_{\boldsymbol \theta}(x_i,s_i)
	=0, \label{ro11}
\end{equation}
    \begin{theorem}
    	The minimum density power divergence estimator of the parameter $\boldsymbol \theta=(\lambda, \mu)$ and $\widehat{\boldsymbol \theta}=(\widehat{\lambda}, \widehat{\mu})$ is obtained by solving the system of equations in (\ref{ro10}).
    \end{theorem}
  \begin{proof}
  The proof is the same as that of Basu et al.~\cite{ghosh2016influence}.
  \end{proof}  
\noindent To establish the consistency of the minimum density power divergence estimator $\boldsymbol{ \widehat{\theta}}$, we make the following assumptions. 

   \begin{enumerate}[label=(A\arabic*)]
   	\item The parameter space $\boldsymbol \Theta=[\lambda_L,\lambda_U]\times[\mu_L,\mu_U]$ is compact, where
   	$0<\lambda_L<\lambda_U<\infty$ and
   	$0<\mu_L<\mu_U<\infty$.
   	
   	\item The model is identifiable; that is, if
   	$f_{\boldsymbol \theta_1}(x,s)=f_{\boldsymbol \theta_2}(x,s)$ for all $(x,s)$, then
   	$\boldsymbol \theta_1=\boldsymbol \theta_2$. That means $\lambda_1=\lambda_2$ and $\mu_1=\mu_2$.
   	
   	\item For every fixed $(x,s)$, the joint probability mass--density function
   	$f_{\boldsymbol \theta}(x,s)$ is continuous in
   	$\boldsymbol \theta=(\lambda,\mu)$.
   	
   	\item There exists an integrable envelope function $M(x,s)$ such that
   	\[
   	f_{\boldsymbol \theta}^{\alpha}(x,s)\le M(x,s),
   	\qquad \forall\,\boldsymbol \theta=(\lambda,\mu)\in\boldsymbol \Theta.
   	\]
   \end{enumerate}
   
   \begin{theorem}\label{th2}
   	Let $\{(X_i,S_i)\}_{i=1}^{n}$ be an independent and identically distributed sample from the joint probability mass--density function
   	$f_{\boldsymbol \theta}(x,s)$, where $X_i$ denotes the number of arrivals during the $i$-th service period and $S_i$ denotes the corresponding service time. Let
   	$\widehat{\boldsymbol \theta}=(\widehat{\lambda},\widehat{\mu})$ be the minimum density power divergence estimator of the true parameter
   	$\boldsymbol \theta=(\lambda,\mu)$. Under assumptions (A1)--(A4), the estimator
   	$\widehat{\boldsymbol \theta}$ is consistent; that is,
   	\[
   	\widehat{\boldsymbol \theta}\xrightarrow{p}\boldsymbol \theta,
   	\qquad \text{as } n\to\infty.
   	\]
   \end{theorem}
 
    \begin{proof}
    	Let the true parameter be denoted by $\boldsymbol \theta_0=(\lambda_0,\mu_0),$ and suppose that
    $ (X_i,S_i)\stackrel{\text{i.i.d.}}{\sim}f_{\boldsymbol \theta_0}(x,s),
    	\qquad i=1,\ldots,n.$
    Recall that the empirical objective function associated with the minimum density power divergence estimator is given by equation (\ref{ro7}), which is given below
    \begin{equation}
    	H_n(\boldsymbol \theta)
    =
    \sum_{x=0}^{\infty}\int_0^\infty
    f_{\boldsymbol \theta}^{\,1+\alpha}(x,s)\,ds
    -
    \left(1+\frac1\alpha\right)
    \frac1n
    \sum_{i=1}^{n}
    f_{\boldsymbol \theta}^{\,\alpha}(X_i,S_i),  \label{ron1}
    \end{equation}

    	where $\boldsymbol\theta=(\lambda,\mu)\in\boldsymbol\Theta$. Let us define the corresponding population objective function by
    	\[
    	H(\boldsymbol \theta)
    	=
    	E_{\boldsymbol \theta_0}
    	\left[
    	H_n(\boldsymbol \theta)
    	\right].
    	\]
Since the observations are generated from the true empirical  distribution $f_{\boldsymbol \theta_0}=P_n(x,s)$.

    	\begin{equation}
    		H(\boldsymbol \theta)
    		=
    		\sum_{x=0}^{\infty}
    		\int_0^\infty
    		f_{\boldsymbol \theta}^{\,1+\alpha}(x,s)\,ds   
    		-
    		\left(1+\frac1\alpha\right)
    		\sum_{x=0}^{\infty}
    		\int_0^\infty
    		f_{\boldsymbol \theta}^{\,\alpha}(x,s)
    		f_{\boldsymbol \theta_0}(x,s)\,ds. \label{ro12}
    	\end{equation}
    	\\
    By adding the constant $\frac1\alpha
    	\sum_{x=0}^{\infty}
    	\int_0^\infty
    	f_{\boldsymbol \theta_0}^{\,1+\alpha}(x,s)\,ds,$ to equation (\ref{ro12}) and applying (\ref{ro6}), we obtain
    	\begin{equation}
    	H(\theta)
    	=
    	d_{\alpha}
    	\left(
    	f_{\boldsymbol \theta_0},
    	f_{\boldsymbol \theta}
    	\right)
    	+
    	C,  \label{ro13}
    	\end{equation}
    	where $C=
    	\frac1\alpha
    	\sum_{x=0}^{\infty}
    	\int_0^\infty
    	f_{\boldsymbol \theta_0}^{\,1+\alpha}(x,s)\,ds$ is a constant independent of $\boldsymbol\theta$. By Theorem 1 of Basu et al.~\cite{basu1998robust}, the density power divergence satisfies $d_{\alpha}(f_{\boldsymbol \theta_0},f_{\boldsymbol \theta})\geq 0$, with equality if and only if $f_{\boldsymbol \theta_0}=f_{\boldsymbol \theta}$. Therefore, $H(\boldsymbol \theta)$ achieves its unique minimum when
    	$d_{\alpha}(f_{\boldsymbol \theta_0},f_{\boldsymbol \theta})=0$. By the identifiability assumption (A2), it follows that
    	
    	\[
    	f_{\boldsymbol \theta}=f_{\boldsymbol \theta_0}
    	\quad\Longrightarrow\quad
    	\boldsymbol \theta=\boldsymbol \theta_0.
    	\]
    	It remains to show that $\boldsymbol \theta_0$ is the unique minimizer of $H(\boldsymbol \theta)$.
    	Hence, $H(\boldsymbol \theta)$ attains its unique minimum at $\boldsymbol \theta_0$. Combining equations (\ref{ron1}) and (\ref{ro12}), we obtain

    	\begin{equation}
    		H_n(\boldsymbol \theta)-H(\boldsymbol \theta)
    		=
    		-\left(1+\frac1\alpha\right)
    		\left[
    		\frac1n
    		\sum_{i=1}^{n}
    		f_{\boldsymbol \theta}^{\,\alpha}(X_i,S_i)
    		-
    		E_{\boldsymbol \theta_0}
    		\left\{
    		f_{\boldsymbol \theta}^{\,\alpha}(X,S)
    		\right\}
    		\right]. \label{ro15}
    	\end{equation}
    Therefore, by taking the supremum over $\boldsymbol \theta\in\boldsymbol \Theta$ on both sides of (\ref{ro15}), we obtain 
    	
    	\[
    	\sup_{\boldsymbol \theta\in\boldsymbol \Theta}
    	|H_n(\boldsymbol \theta)-H(\boldsymbol \theta)|
    	=
    	\left(1+\frac1\alpha\right)
    	\sup_{\boldsymbol \theta\in\boldsymbol \Theta}
    	\left|
    	\frac1n
    	\sum_{i=1}^{n}
    	f_{\boldsymbol \theta}^{\,\alpha}(X_i,S_i)
    	-
    	E_{\boldsymbol \theta_0}
    	\left\{
    	f_{\boldsymbol \theta}^{\,\alpha}(X,S)
    	\right\}
    	\right|.
    	\]
    	
    \noindent	By assumptions (A1), (A3), and (A4), the parameter space $\boldsymbol \Theta$ is compact,
    	$f_{\boldsymbol \theta}^{\alpha}(x,s)$ is continuous in $\theta$ for every fixed $(x,s)$,
    	and the class
    	
    	\[
    	\mathcal H
    	=
    	\left\{
    	f_{\boldsymbol \theta}^{\,\alpha}:\boldsymbol \theta\in\boldsymbol \Theta
    	\right\}
    	\]
    	is dominated by the integrable envelope function $M(x,s)$.
    	Hence, $\mathcal H$ is a Glivenko--Cantelli class. Therefore, by the Uniform Law
    	of Large Numbers (van der Vaart, \cite{van2000asymptotic} Theorem 19.4),
    	
    	\[
    	\sup_{\boldsymbol \theta\in\boldsymbol \Theta}
    	|H_n(\boldsymbol \theta)-H(\boldsymbol \theta)|
    	\xrightarrow{p}
    	0.
    	\]
    	
 \noindent Thus, $H_n(\boldsymbol \theta)$ converges uniformly in probability to the deterministic
    	function $H(\boldsymbol \theta)$.
    Finally, since the parameter space $\boldsymbol \Theta$ is compact by assumption (A1), $H(\boldsymbol\theta)$ has the unique minimizer $\boldsymbol \theta_0$, and $H_n(\boldsymbol \theta)$ converges uniformly in probability to $H(\boldsymbol \theta)$, Wald's consistency theorem (van der Vaart, \cite{van2000asymptotic} Theorem 5.7) implies that
    \[
    \widehat{\boldsymbol \theta}
    =
    \arg\min_{\boldsymbol \theta\in\boldsymbol \Theta} H_n(\boldsymbol \theta)
    \xrightarrow{p}
    \boldsymbol \theta_0.
    \]

  \noindent Equivalently,
    	
    $
    \widehat{\boldsymbol \theta}\xrightarrow{p}\boldsymbol \theta,
    \qquad \text{as } n\to\infty.$
    
    \noindent	Hence, the minimum density power divergence estimator is consistent.
    \end{proof}
 
  \noindent To establish the asymptotic normality of the minimum density power divergence estimator, we impose the following regularity conditions.
  
  \begin{enumerate}[label=(B\arabic*)]
  	\item The joint probability mass--density function $f_{\boldsymbol\theta }(x,s)$ is twice continuously differentiable with respect to $\boldsymbol\theta $.
  	
  	\item Differentiation under the summation and integral signs is valid.
  	
  	\item The matrix
  	\[
  \boldsymbol	J_{\alpha}(\boldsymbol\theta )
  	=
  	E_{\boldsymbol\theta  }\!\left[
  	-\frac{\partial}{\partial\boldsymbol\theta ^{T}}
  	\boldsymbol\Psi_{\alpha}(X,S;\boldsymbol\theta )
  	\right]
  	\]
  	exists and is non-singular.
  	
  	\item
  	\[
  	E_{\boldsymbol\theta }
  	\left[
  	\|\boldsymbol\Psi_{\alpha}(X,S;\boldsymbol\theta )\|^{2}
  	\right]
  	<\infty.
  	\]
  \end{enumerate}

  \begin{proposition}
  	Let $(X,S)$ be a random vector with the joint probability mass-density function $f_{\lambda,\mu}(x,s)
  	=
  	\frac{(\lambda s)^x}{x!}e^{-\lambda s}\,\mu e^{-\mu s},
  	\qquad
  	x=0,1,2,\ldots,\; s>0,$
  	corresponding to the $M/M/1$ queueing model, where
  	$\boldsymbol\theta =(\lambda,\mu)^T$. For $\alpha\ge0$, let $	\boldsymbol\Psi_{\alpha}(X,S;\boldsymbol\theta )
  	=
  	\boldsymbol{\xi}_{\alpha}(\boldsymbol\theta )
  	-
  	\boldsymbol U_{\boldsymbol\theta }(X,S)f_{\boldsymbol\theta }^{\alpha}(X,S),$ where $\boldsymbol{\xi}_{\alpha}(\boldsymbol\theta )
  	=
  	E_{\boldsymbol\theta }
  	\!\left[
  	\boldsymbol U_{\boldsymbol\theta }(X,S)
  	f_{\boldsymbol\theta }^{\alpha}(X,S)
  	\right].$
 Further, define $\boldsymbol Q_{\alpha}(\boldsymbol\theta )
 =
 E_{\boldsymbol\theta }
 \!\left[
\boldsymbol U_{\boldsymbol\theta }(X,S)
 \boldsymbol U_{\boldsymbol\theta }^{T}(X,S)
 f_{\boldsymbol\theta }^{2\alpha}(X,S)
 \right], $ and $ K_{\alpha}(\boldsymbol\theta )
 =
 E_{\boldsymbol\theta }
 \!\left[
\boldsymbol \Psi_{\alpha}(X,S;\boldsymbol\theta )
\boldsymbol \Psi_{\alpha}^{T}(X,S;\boldsymbol\theta )
 \right]
 =
\boldsymbol Q_{\alpha}(\boldsymbol\theta )
 -
 \boldsymbol{\xi}_{\alpha}(\boldsymbol\theta )
 \boldsymbol{\xi}_{\alpha}^{T}(\boldsymbol\theta ).$ Then the entries of the matrices
  	$Q_{\alpha}(\boldsymbol\theta )$ and $K_{\alpha}(\boldsymbol\theta )$, together with the vector
  	$\boldsymbol{\xi}_{\alpha}(\boldsymbol\theta )$, admit explicit closed-form expressions. In particular,
  	\[
  \boldsymbol	Q_{\alpha}(\boldsymbol\theta )
  	=
  	\begin{pmatrix}
  		Q_{11} & Q_{12}\\
  		Q_{21} & Q_{22}
  	\end{pmatrix},
  	\qquad
  	\boldsymbol{\xi}_{\alpha}(\boldsymbol\theta )
  	=
  	\begin{pmatrix}
  		\xi_{1}\\
  		\xi_{2}
  	\end{pmatrix},
  	\qquad
  \boldsymbol	K_{\alpha}(\boldsymbol\theta )
  	=
  	\begin{pmatrix}
  		K_{11} & K_{12}\\
  		K_{21} & K_{22}
  	\end{pmatrix},
  	\]
  	where the explicit expressions for $Q_{ij}$, $\xi_i$, and $K_{ij}$ are given below.
  	
  \end{proposition}
 
 \begin{proof}
 	From the definition,
 	\[
 \boldsymbol	K_{\alpha}(\boldsymbol\theta )
 	=
 	E_{\boldsymbol\theta }\!\left[
 	\boldsymbol\Psi_{\alpha}(X,S;\boldsymbol\theta )
 	\boldsymbol \Psi_{\alpha}^{T}(X,S;\boldsymbol\theta )
 	\right]
 	=
 \boldsymbol	Q_{\alpha}(\boldsymbol\theta )
 	-
 	\boldsymbol{\xi}_{\alpha}(\boldsymbol\theta )
 	\boldsymbol{\xi}_{\alpha}^{T}(\boldsymbol\theta ),
 	\]
 	where
 	\[
 \boldsymbol	Q_{\alpha}(\boldsymbol\theta )
 	=
 	E_{\boldsymbol\theta }\!\left[
 	\boldsymbol U_{\boldsymbol\theta }(X,S)
 	\boldsymbol U_{\boldsymbol\theta }^{T}(X,S)
 	f_{\boldsymbol\theta }^{2\alpha}(X,S)
 	\right]
 	\]
 	and
 	\[
 	\boldsymbol{\xi}_{\alpha}(\boldsymbol\theta )
 	=
 	E_{\boldsymbol\theta }\!\left[
 \boldsymbol	U_{\boldsymbol\theta }(X,S)
 	f_{\boldsymbol\theta }^{\alpha}(X,S)
 	\right]=(\xi_{1}, \xi_{2})^{T}.
 	\]
 	
 	Substituting the score vector
 	\[
 	\boldsymbol U_{\boldsymbol\theta }(x,s)
 	=
 	\left(
 	\frac{x}{\lambda}-s,\,
 	\frac{1}{\mu}-s
 	\right)^T
 	\]
 	and the joint probability mass-density function
 	\[
 	f_{\boldsymbol\theta }(x,s)
 	=
 	\frac{(\lambda s)^x}{x!}e^{-\lambda s}\mu e^{-\mu s},
 	\]
 	the entries of $ \boldsymbol Q_{\alpha}(\boldsymbol\theta )$ and
 	$\boldsymbol{\xi}_{\alpha}(\boldsymbol\theta )$ reduce to sums of Gamma integrals of the form
 	\[
 	\int_{0}^{\infty}
 	s^{m}e^{-cs}\,ds
 	=
 	\frac{\Gamma(m+1)}{c^{m+1}},
 	\qquad c>0.
 	\]
 	Evaluating these integrals yields the explicit expressions for
 	$Q_{11}$, $Q_{12}(=Q_{21})$, $Q_{22}$,
 	$\xi_{1}$, and $\xi_{2}$.
 	Finally, the entries of $\boldsymbol K_{\alpha}(\boldsymbol\theta )$ follow directly from $\boldsymbol K_{\alpha}(\boldsymbol\theta )
 	=
 	\boldsymbol Q_{\alpha}(\boldsymbol\theta )
 	-
 	\boldsymbol{\xi}_{\alpha}(\boldsymbol\theta )
 	\boldsymbol{\xi}_{\alpha}^{T}(\boldsymbol\theta ),$	namely,
 $	K_{11}=Q_{11}-\xi_1^2,\qquad
 	K_{12}=Q_{12}-\xi_1\xi_2=K_{21},\qquad
 	K_{22}=Q_{22}-\xi_2^2.$ The closed form of $Q_{11}, Q_{12}, Q_{21}, Q_{22}$ is given below 
 	\begin{align*}
 	 Q_{11}
 =&
 	\sum_{x=0}^{\infty}
 	\frac{\lambda^{(2\alpha+1)x}\mu^{2\alpha+1}}
 	{(x!)^{2\alpha+1}}
 	\left[
 	\frac{\lambda^{-2}x^2\,\Gamma\!\left((2\alpha+1)x+1\right)}
 	{c^{(2\alpha+1)x+1}}
 	-
 	\frac{2\lambda^{-1}x\,\Gamma\!\left((2\alpha+1)x+2\right)}
 	{c^{(2\alpha+1)x+2}}
 	+
 	\frac{\Gamma\!\left((2\alpha+1)x+3\right)}
 	{c^{(2\alpha+1)x+3}}
 	\right],\\
 	 Q_{12} =&
 	\sum_{x=0}^{\infty}
 	\frac{\lambda^{(2\alpha+1)x}\mu^{2\alpha+1}}
 	{(x!)^{2\alpha+1}}
 	\left[
 	\frac{x\,\Gamma\!\left((2\alpha+1)x+1\right)}
 	{\lambda \mu c^{(2\alpha+1)x+1}}
 	-\left(\frac{x}{\lambda}+\frac{1}{\mu}\right) 
 	\frac{\Gamma\!\left((2\alpha+1)x+2\right)}
 	{ c^{(2\alpha+1)x+2}}
 	+
 	\frac{\Gamma\!\left((2\alpha+1)x+3\right)}
 	{c^{(2\alpha+1)x+3}}
 	\right] = Q_{21}.\\
 	 Q_{22}
 	=&
 	\sum_{x=0}^{\infty}
 	\frac{\lambda^{(2\alpha+1)x}\mu^{2\alpha+1}}
 	{(x!)^{2\alpha+1}}
 	\left[
 	\frac{\Gamma\!\left((2\alpha+1)x+1\right)}
 	{\mu^{2}c^{(2\alpha+1)x+1}}
 	-
 	\frac{2\Gamma\!\left((2\alpha+1)x+2\right)}
 	{\mu c^{(2\alpha+1)x+2}}
 	+
 	\frac{\Gamma\!\left((2\alpha+1)x+3\right)}
 	{c^{(2\alpha+1)x+3}}
 	\right], c= (2\alpha+1)(\lambda+\mu) \\ 	
 	 \xi_{1}
 	=&
 	\sum_{x=0}^{\infty}
 	\frac{\lambda^{(1+\alpha)x}\mu^{1+\alpha}}
 	{(x!)^{1+\alpha}}
 	\left[
 	\frac{x\,\Gamma\!\left((1+\alpha)x+1\right)}
 	{\lambda d^{(1+\alpha)x+1}}
 	-
 	\frac{\Gamma\!\left((1+\alpha)x+2\right)}
 	{d^{(1+\alpha)x+2}}
 	\right],\\
 	 \xi_{2}
 	=&
 	\sum_{x=0}^{\infty}
 	\frac{\lambda^{(1+\alpha)x}\mu^{1+\alpha}}
 	{(x!)^{1+\alpha}}
 	\left[
 	\frac{\,\Gamma\!\left((1+\alpha)x+1\right)}
 	{\mu d^{(1+\alpha)x+1}}
 	-
 	\frac{\Gamma\!\left((1+\alpha)x+2\right)}
 	{d^{(1+\alpha)x+2}}
 	\right], d=(\alpha+1)(\lambda+\mu)
 	\end{align*}
 	
 	This completes the proof.
 \end{proof}
  \begin{proposition}
  Under the assumptions of Proposition$1$, the sensitivity matrix $\boldsymbol J_{\alpha}(\boldsymbol\theta )
  =
  E_{\boldsymbol\theta }
  \left[
  -
  \frac{\partial}{\partial\boldsymbol\theta ^{T}}
  \boldsymbol\Psi_{\alpha}(X,S;\boldsymbol\theta )
  \right]
  =
  E_{\boldsymbol\theta }
  \left[
 \boldsymbol U_{\boldsymbol\theta }(X,S)
 \boldsymbol U_{\boldsymbol\theta }^{T}(X,S)
  f_{\boldsymbol\theta }^{\alpha}(X,S)
  \right]$. The entries of the matrix $\boldsymbol J_{\alpha}(\boldsymbol\theta )$, namely
  $J_{11}$, $J_{12}=J_{21}$, and $J_{22}$,
  are given explicitly below. 
  \end{proposition}
  
  \begin{proof}
  By definition,
 \begin{equation}
 \boldsymbol J_{\alpha}(\boldsymbol\theta )
 =
 E_{\boldsymbol\theta }\!\left[
 -\frac{\partial}{\partial\boldsymbol\theta ^{T}}
 \boldsymbol\Psi_{\alpha}(X,S;\boldsymbol\theta )
 \right]
 =
 E_{\boldsymbol\theta }\!\left[
 \boldsymbol U_{\boldsymbol\theta }(X,S)
\boldsymbol U_{\boldsymbol\theta }^{T}(X,S)
 f_{\boldsymbol\theta }^{\alpha}(X,S)
 \right]. \label{ro17}
 \end{equation}
 Since
 \[
 \boldsymbol{\Psi}_{\alpha}(X,S;\boldsymbol{\theta })
 =
 \mathbf{U}_{\boldsymbol\theta }(X,S)
 f_{\boldsymbol\theta }^\alpha(X,S)
 -\boldsymbol{\xi}_{\alpha}(\boldsymbol{\theta }),
 \]
 we obtain
 \[
 \begin{aligned}
 \boldsymbol	J_{\alpha}(\boldsymbol{\theta})
 	={}&-E_{\boldsymbol{\theta}}\left[
 	\frac{\partial\mathbf{U}_{\boldsymbol{\theta}}}{\partial\boldsymbol{\theta}^{T}}
 	f_{\boldsymbol{\theta}}^\alpha
 	+\alpha\mathbf{U}_{\boldsymbol{\theta}}
 	\mathbf{U}_{\boldsymbol{\theta}}^{T}
 	f_{\boldsymbol{\theta}}^\alpha
 	\right]
 +\frac{\partial\boldsymbol{\xi}_{\alpha}(\boldsymbol{\theta})}
 	{\partial\boldsymbol{\theta}^{T}}.
 \end{aligned}
 \]
 Furthermore, differentiating
 \[
 \boldsymbol{\xi}_{\alpha}(\boldsymbol{\theta})
 =
\sum_{x=0}^{\infty} \int_{0}^{\infty} \mathbf{U}_{\boldsymbol{\theta}}(s)
 f_{\boldsymbol{\theta}}^{1+\alpha}(s)\,ds
 \]
 gives
 \[
 \begin{aligned}
 	\frac{\partial\boldsymbol{\xi}_{\alpha}(\boldsymbol{\theta})}
 	{\partial\boldsymbol{\theta}^{T}}
 	={}&E_{\boldsymbol{\theta}}\left[
 	\frac{\partial\mathbf{U}_{\boldsymbol{\theta}}}
 	{\partial\boldsymbol{\theta}^{T}}
 	f_{\boldsymbol{\theta}}^\alpha
 	\right]
 	+(1+\alpha)E_{\boldsymbol{\theta}}\left[
 	\mathbf{U}_{\boldsymbol{\theta}}
 	\mathbf{U}_{\boldsymbol{\theta}}^{T}
 	f_{\boldsymbol{\theta}}^\alpha
 	\right],
 \end{aligned}
 \]
 where differentiation under the integral and summation is assumed to be valid. Substituting this expression into \(\boldsymbol J_{\alpha}(\boldsymbol{\theta})\), we obtain
 \[
 \begin{aligned}
 \boldsymbol	J_{\alpha}(\boldsymbol{\theta})
 	&=(1+\alpha-\alpha)
 	E_{\boldsymbol{\theta}}\left[
 	\mathbf{U}_{\boldsymbol{\theta}}
 	\mathbf{U}_{\boldsymbol{\theta}}^{T}
 	f_{\boldsymbol{\theta}}^\alpha
 	\right]\\
 	&=E_{\boldsymbol{\theta}}\left[
 	\mathbf{U}_{\boldsymbol{\theta}}(X,S)
 	\mathbf{U}_{\boldsymbol{\theta}}^{T}(X,S)
 	f_{\boldsymbol{\theta}}^\alpha(X,S)
 	\right].
 \end{aligned}
 \]
 
  Substituting $\boldsymbol U_{\theta}(x,s)
  =
  \left(
  \frac{x}{\lambda}-s,\,
  \frac{1}{\mu}-s
  \right)^{T}$ and $f_{\boldsymbol\theta}(x,s)
  =
  \frac{(\lambda s)^x}{x!}e^{-\lambda s}\mu e^{-\mu s}, $ in equation (\ref{ro17}), we obtain the
  the entries of $\boldsymbol J_{\alpha}(\boldsymbol\theta)=\begin{pmatrix}
  	J_{11} &
  	J_{12}

  	\\[3mm]
  	J_{21} &
  	J_{22}
  \end{pmatrix}$  are obtained by evaluating the corresponding expectations. 
  The explicit expressions for $J_{11}$, $J_{12}=J_{21}$, and $J_{22}$ are given below
  \begin{align*}
   J_{11}
  =&
  \sum_{x=0}^{\infty}
  \frac{\lambda^{(\alpha+1)x}\mu^{\alpha+1}}
  {(x!)^{\alpha+1}}
  \left[
  \frac{x^{2}\,\Gamma\!\left((\alpha+1)x+1\right)}
  {\lambda^{2}d^{(\alpha+1)x+1}}
  -
  \frac{2 x\,\Gamma\!\left((\alpha+1)x+2\right)}
  {\lambda d^{(\alpha+1)x+2}}
  +
  \frac{\Gamma\!\left((\alpha+1)x+3\right)}
  {d^{(\alpha+1)x+3}}
  \right],\\
  J_{12}
  =&
  \sum_{x=0}^{\infty}
  \frac{\lambda^{(\alpha+1)x}\mu^{\alpha+1}}
  {(x!)^{\alpha+1}}
  \left[
  \frac{ x\,\Gamma\!\left((\alpha+1)x+1\right)}
  {\lambda\mu d^{(\alpha+1)x+1}}
  -\left(\frac{x}{\lambda}+\frac{1}{\mu}\right)
  \frac{\,\Gamma\!\left((\alpha+1)x+2\right)}
  {d^{(\alpha+1)x+2}}
  +
  \frac{\Gamma\!\left((\alpha+1)x+3\right)}
  {d^{(\alpha+1)x+3}}
  \right]=J_{21},\\
  J_{22}
  =&
  \sum_{x=0}^{\infty}
  \frac{\lambda^{(\alpha+1)x}\mu^{\alpha+1}}
  {(x!)^{\alpha+1}}
  \left[
  \frac{\,\Gamma\!\left((\alpha+1)x+1\right)}
  {\mu^{2} d^{(\alpha+1)x+1}}
  -
  \frac{2\,\Gamma\!\left((\alpha+1)x+2\right)}
  {\mu d^{(\alpha+1)x+2}}
  +
  \frac{\Gamma\!\left((\alpha+1)x+3\right)}
  {d^{(\alpha+1)x+3}}
  \right], d=(\alpha+1)(\lambda+\mu)
  \end{align*}
   This complete the proof.
  \end{proof}

  \begin{theorem}
  	Suppose that $\{(X_i,S_i)\}_{i=1}^{n}$ is an independent and identically distributed sample from the joint probability mass--density function $f_{\boldsymbol\theta}(x,s)$, and let $\widehat{\boldsymbol\theta}$ denote the minimum density power divergence estimator of the parameter $\boldsymbol\theta=(\lambda,\mu)^T$. Under assumptions \emph{(B1)--(B4)}, as $n\rightarrow\infty$,
  	\[
  	\sqrt{n}\,(\widehat{\boldsymbol\theta}-\boldsymbol\theta)
  	\xrightarrow{d}
  	N\!\left(
  	0,\,
  \boldsymbol	J_{\alpha}^{-1}(\boldsymbol\theta)
  \boldsymbol	K_{\alpha}(\boldsymbol\theta)
  \boldsymbol	J_{\alpha}^{-1}(\boldsymbol\theta)
  	\right),
  	\]
  	where
  	\[
  \boldsymbol	K_{\alpha}(\boldsymbol\theta)
  	=
  	E_{\boldsymbol\theta}
  	\left[
  \boldsymbol	\Psi_{\alpha}(X,S;\boldsymbol\theta)
  \boldsymbol	\Psi_{\alpha}^{T}(X,S;\boldsymbol\theta)
  	\right].
  	\]
  \end{theorem}
    
    \begin{proof}
    	The minimum density power divergence estimator (MDPDE)
    	$\widehat{\boldsymbol\theta}$ minimizes the empirical objective function
    	$H_n(\boldsymbol\theta)$. Differentiating $H_n(\boldsymbol\theta)$ with respect to
    	$\boldsymbol\theta$ gives the estimating equation
    	\[
    	\nabla_{\boldsymbol\theta}H_n(\widehat{\boldsymbol\theta})=0,
    	\]
    	or equivalently,
    	\[
    \boldsymbol	\Psi_n(\widehat{\boldsymbol\theta})
    	=
    	\frac1n\sum_{i=1}^{n}
    	\boldsymbol\Psi_{\alpha}(X_i,S_i;\widehat{\boldsymbol\theta})
    	=
    	0,
    	\]
    	where
    	\[
    	\boldsymbol\Psi_n(\boldsymbol\theta)
    	=
    	\frac1n
    	\sum_{i=1}^{n}
    	\boldsymbol\Psi_{\alpha}(X_i,S_i;\boldsymbol\theta).
    	\]
    	
    \noindent  	Since
    	$\widehat{\boldsymbol\theta}\xrightarrow{p}\boldsymbol\theta$
    	by Theorem~\ref{th2},
    	we expand
    	$\boldsymbol\Psi_n(\widehat{\boldsymbol\theta})$
    	about the true parameter
    	$\boldsymbol\theta$
    	using a first-order Taylor expansion:
    	\[
    	0
    	=
    	\boldsymbol\Psi_n(\boldsymbol\theta)
    	+
    	\frac{\partial\boldsymbol\Psi_n(\boldsymbol\theta)}
    	{\partial\boldsymbol\theta^{T}}
    	(\widehat{\boldsymbol\theta}-\boldsymbol\theta)
    	+
    	R_n,
    	\]
    	where the remainder satisfies
    	\[
    	R_n
    	=
    	o_p\!\left(
    	\|\widehat{\boldsymbol\theta}-\boldsymbol\theta\|
    	\right).
    	\]
    	
    	Hence,
    	\[
    	\sqrt{n}
    	(\widehat{\boldsymbol\theta}-\boldsymbol\theta)
    	=
    	-
    	\left(
    	\frac{\partial\boldsymbol\Psi_n(\boldsymbol\theta)}
    	{\partial\boldsymbol\theta^{T}}
    	\right)^{-1}
    	\sqrt{n}\,
    	\boldsymbol\Psi_n(\boldsymbol\theta)
    	+
    	o_p(1).
    	\]
    	
    	Now,
    	\[
    	\boldsymbol\Psi_n(\boldsymbol\theta)
    	=
    	\frac1n
    	\sum_{i=1}^{n}
    	\boldsymbol\Psi_{\alpha}(X_i,S_i;\boldsymbol\theta).
    	\]
    	Since
    	$\{(X_i,S_i)\}_{i=1}^{n}$
    	are independent and identically distributed,
    	the random vectors
    	$\boldsymbol\Psi_{\alpha}(X_i,S_i;\boldsymbol\theta)$
    	are also independent and identically distributed with
    	\[
    	E_{\boldsymbol\theta}
    	\!\left[
    	\boldsymbol\Psi_{\alpha}(X,S;\boldsymbol\theta)
    	\right]
    	=
    	0,
    	\]
    	and
    	\[
    	\boldsymbol K_{\alpha}(\theta)
    	=
    	E_{\theta}
    	\!\left[
    	\boldsymbol\Psi_{\alpha}(X,S;\boldsymbol\theta)
    	\boldsymbol\Psi_{\alpha}^{T}(X,S;\boldsymbol\theta)
    	\right].
    	\]
    	
  \noindent  	Therefore, by the multivariate Central Limit Theorem,
    	\[
    	\sqrt{n}\,
    \boldsymbol	\Psi_n(\boldsymbol\theta)
    	=
    	\frac1{\sqrt{n}}
    	\sum_{i=1}^{n}
    \boldsymbol	\Psi_{\alpha}(X_i,S_i;\boldsymbol\theta)
    	\xrightarrow{d}
    	N\!\left(
    	0,
    \boldsymbol	K_{\alpha}(\boldsymbol\theta)
    	\right).
    	\]
    	
 \noindent   	Further,
    	\[
    	\frac{\partial\boldsymbol\Psi_n(\boldsymbol\theta)}
    	{\partial\boldsymbol\theta^{T}}
    	=
    	\frac1n
    	\sum_{i=1}^{n}
    	\frac{\partial}
    	{\partial\boldsymbol\theta^{T}}
    	\boldsymbol\Psi_{\alpha}(X_i,S_i;\boldsymbol\theta).
    	\]
    \noindent	By the Law of Large Numbers,
    	\[
    	\frac{\partial\boldsymbol\Psi_n(\boldsymbol\theta)}
    	{\partial\boldsymbol\theta^{T}}
    	\xrightarrow{p}
    	E_{\boldsymbol\theta}
    	\left[
    	\frac{\partial}
    	{\partial\boldsymbol\theta^{T}}
    	\boldsymbol\Psi_{\alpha}(X,S;\boldsymbol\theta)
    	\right]
    	=
    	-
    \boldsymbol	J_{\alpha}(\boldsymbol\theta),
    	\]
  \noindent  	where
    	\[
    	\boldsymbol J_{\alpha}(\boldsymbol\theta)
    	=
    	E_{\boldsymbol\theta}
    	\left[
    	-
    	\frac{\partial}
    	{\partial\boldsymbol\theta^{T}}
    	\boldsymbol\Psi_{\alpha}(X,S;\boldsymbol\theta)
    	\right].
    	\]
    	
   \noindent 	Since
    	$\boldsymbol J_{\alpha}(\boldsymbol\theta)$
    	is nonsingular by assumption (B3),
    	the Continuous Mapping Theorem gives
    	\[
    	\left(
    	\frac{\partial\boldsymbol\Psi_n(\boldsymbol\theta)}
    	{\partial\boldsymbol\theta^{T}}
    	\right)^{-1}
    	\xrightarrow{p}
    	-
    \boldsymbol	J_{\alpha}^{-1}(\boldsymbol\theta).
    	\]
    	
  \noindent  	Finally, applying Slutsky's theorem,
    	\[
    	\sqrt{n}
    	(\widehat{\boldsymbol\theta}-\boldsymbol\theta)
    	\xrightarrow{d}
    	N
    	\!\left(
    	0,
    \boldsymbol	J_{\alpha}^{-1}(\boldsymbol\theta)
    	\boldsymbol K_{\alpha}(\boldsymbol\theta)
    	\boldsymbol J_{\alpha}^{-1}(\boldsymbol\theta)
    	\right)
    	\]
    		This completes the proof.
    
    \end{proof}
   
    \begin{remark}
   For $\alpha=0$, the MDPDE reduces to the maximum likelihood estimator (MLE). Indeed, since $f_{\boldsymbol\theta}^{0}(x,s)=1$ and, under the usual regularity conditions, \[ \boldsymbol\xi_0 = \sum_{x=0}^{\infty}\int_{0}^{\infty} \boldsymbol U_{\boldsymbol\theta}(x,s)f_{\boldsymbol\theta}(x,s)\,ds = E_{\boldsymbol\theta}\left[\boldsymbol U_{\boldsymbol\theta}(X,S)\right] =0 \]. 
   \noindent Thus, the estimating equation (\ref{ro10}) of the MDPDE reduces to $ \sum_{i=1}^{n}\boldsymbol U_{\boldsymbol\theta}(X_i,S_i)=0, $ which is the usual likelihood score equation (\ref{ro11}). Hence, $ \widehat{\boldsymbol\theta}_{0}=\widehat{\boldsymbol\theta}_{\mathrm{MLE}}.$ Moreover, at $\alpha=0$, the matrices $\boldsymbol J_{\alpha}$ and $\boldsymbol K_{\alpha}$ reduce to the Fisher information matrix $\boldsymbol I_F(\boldsymbol\theta_0)$, i.e., $\boldsymbol J_0=\boldsymbol K_0=\boldsymbol I_F(\boldsymbol\theta_0) $ for, more details see  Ghosh and Basu \cite{ghosh2014robustness}. Consequently, $ \boldsymbol J_0^{-1}\boldsymbol K_0 \boldsymbol J_0^{-1} = \boldsymbol I_F^{-1}(\boldsymbol\theta_0).$ Therefore, the asymptotic distribution of the MDPDE obtained above reduces, for $\alpha=0$, to the classical asymptotic distribution of the MLE: \[ \sqrt{n}\left(\widehat{\boldsymbol\theta}_{\mathrm{MLE}}-\boldsymbol\theta_0\right) \xrightarrow{d} N\left(0,\boldsymbol I_F^{-1}(\boldsymbol\theta_0)\right). \] Thus, the proposed MDPDE asymptotic theory contains the classical MLE result as a special case.
    \end{remark}
    \section{Wald-type inference for the $M/M/1$ queue}\label{Sec3}
    Based on the asymptotic distribution of the minimum density power divergence estimator (MDPDE) $\widehat{\boldsymbol\theta}_\alpha$ we develop a family of Wald-type test statistics for testing linear hypotheses concerning the parameter vector $\boldsymbol\theta=(\lambda, \mu)^T$. In particular , consider the null hypothesis 
    \begin{equation}
    H_0:\bm M^T{\boldsymbol\theta}_\alpha=\bm m,                  \label{ro18}
    \end{equation}
 against the alternative
 
 \begin{equation}
 H_1:\bm M^T{\bm{ \theta}}_\alpha \neq \bm m,   \label{ro20}
 \end{equation}
      
\noindent  where $\bm M$ is a $2\times r$ matrix of rank $r$ and $m\in \mathbb{R}^{r}$ is a specified vector and $\widehat{\boldsymbol\theta}_\alpha= (\widehat{\lambda}_\alpha, \widehat{\mu}_\alpha)$ denotes the estimate parameter vector.
    
    \begin{definition}\label{Df3.1}
    For each $\alpha \geq 0$, let $\widehat{\boldsymbol\theta}_\alpha$ denote the minimum power divergence estimator. The corresponding family of Wald-type test statistics for testing the null hypothesis specified in \eqref{ro18} is given by
    \end{definition}
    \begin{align}
    W_{n, \alpha}= n(\bm M^T\widehat{\boldsymbol\theta}_\alpha-\bm m)^T\left( \bm  M^T \bm \Sigma_{\alpha} (\widehat{\boldsymbol \theta}_\alpha) \bm M\right)^{-1}(\bm M^T\widehat{\boldsymbol\theta}_\alpha-\bm m).  \label{ro19}
    \end{align}
    
  \noindent  In the particular case of $\alpha =0$ that is $\widehat{\boldsymbol\theta}_\alpha$ is the MLE of we get the classical Wald test statistic because in this case
    \begin{equation*}
    \boldsymbol	J_{\lambda=0}^{-1}(\boldsymbol\theta_0)\,
    \boldsymbol	K_{\lambda=0}(\boldsymbol\theta_0)\,
    \boldsymbol	J_{\lambda=0}^{-1}(\boldsymbol\theta_0)
    	=
    	I_F^{-1}(\boldsymbol\theta_0),
    \end{equation*} 
  where $I^{-1}_F(\boldsymbol\theta_0)$ denotes the Fisher information matrix.
  Consequently, $W_{n,0}$ reduces to the classical Wald test statistic.  \\

 \subsection{Test for arrival rate}   
    
  We now consider three practically relevant hypotheses for the
  $M/M/1$ queueing model, corresponding to the arrival rate, service rate and traffic intensity.   
    \begin{theorem}
    	Suppose that the null hypothesis $H_0$ in (\ref{ro18}) holds. Then,
    	as $n\to\infty$, the Wald-type test statistic $W^{(\lambda)}_{n,\alpha}$ for
    	testing the arrival rate, defined in (\ref{ro19}), satisfies
    	\[
    	W^{(\lambda)}_{n,\alpha}\xrightarrow{d}\chi_1^2.
    	\]
    	Thus, $W^{(\lambda)}_{n,\alpha}$ converges in distribution to a chi-square
    	random variable with one degree of freedom.
    \end{theorem}
    \begin{proof}
    Under $H_0:\lambda=\lambda_0$, we take $\boldsymbol M=(1,0)^T$ and $m=\lambda_0$, the corresponding Wald-type statistics become 
    
    $$ W_{n,\alpha}^{(\lambda)}
    =
    n
    \frac{
    	\left(\widehat {\lambda}_{\alpha}-\lambda_0\right)^2
    }{
    	\Sigma_{\alpha,11}
    	({\boldsymbol\theta}_{\alpha})
    }.
   $$
   
   We know that $ \sqrt{n}\left(\widehat{\boldsymbol\theta}_{\alpha}-\boldsymbol\theta_0\right)
    \xrightarrow{d}
    N_2\left(0,\boldsymbol\Sigma_{\alpha}(\boldsymbol\theta_0)\right)$. Thus $ \sqrt{n}\left(\widehat{\lambda}_{\alpha}-\lambda_0\right)
    \xrightarrow{d}
    N\left(0,\Sigma_{\alpha,11}(\boldsymbol\theta_0)\right).$
Hence
   
    $\frac{
    	\sqrt{n}\left(\widehat{\lambda}_{\alpha}-\lambda_0\right)
    }{
    	\sqrt{\Sigma_{\alpha,11}(\boldsymbol\theta_0)}
    }
    \xrightarrow{d}N(0,1).$  Since $ \Sigma_{\alpha,11}(\widehat{\boldsymbol\theta}_{\alpha})
    \xrightarrow{p}
    \Sigma_{\alpha,11}(\boldsymbol\theta_0),$ it follows by Slutsky's theorem that
    \[
    W^{(\lambda)}_{n,\alpha}
    =
    \frac{
    	n\left(\widehat{\lambda}_{\alpha}-\lambda_0\right)^2
    }{
    	\Sigma_{\alpha,11}(\widehat{\boldsymbol\theta}_{\alpha})
    }
    \xrightarrow{d}\chi_1^2.
    \]
    Hence, the asymptotic distribution of $W^{(\lambda)}_{n,\alpha}$ is a
   chi-square distribution with one degree of freedom.
    \end{proof}
    
  \begin{theorem}
  	Suppose that the null hypothesis $H_0$ in (\ref{ro18}) holds. Then,
  as $n\to\infty$, the Wald-type test statistic $W^{(\mu)}_{n,\alpha}$ for
  testing the service rate, defined in (\ref{ro19}), satisfies
  \[
  W^{(\mu)}_{n,\alpha}\xrightarrow{d}\chi_1^2.
  \]
  Thus, $W^{(\mu)}_{n,\alpha}$ converges in distribution to a chi-square
  random variable with one degree of freedom.
  \end{theorem}  
\begin{proof}
 Under $H_0:\lambda=\lambda_0$, we take $\boldsymbol M=(0,1)^T$ and $m=\mu_0$, the corresponding Wald-type statistics become 

$$ W_{n,\alpha}^{(\mu)}
=
n
\frac{
	\left(\widehat {\mu}_{\alpha}-\mu_0\right)^2
}{
	\Sigma_{\alpha,22}
	({\boldsymbol\theta}_{\alpha})
}.
$$

We know that $ \sqrt{n}\left(\widehat{\boldsymbol\theta}_{\alpha}-\boldsymbol\theta_0\right)
\xrightarrow{d}
N_2\left(0,\boldsymbol\Sigma_{\alpha}(\boldsymbol\theta_0)\right)$. Thus $ \sqrt{n}\left(\widehat{\mu}_{\alpha}-\mu_0\right)
\xrightarrow{d}
N\left(0,\Sigma_{\alpha,11}(\boldsymbol\theta_0)\right).$
Hence

$\frac{
	\sqrt{n}\left(\widehat{\mu}_{\alpha}-\mu_0\right)
}{
	\sqrt{\Sigma_{\alpha,22}(\boldsymbol\theta_0)}
}
\xrightarrow{d}N(0,1).$  Since $ \Sigma_{\alpha,22}(\widehat{\boldsymbol\theta}_{\alpha})
\xrightarrow{p}
\Sigma_{\alpha,22}(\boldsymbol\theta_0),$ it follows by Slutsky's theorem that
\[
W^{(\mu)}_{n,\alpha}
=
\frac{
	n\left(\widehat{\mu}_{\alpha}-\mu_0\right)^2
}{
	\Sigma_{\alpha,22}(\widehat{\boldsymbol\theta}_{\alpha})
}
\xrightarrow{d}\chi_1^2.
\]
Hence, the asymptotic distribution of $W^{(\mu)}_{n,\alpha}$ is a
chi-square distribution with one degree of freedom.
\end{proof}

   \begin{theorem}
   	Suppose that the null hypothesis $H_0$ in (\ref{ro18}) holds. Then,
   	as $n\to\infty$, the Wald-type test statistic $W^{(\rho)}_{n,\alpha}$ for
   	testing the traffic intensity $\rho$, defined in (\ref{ro19}), satisfies
   	\[
   	W^{(\rho)}_{n,\alpha}\xrightarrow{d}\chi_1^2.
   	\]
   	Thus, $W^{(\rho)}_{n,\alpha}$ converges in distribution to a chi-square
   	random variable with one degree of freedom.
   \end{theorem}  
  \begin{proof}
  	A particularly important quantity in the $M/M/1$ queue is the traffic intensity $\rho=\frac{\lambda}{\mu}$  which determines the stability condition of the queue. To test $H_0:\rho=\rho_0$. Then, we can equivalently write the hypothesis as $H_0:\lambda-\rho_0 \mu=0$. Thus, the hypothesis is a linear restriction on
  	$\boldsymbol\theta=(\lambda,\mu)^T$, with 
  	$$\boldsymbol M=
  	\begin{pmatrix}
  		1\\
  		-\rho_0
  	\end{pmatrix},
  	\qquad
  	m=0.$$
  Therefore, the resulting Wald-type statistics is given by 
   \begin{equation}
  	W_{n,\alpha}^{(\rho)}
  	=
  	n
  	\frac{
  		\left(
  		\widehat{\lambda}_{\alpha}
  		-\rho_0\widehat{\mu}_{\alpha}
  		\right)^2
  	}{
  	\boldsymbol	M^T
  		\boldsymbol\Sigma_{\alpha}
  		(\widehat{\boldsymbol\theta}_{\alpha})
  	\boldsymbol	M
  	}.
  	\label{eq:wald_rho}
  \end{equation}
  	
  	Hence, the resulting Wald-type statistics is obtain simplifying the equation (\ref{eq:wald_rho}) is given below
  	
  	\begin{equation}
  		W_{n,\alpha}^{(\rho)}
  		=
  		\frac{
  			n
  			\left(
  			\widehat{\lambda}_{\alpha}
  			-\rho_0\widehat{\mu}_{\alpha}
  			\right)^2
  		}{
  			\Sigma_{\alpha,11}
  			(\widehat{\boldsymbol\theta}_{\alpha})
  			-2\rho_0
  			\Sigma_{\alpha,12}
  			(\widehat{\boldsymbol\theta}_{\alpha})
  			+\rho_0^2
  			\Sigma_{\alpha,22}
  			(\widehat{\boldsymbol \theta}_{\alpha})
  		}.
  		\label{eq:wald_rho_expanded}
  	\end{equation}
  	Therefore, by Slutsky's theorem it follows that 
  	\[
  	W_{n,\alpha}^{(\rho)}
  	=
  \frac{
  	n
  	\left(
  	\widehat{\lambda}_{\alpha}
  	-\rho_0\widehat{\mu}_{\alpha}
  	\right)^2
  }{
  	\Sigma_{\alpha,11}
  	(\widehat{\boldsymbol\theta}_{\alpha})
  	-2\rho_0
  	\Sigma_{\alpha,12}
  	(\widehat{\boldsymbol\theta}_{\alpha})
  	+\rho_0^2
  	\Sigma_{\alpha,22}
  	(\widehat{\boldsymbol\theta}_{\alpha})
  }
  	\xrightarrow{d}\chi_1^2.
  	\]
  	Hence, the asymptotic distribution of $W^{(\rho)}_{n,\alpha}$ is a
  	chi-square distribution with one degree of freedom.
  \end{proof}    
    
  \begin{remark}
  The three Wald-type test statistics developed above provide inference for the three important characteristics of the $M/M/1$ queueing system, namely, the arrival rate $\lambda$, the service rate $\mu$, and the traffic intensity $\rho=\lambda/\mu$. The test based on $\lambda$ assesses whether the observed arrival intensity is consistent with a specified value $\lambda_0,$ whereas the test based on $\mu$ assesses the corresponding hypothesis for the service rate. The Wald-type test for $\rho$ directly evaluates the utilization level of the system and is particularly useful for assessing whether the queue operates at a specified traffic intensity. Since each null hypothesis imposes a single scalar restriction, the corresponding Wald-type statistics are asymptotically distributed as a chi-square random variable with one degree of freedom under their respective null hypotheses. It follows from the above theorem that the null hypothesis in \eqref{ro18} is rejected whenever the Wald-type test statistic satisfies 
  \begin{equation}
  W_{n,\alpha}>\chi^2_{1,\gamma}.       \label{ro23}
  \end{equation}
Here, $\chi^2_{1,\gamma}$ denotes the $(1-\gamma)$-quantile of the chi-square distribution with one degree of freedom. Consider $\bm{\theta}_\alpha^* \in \bm{\Theta}$ such that $\bm{M}^T\bm{\theta}_\alpha^* \neq \bm{m}$, implying that $\bm{\theta}_\alpha^*$ lies outside the parameter space specified by the null hypothesis. We define
 \begin{equation*}
 q_{\bm {\theta}_1} (\bm \theta_2)= (\bm M^T\bm \theta_1-\bm m)^T\left[\bm M^T\boldsymbol\Sigma_\alpha(\bm \theta_2)\bm M\right]^{-1}(\bm M^T\bm \theta_1-\bm m).
 \end{equation*}
 We next derive an approximation to the power function of the test statistic given in \eqref{ro23}.
  \end{remark}  
    
 \begin{theorem}\label{th1}
 	Let $\boldsymbol\theta^{*}\in\boldsymbol\Theta$ be the true parameter such that $\boldsymbol	M^{T}\boldsymbol\theta^{*}\neq \boldsymbol m.$ Suppose that $	\widehat{\boldsymbol\theta}_{\alpha}\xrightarrow[n \to \infty]{P}\boldsymbol\theta^{*}$ and $	\sqrt{n}\left(\widehat{\boldsymbol\theta}_{\alpha}-\boldsymbol\theta^{*}\right)
 	\xrightarrow{d}
 	N_{2}\left(0,\boldsymbol\Sigma_{\alpha}(\boldsymbol\theta^{*})\right).$ Then the asymptotic power function of the Wald-type test statistic
 	given in \eqref{ro23}, evaluated at $\boldsymbol \theta^{*}$, is approximately given by
 	\begin{equation}
 	\boldsymbol\xi_{\alpha}(\boldsymbol\theta^{*})
 	=
 	1-\Phi_{n}\left[\frac{1}{\sigma_{\alpha}(\boldsymbol\theta^{*})} \left(\frac{
 		\chi^{2}_{r,\gamma}
 	}{ \sqrt{n}	
 	}
 	-
 	\sqrt{n}q_{\boldsymbol\theta^{*}}(\boldsymbol\theta^{*}) \right)
 	\right],  \label{ro24}
 	\end{equation}

 	where $\Phi_{n}(x)$ converges uniformly to the standard normal distribution
 	function $\Phi(x)$, and
 	\[
 	\boldsymbol\sigma_{\alpha}^{2}(\boldsymbol\theta^{*})
 	=
 	\left.
 	\frac{\partial q_{\boldsymbol\theta}(\boldsymbol\theta^{*})}
 	{\partial\boldsymbol\theta^{T}}
 	\right|_{\boldsymbol\theta=\boldsymbol\theta^{*}}
 	\boldsymbol\Sigma_{\alpha}(\boldsymbol\theta^{*})
 	\left.
 	\frac{\partial q_{\boldsymbol\theta}(\boldsymbol\theta^{*})}
 	{\partial\boldsymbol\theta}
 	\right|_{\boldsymbol\theta=\boldsymbol\theta^{*}}.
 	\]
 \end{theorem}   
    
\begin{proof}
	Let $\boldsymbol \theta^*\in\boldsymbol\Theta$ satisfy
	$\boldsymbol M^T\boldsymbol\theta^*\neq\boldsymbol  m$. By the definition of the Wald-type test
	statistic in \eqref{ro23}, the power function evaluated at
	$\boldsymbol\theta^*$ is given by
	\[
	\begin{aligned}
	\boldsymbol	\xi_\alpha(\boldsymbol\theta^*)
		&=
		P_{\boldsymbol\theta^*}\left(
		W_{n,\alpha}>\chi^2_{r,\gamma}
		\right)
		=
		P_{\boldsymbol\theta^*}\left[
		nq_{\widehat{\boldsymbol\theta}_\alpha}
		(\widehat{\boldsymbol\theta}_\alpha)
		>
		\chi^2_{r,\gamma}
		\right].
	\end{aligned}
	\]
	Hence,
	\[
	\begin{aligned}
		\boldsymbol\xi_\alpha(\boldsymbol\theta^*)
		=
		P_{\boldsymbol\theta^*}\Bigg[
		\sqrt{n}\Big\{
		q_{\widehat{\boldsymbol\theta}_\alpha}
		(\widehat{\boldsymbol\theta}_\alpha)
		-
		q_{\boldsymbol\theta^*}(\boldsymbol\theta^*)
		\Big\}
		>
		\frac{\chi^2_{r,\gamma}}{\sqrt{n}}
		-
		\sqrt{n}\,q_{\boldsymbol\theta^*}(\boldsymbol\theta^*)
		\Bigg].
	\end{aligned}
	\]
	
\noindent	Since $	\widehat{\boldsymbol\theta}_\alpha
	\xrightarrow[n\to\infty]{P}
	\boldsymbol\theta^*,$ and under the assumed regularity conditions on $q$, we have $	q_{\widehat{\boldsymbol\theta}_\alpha}
	(\widehat{\boldsymbol\theta}_\alpha)
	-
	q_{{\boldsymbol\theta^*}}(\boldsymbol\theta^*)
	=
	o_P(n^{-1/2}),$
	it follows that $\sqrt{n}\left[
	q_{\widehat{\boldsymbol\theta}_\alpha}
	(\widehat{\boldsymbol\theta}_\alpha)
	-
	q_{\boldsymbol\theta^*}(\boldsymbol \theta^*)
	\right] =
	\sqrt{n}\left[
	q_{\widehat{\boldsymbol\theta}_\alpha}
	(\boldsymbol\theta^*)
	-
	q_{\boldsymbol\theta^*}(\boldsymbol\theta^*)
	\right]
	+o_P(1).$ Now, a first-order Taylor expansion of
	$q_{\boldsymbol{\widehat\theta}}(\boldsymbol\theta^*)$ around $\boldsymbol\theta^*$ gives
	
	\begin{equation}
		q_{\widehat{\boldsymbol\theta}_\alpha}(\boldsymbol{\widehat\theta}_\alpha)
		-
		q_{\boldsymbol\theta^*}(\boldsymbol\theta^*)
		=
		\left.
		\frac{\partial q_{\boldsymbol\theta}(\boldsymbol\theta^*)}
		{\partial\boldsymbol\theta^T}
		\right|_{\boldsymbol\theta=\boldsymbol\theta^*}
		(\boldsymbol{\widehat{\theta}}_\alpha-\boldsymbol\theta^*)\quad
		+
		o_P\left(
		\|\widehat{\boldsymbol\theta}_\alpha-\boldsymbol\theta^*\|
		\right).      \label{ro25}
	\end{equation}
Multiplying both sides of equation (\ref{ro25}) by $\sqrt{n}$, we obtain the following result:
     
     \begin{equation*}
     \sqrt{n}\left[
     q_{\boldsymbol{\widehat{\theta}}_\alpha}(\boldsymbol{\widehat \theta}_\alpha)
     -
     q_{\boldsymbol\theta^*}(\boldsymbol\theta^*)
     \right]  =
     \left.
     \frac{\partial q_{\boldsymbol\theta}(\boldsymbol\theta^*)}
     {\partial\boldsymbol\theta^T}
     \right|_{\boldsymbol\theta=\boldsymbol\theta^*}
     \sqrt{n}
     (\boldsymbol{\widehat{\theta}}_\alpha-\boldsymbol\theta^*)
     +
     o_P(1). 
     \end{equation*}
	By the assumed asymptotic normality, $	\sqrt{n}
	(\boldsymbol{\widehat{\theta}}_\alpha-\boldsymbol\theta^*)
	\xrightarrow{d}
	N_2\left(
	0,\boldsymbol\Sigma_\alpha(\boldsymbol\theta^*)
	\right).$ Therefore, by the delta method,
	\[
	\sqrt{n}\left[
	q_{\boldsymbol{\widehat{\theta}}_\alpha}
	(\boldsymbol{\widehat{\theta}}_\alpha)
	-
	q_{\boldsymbol\theta^*}(\boldsymbol\theta^*)
	\right]
	\xrightarrow{d}
	N\left(
	0,\sigma_\alpha^2(\boldsymbol\theta^*)
	\right),
	\]
	where
	\[
	\begin{aligned}
		\sigma_\alpha^2(\boldsymbol\theta^*)
		&=
		\left.
		\frac{\partial q_{\boldsymbol\theta}(\boldsymbol\theta^*)}
		{\partial\boldsymbol\theta^T}
		\right|_{\boldsymbol\theta=\boldsymbol\theta^*}
		\boldsymbol\Sigma_\alpha(\boldsymbol\theta^*)
		\left.
		\frac{\partial q_{\boldsymbol\theta}(\boldsymbol\theta^*)}
		{\partial\boldsymbol\theta}
		\right|_{\boldsymbol\theta=\boldsymbol\theta^*}.
	\end{aligned}
	\]
	
\noindent 	Consequently, the asymptotic power function is given by
	\[
	\boldsymbol\xi_\alpha(\boldsymbol\theta^*)
	=
	1-\Phi_n\left[
	\frac{1}{\sigma_\alpha(\boldsymbol\theta^*)}
	\left\{
	\frac{\chi^2_{r,\gamma}}{\sqrt{n}}
	-
	\sqrt{n}\,q_{\boldsymbol\theta^*}(\boldsymbol\theta^*)
	\right\}
	\right].
	\]
	This completes the proof.
\end{proof}
 	
 \begin{corollary} 
 Consider the hypothesis $ H_0:\lambda=\lambda_0
 \quad\text{against}\quad
 H_1:\lambda\neq\lambda_0.$ \\ 
  Let
 \[
\boldsymbol M_\lambda=
 \begin{pmatrix}
 	1\\
 	0
 \end{pmatrix},
 \qquad
 m_\lambda=\lambda_0.
 \]
 Then
 \[
 q_{\boldsymbol\theta^*}^{(\lambda)}(\boldsymbol\theta^*)
 =
 \frac{(\lambda^*-\lambda_0)^2}
 {\boldsymbol\Sigma_{\alpha,11}(\boldsymbol\theta^*)}.
 \]
 Consequently, the asymptotic power function is
 \[
 \boldsymbol\xi_\alpha^{(\lambda)}(\boldsymbol\theta^*)
 =
 1-\Phi_n
 \left[
 \frac{1}{\sigma_\alpha^{(\lambda)}(\boldsymbol\theta^*)}
 \left\{
 \frac{\chi^2_{1,\gamma}}{\sqrt n}
 -
 \sqrt n  q_{\boldsymbol\theta^*}^{(\lambda)}(\boldsymbol\theta^*)
 \right\}
 \right].
 \]
 \end{corollary}

\begin{corollary}
Consider the hypothesis $ H_0:\mu=\mu_0
\quad\text{against}\quad
H_1:\mu\neq\mu_0.$
Let
\[
\boldsymbol M_\mu=
\begin{pmatrix}
	0\\
	1
\end{pmatrix},
\qquad
m_\mu=\mu_0.
\]
Then
\[
q_{\boldsymbol\theta^*}^{(\mu)}(\boldsymbol\theta^*)
=
\frac{(\mu^*-\mu_0)^2}
{\Sigma_{\alpha,22}(\boldsymbol\theta^*)}.
\]
Consequently, the asymptotic power function is
\[
\boldsymbol\xi_\alpha^{(\mu)}(\boldsymbol\theta^*)
=
1-\Phi_n
\left[
\frac{1}{\sigma_\alpha^{(\mu)}(\boldsymbol\theta^*)}
\left\{
\frac{\chi^2_{1,\gamma}}{\sqrt n}
-
\sqrt n\,
q_{\boldsymbol\theta^*}^{(\mu)}(\boldsymbol\theta^*)
\right\}
\right].
\]
\end{corollary}    
    
 \begin{corollary}
 	Consider the hypothesis $H_0:\rho=\rho_0
 	\quad\text{against}\quad
 	H_1:\rho\neq\rho_0,$
 	where $\rho=\lambda/\mu$.Therefore, the null hypothesis becomes $H_0:\lambda-\rho_0\mu=0.$ Let
 	\[
 \boldsymbol	M_\rho=
 	\begin{pmatrix}
 		1\\
 		-\rho_0
 	\end{pmatrix},
 	\qquad
 	m_\rho=0.
 	\]
 	Then
 	\[
 	q_{\boldsymbol\theta^*}^{(\rho)}(\boldsymbol\theta^*)
 	=
 	\frac{
 		(\lambda^*-\rho_0\mu^*)^2
 	}{
 		\Sigma_{\alpha,11}(\boldsymbol\theta^*)
 		-2\rho_0\Sigma_{\alpha,12}(\boldsymbol\theta^*)
 		+\rho_0^2\Sigma_{\alpha,22}(\boldsymbol\theta^*)
 	}.
 	\]
 \noindent	Consequently, the asymptotic power function is
 	\[
 	\begin{aligned}
 		\boldsymbol\xi_\alpha^{(\rho)}(\boldsymbol\theta^*)
 		=
 		1-\Phi_n
 		\Bigg[
 		\frac{1}{\sigma_\alpha^{(\rho)}(\boldsymbol\theta^*)}
 		\Bigg\{
 		\frac{\chi^2_{1,\gamma}}{\sqrt n}
 		-
 		\sqrt n q_{\boldsymbol\theta^*}^{(\rho)}(\boldsymbol\theta^*)
 		\Bigg\}
 		\Bigg].
 	\end{aligned}
 	\]
 \end{corollary}   
    
 \begin{remark}
Based on the previous theorem, we can determine the sample size required to achieve a specified power $\xi_0$. From (\ref{ro24}), we need to solve the following equation
\begin{equation*}
1-\boldsymbol\xi_0= \Phi_{n}\left[\frac{1}{\sigma_{\alpha}(\boldsymbol\theta^{*})} \left(\frac{
	\chi^{2}_{r,\gamma}
}{ \sqrt{n}	
}
-
\sqrt{n}q_{\boldsymbol\theta^{*}}(\boldsymbol\theta^{*}) \right)
\right],
\end{equation*} 	
and we get that $n=[n^*]+1$ with 
based on Theorem~(\ref{th1}), the sample size required to attain a prespecified power $\xi_0$ can be obtained by solving the corresponding asymptotic power equation. Replacing $\Phi_n$ by its limiting distribution $\Phi$, we solve
\begin{equation}
	1-\boldsymbol\xi_0
	=
	\Phi\left[
	\frac{1}{\sigma_\alpha(\boldsymbol\theta^*)}
	\left\{
	\frac{\chi^2_{r,\gamma}}{\sqrt{n}}
	-
	\sqrt{n}\,q_{\boldsymbol\theta^*}(\boldsymbol\theta^*)
	\right\}
	\right].
\end{equation}
Let
\[
\boldsymbol A_\alpha
=
\sigma_\alpha^2(\boldsymbol\theta^*)
\left[\Phi^{-1}(1-\boldsymbol\xi_0)\right]^2
\]
and

\[
 B_\alpha
=
2q_{\boldsymbol\theta^*}(\boldsymbol\theta^*)\chi^2_{r,\gamma}.
\]
\noindent Then the required sample size is given by
\[
n=[n^*]+1,
\]
where
\begin{equation}
	n^*
	=
	\frac{
		A_\alpha+  B_\alpha+
		\sqrt{A_\alpha(A_\alpha+2B_\alpha)}
	}{
		2q_{\boldsymbol\theta^*}^2(\boldsymbol\theta^*)
	}.
	\label{eq:samplesize-general}
\end{equation} 

\noindent For the arrival-rate, service-rate and traffic-intensity tests,
the quantities $q_{\bm \theta^*}(\bm\theta^*)$ and
$\sigma_\alpha(\bm\theta^*)$ in \eqref{eq:samplesize-general} are
replaced by their corresponding expressions given in
Corollaries~3.1, 3.2, and 3.3, respectively. Thus, the resulting sample sizes for the arrival rate, service rate, and traffic intensity are denoted by  $n_\lambda$, $n_\mu$ and $n_\rho$ respectively.
 \end{remark} 

  \begin{theorem}
  	An approximation to the power function of the test statistic given in
  	equation (\ref{ro23}), under the sequence of local alternatives
  	\[
  	\bm{\theta}_n=\bm{\theta}_0+\frac{\bm d}{\sqrt{n}},
  	\]
  	is given by
  	\begin{equation*}
  		\xi_\alpha(\bm{\theta}_n)
  		=
  		1-F_{\chi_r^2(\delta_\alpha)}
  		\left(\chi^2_{r,\gamma}\right),
  	\end{equation*}
  	where $F_{\chi_r^2(\delta_\alpha)}$ denotes the distribution function
  	of a non-central chi-square random variable with $r$ degrees of freedom
  	and non-centrality parameter $\delta_\alpha$. For the scalar restriction
  	$g(\bm{\theta})=g(\bm{\theta}_0)$, the non-centrality parameter is given by
  	\begin{equation*}
  		\delta_\alpha
  		=
  		\frac{
  			\left\{\nabla g(\bm{\theta}_0)^T\bm d\right\}^2
  		}{
  			\nabla g(\bm{\theta}_0)^T
  		\bm	\Sigma_\alpha(\bm{\theta}_0)
  			\nabla g(\bm{\theta}_0)
  		}.
  	\end{equation*}
  \end{theorem}
    
   \begin{corollary}
   	Suppose that the arrival rate of customers is $\lambda$ and consider the
   	hypothesis $	H_0:\lambda=\lambda_0.$	Taking $g(\bm{\theta})=\lambda$, we have $	\nabla g(\bm{\theta}_0)=(1,0)^T.$
   	Therefore, the non-centrality parameter is $	\delta_{\alpha,\lambda}
   	=
   	\frac{d_1^2}{\Sigma_{\alpha,11}(\bm{\theta}_0)}.$
   	Consequently, the approximate power function is 
   	\begin{equation*}
   		\xi_{\alpha,\lambda}(\bm{\theta}_n)
   	=
   	1-F_{\chi_1^2(\delta_{\alpha,\lambda})}
   	\left(\chi^2_{1,\gamma}\right).
   	\end{equation*}
   \end{corollary}
    
 \begin{corollary}
 	Suppose that the service rate of the system is $\mu$ and consider the
 	hypothesis $H_0:\mu=\mu_0.$ Taking $g(\bm{\theta})=\mu$, we have $\nabla g(\bm{\theta}_0)=(0,1)^T.$
 	Therefore, the non-centrality parameter is $\delta_{\alpha,\mu}
 	=
 	\frac{d_2^2}{\Sigma_{\alpha,22}(\bm{\theta}_0)}.$ Consequently, the approximate power function is
 	\begin{equation*}
 		\xi_{\alpha,\mu}(\bm{\theta}_n)
 		=
 		1-F_{\chi_1^2(\delta_{\alpha,\mu})}
 		\left(\chi^2_{1,\gamma}\right).
 	\end{equation*}
 \end{corollary}
    
   \begin{corollary}
   	Suppose that the traffic intensity of the $M/M/1$ queueing system is
   	$\rho=\lambda/\mu$ and consider the hypothesis 
   	\[
   	H_0:\rho=\rho_0,
   	\qquad
   	\rho_0=\frac{\lambda_0}{\mu_0}.
   	\]
   	Taking
   	\[
   	g(\bm{\theta})=\frac{\lambda}{\mu},
   	\]
   	we have
   	\[
   	\nabla g(\bm{\theta}_0)
   	=
   	\begin{pmatrix}
   		\dfrac{1}{\mu_0}\\[4pt]
   		-\dfrac{\lambda_0}{\mu_0^2}
   	\end{pmatrix}.
   	\]
   	Therefore, the non-centrality parameter is
   	\begin{equation*}
   		\delta_{\alpha,\rho}
   		=
   		\frac{
   			\left(
   			\dfrac{d_1}{\mu_0}
   			-
   			\dfrac{\lambda_0d_2}{\mu_0^2}
   			\right)^2
   		}{
   			\begin{pmatrix}
   				\dfrac{1}{\mu_0} &
   				-\dfrac{\lambda_0}{\mu_0^2}
   			\end{pmatrix}
   			\bm\Sigma_\alpha(\bm{\theta}_0)
   			\begin{pmatrix}
   				\dfrac{1}{\mu_0}\\[4pt]
   				-\dfrac{\lambda_0}{\mu_0^2}
   			\end{pmatrix}
   		}.
   	\end{equation*}
   	Consequently, the approximate power function is
   	\begin{equation*}
   		\bm\xi_{\alpha,\rho}(\bm{\theta}_n)
   		=
   		1-F_{\chi_1^2(\delta_{\alpha,\rho})}
   		\left(\chi^2_{1,\gamma}\right).
   	\end{equation*}
   \end{corollary} 
   
\section{Robustness Analysis}\label{Sec4}   
\subsection{ Influence function of the MDPDE}
To assess the robustness of the proposed MDPDE and the corresponding Wald-type tests for general linear and nonlinear hypotheses in the $M/M/1$ queueing model, we consider the influence function framework of Hampel et al. \cite{law1986robust}. Since the MDPDE can be expressed as an M-estimator, as discussed in Section 2, with the corresponding $\boldsymbol\Psi_\alpha(X,S;\bm\theta)$-function given in (\ref{Nro11}), the influence function of the proposed MDPDE can be obtained directly using the standard theory of M-estimation developed by Hampel et al. \cite{law1986robust}.
 However, to study its robustness, we first express the minimum density power divergence estimator $\bm{\widehat{\theta}}\alpha$ from Definition 2.1 as a statistical functional. Suppose that the queueing system generates i.i.d. observations $((X_1,S_1), (X_2,S_2),\ldots,(X_n,S_n))$ from a joint distribution $G$. We then define the statistical functional corresponding to $\widehat{\boldsymbol\theta}\alpha$ as follows.  
   
    \begin{definition}\label{DF1}
    	The minimum DPD functional $T_\alpha(G)$, corresponding to the minimum DPD estimator $\widehat{\bm\theta}\alpha$ at the joint distribution $G$, is defined as the solution of the following system of equations:
    	\begin{equation}
    		E_{G}\left[\boldsymbol\Psi_\alpha(X,S;\boldsymbol{\theta})\right]=0,
    	\end{equation}
    	with respect to $\boldsymbol{\theta}$, whenever a solution exists.
    \end{definition}
  \noindent  Let $G_0$ denote the joint model distribution of $(X,S)$ corresponding to the true parameter $\boldsymbol{\theta}_0=(\lambda_0,\mu_0)^\top,$ with joint density $f_{\lambda_0,\mu_0}(x,s)$. Then, under the model assumptions, we have
    $E_{G_0}\left[ \boldsymbol\Psi_\alpha(X,S;\boldsymbol{\theta}_0)\right]=0.$
    Therefore, $T\alpha(G_0)=\boldsymbol{\theta}_0.$ Hence, the minimum DPD functional $T\alpha$ is Fisher consistent at the model distribution $G_0$.
    
 \noindent  Using the definition of the influence function and the estimating equation associated with the proposed MDPDE, we obtain the following result at the model distribution $G_0=F_{\bm\theta_0}$. The result can be established by direct differentiation or by applying the standard theory of M-estimators (Hampel et al. \cite{hampel1986robust}). For brevity, the proof is omitted.  
    
    \begin{theorem}
   The influence function of the minimum density power divergence
   functional $T_\alpha$, as defined in Section~2, at the model
   distribution $G_0=F_{\boldsymbol{\theta}_0}$, where
   $\boldsymbol{\theta}_0=(\lambda_0,\mu_0)^T$, is given by
   \begin{align*}
   	&\operatorname{IF}\bigl((x_t,s_t),T_\alpha,G_0\bigr)\\
   	&\quad=J_\alpha^{-1}(\boldsymbol{\theta}_0)
   	\left[
   	\boldsymbol\Psi_\alpha(x_t,s_t,\boldsymbol{\theta}_0)
   	-\mathbb{E}_{G_0}
   	\left\{
   \boldsymbol	\Psi_\alpha(X,S,\boldsymbol{\theta}_0)
   	\right\}
   	\right]\\
   	&\quad=J_\alpha^{-1}(\boldsymbol{\theta}_0)
   \boldsymbol	\Psi_\alpha(x_t,s_t,\boldsymbol{\theta}_0),
   \end{align*}
   where $J_\alpha(\boldsymbol{\theta})$ is the sensitivity matrix
   defined in Definition \ref{DF1}, and $(x_t,s_t)$, with $x_t\in\{0,1,2,\ldots\}$ and $s_t>0$, denotes the point of contamination. The final equality follows from the Fisher consistency of the MDPDE functional, which implies
   \[
   \mathbb{E}_{G_0}
   \left\{
   \boldsymbol \Psi_\alpha(X,S,\boldsymbol{\theta}_0)
   \right\}
   =\boldsymbol{0}.
   \]
    \end{theorem}
    
\noindent     Before examining the influence function derived above, we discuss the types of contamination that may arise in the $M/M/1$ queueing model. In the present setting, each observation is a pair $(X,S)$, where $X$ denotes the number of arrivals during a service period and $S$ denotes the corresponding service duration. A contamination
    point $(x_t,s_t)$ may be regarded as unusual if it exhibits an
    atypical arrival count, an unusually large or small service duration, or an unusual combination of the two. In particular, observations with extreme values of $x_t$ or $s_t$, as well as observations that are inconsistent with the assumed joint distribution of $(X,S)$, may have a substantial effect on classical maximum likelihood estimation. The influence function provides a useful tool for quantifying this effect. We therefore investigate how the influence function of the proposed minimum density power divergence estimator
    (MDPDE) behaves as the contamination point varies. For a positive tuning parameter, the density power divergence approach downweights observations that receive low probability density under the assumed model, potentially reducing the effect of atypical observations on parameter estimation. The extent of this robustness depends on the boundedness of the resulting influence function, which is examined below. 
    
    To investigate the behavior of the influence function of the
    proposed MDPDE for different values of the tuning parameter
    $\alpha$, we express the influence function in Theorem~4.1 as
    the product of two components. Specifically, it can be written as
    \begin{equation}
    	\operatorname{IF}\bigl((x_t,s_t),T_\alpha,G_0\bigr)
    	=
    \boldsymbol J_\alpha^{-1}(\boldsymbol{\theta}_0)
    	 \boldsymbol\Psi_\alpha(x_t,s_t,\boldsymbol{\theta}_0),
    	\label{eq:IF_factorization}
    \end{equation}
    where $ \boldsymbol\Psi_\alpha(x_t,s_t,\boldsymbol{\theta}_0)$ represents
    the contribution of the contamination point $(x_t,s_t)$ to the
    estimating equation, while $ \boldsymbol J_\alpha^{-1}(\boldsymbol{\theta}_0)$
    describes the sensitivity of the estimator to perturbations in
    the underlying model distribution. Recall that
    \begin{equation}
    	\begin{aligned}
    	 \boldsymbol	\Psi_\alpha(x_t,s_t,\boldsymbol{\theta}_0)
    		={}& \boldsymbol U_{\boldsymbol{\theta}_0}(x_t,s_t)
    		f_{\boldsymbol{\theta}_0}^{\alpha}(x_t,s_t)\\
    		&-\bm\xi_\alpha(\boldsymbol{\theta}_0),
    	\end{aligned}
    	\label{eq:psi_contamination}
    \end{equation}
    where $\bm U_{\boldsymbol{\theta}_0}(x_t,s_t)$ is the score vector,
    $f_{\boldsymbol{\theta}_0}(x_t,s_t)$ is the joint density, and
    $\bm\xi_\alpha(\boldsymbol{\theta}_0)$ is the centering term defined
    in Section~2. Thus, the influence function is determined by the
    interaction between the score-weighted density contribution and
    the sensitivity matrix. This representation allows us to
    investigate the influence of extreme arrival counts and service
    durations on the estimators of the arrival rate $\lambda_0$ and
    service rate $\mu_0$, and to compare their behavior for different
    values of $\alpha$.

     \begin{figure}[H]
     	\centering
     	
     	\begin{subfigure}{0.45\textwidth}
     		\centering
     		\includegraphics[width=\linewidth]{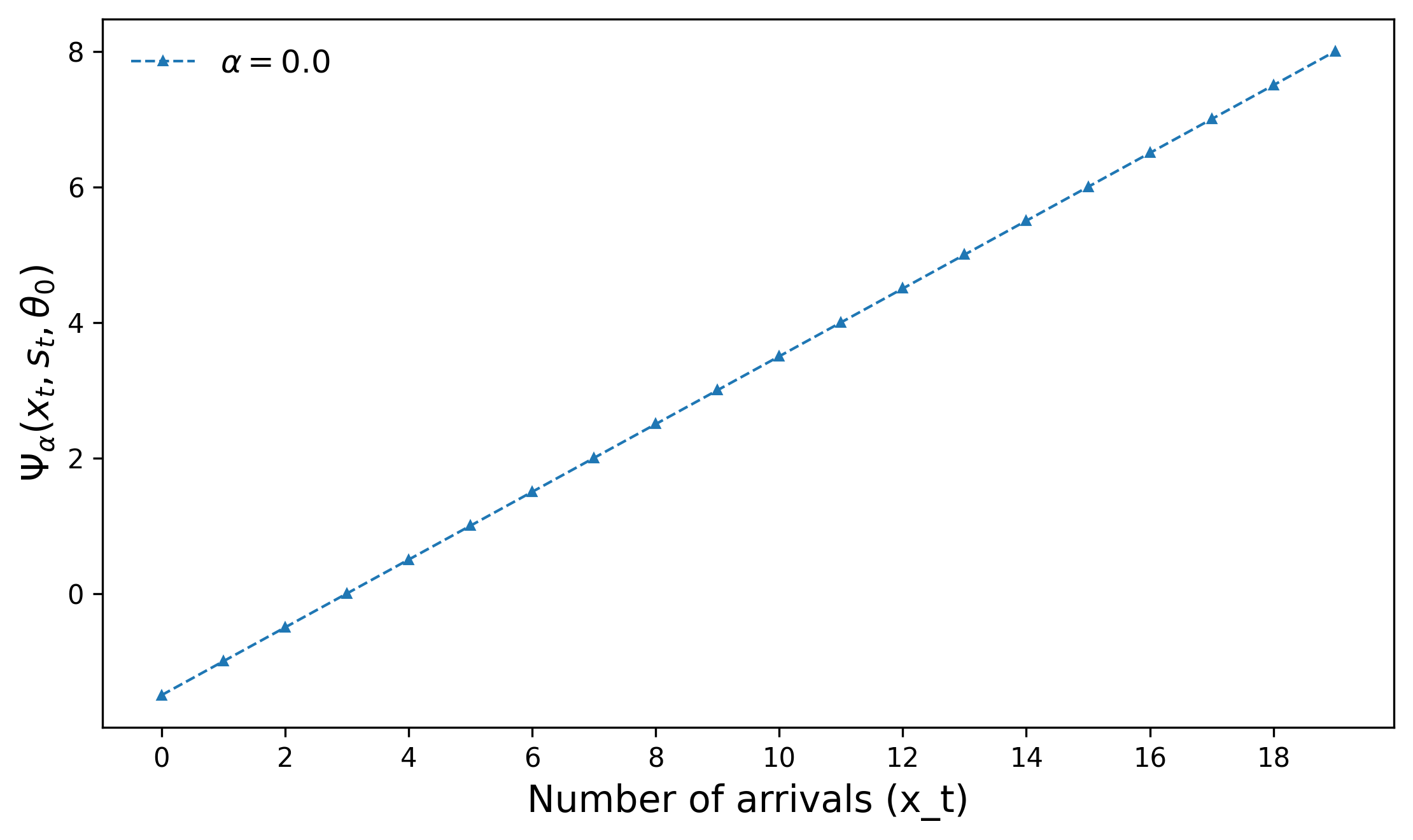}
     		\caption{$s_t=1.5$}
     		\label{FS_1}
     	\end{subfigure}
     	\hfill
     	\begin{subfigure}{0.45\textwidth}
     		\centering
     		\includegraphics[width=\linewidth]{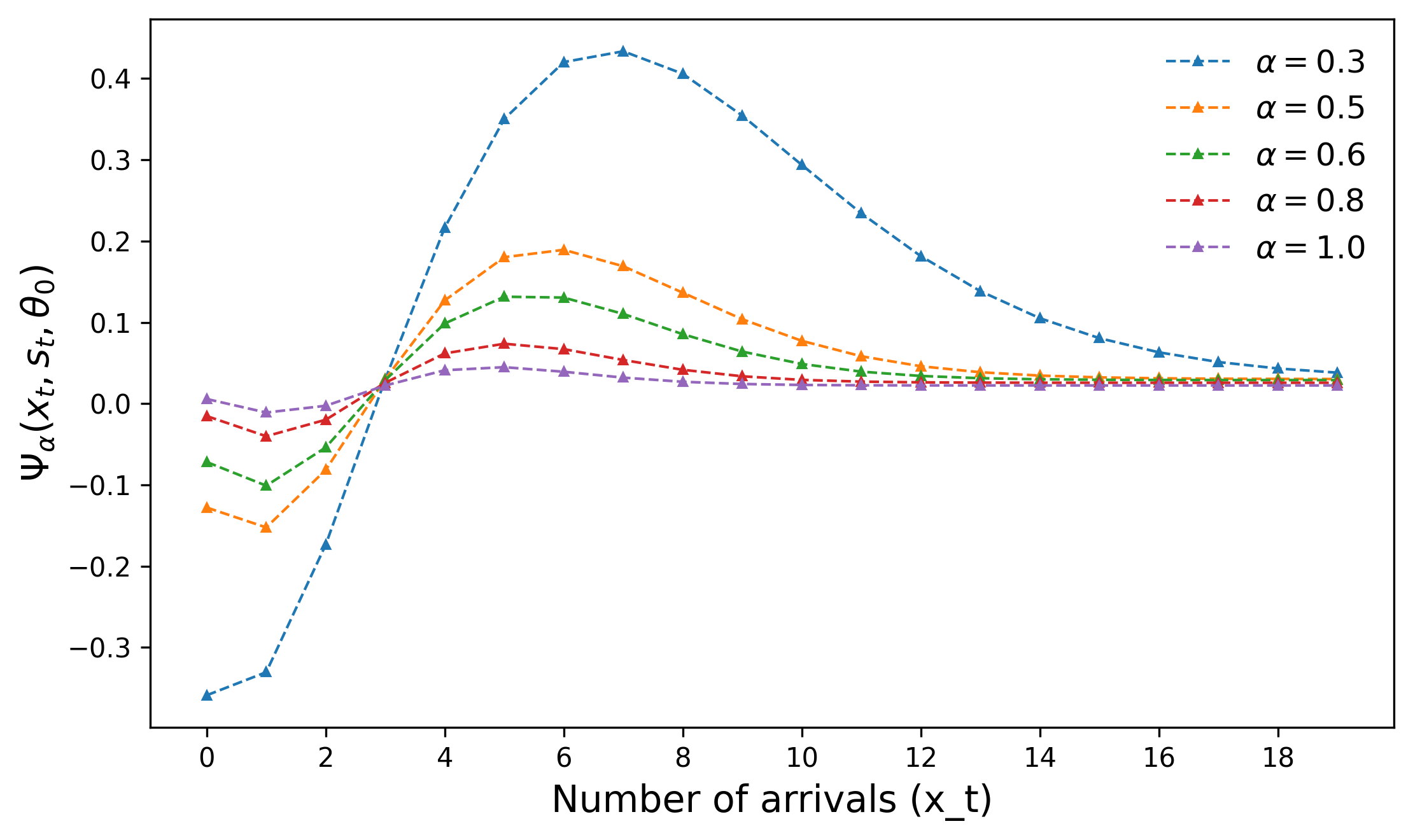}
     		\caption{$s_t=1.5$}
     		\label{FS_2}
     	\end{subfigure}
     	
     	\vspace{0.5cm}
     	
     	\begin{subfigure}{0.45\textwidth}
     		\centering
     		\includegraphics[width=\linewidth]{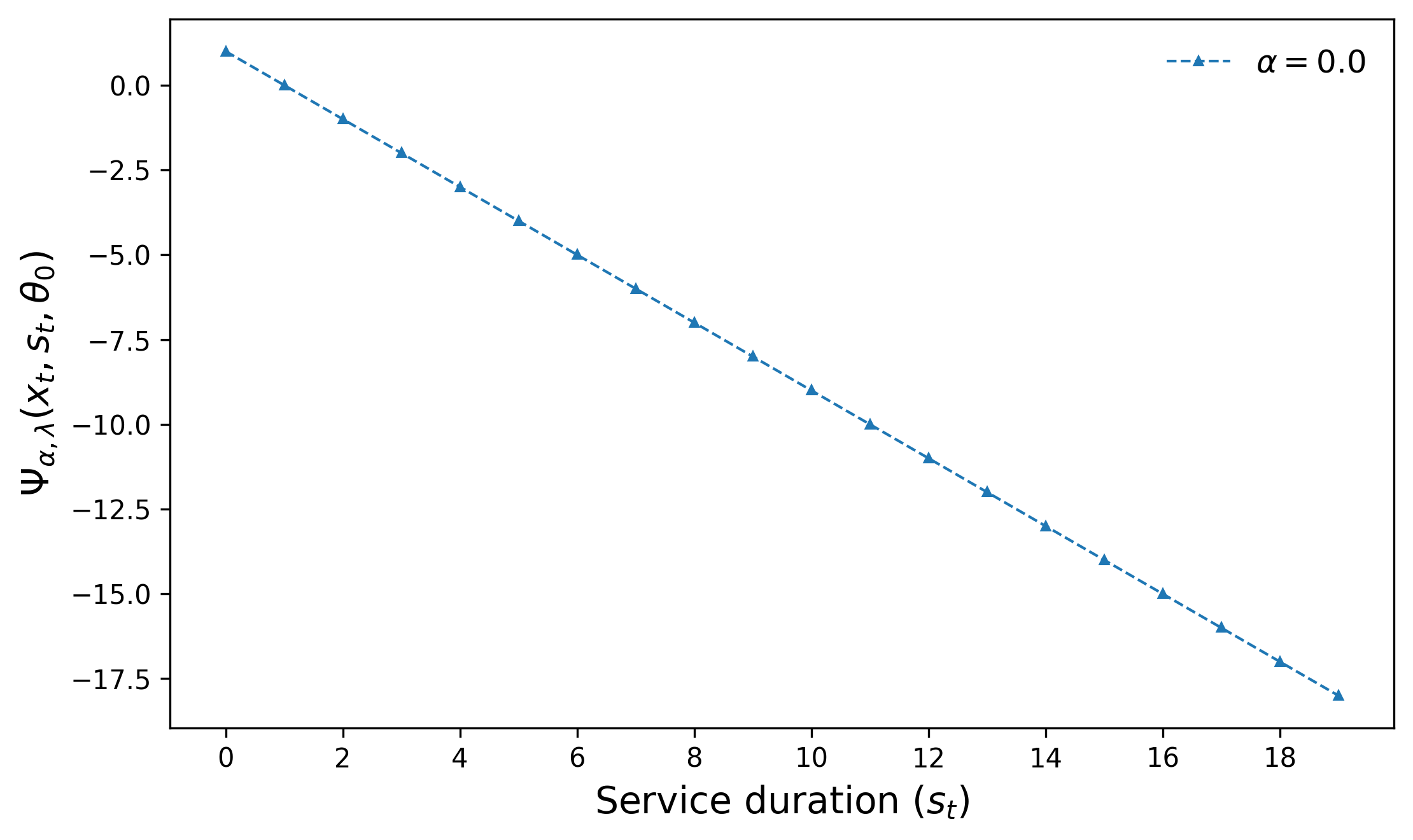}
     		\caption{$x_t=2.0$}
     		\label{FA_1}
     	\end{subfigure}
     	\hfill
     	\begin{subfigure}{0.45\textwidth}
     		\centering
     		\includegraphics[width=\linewidth]{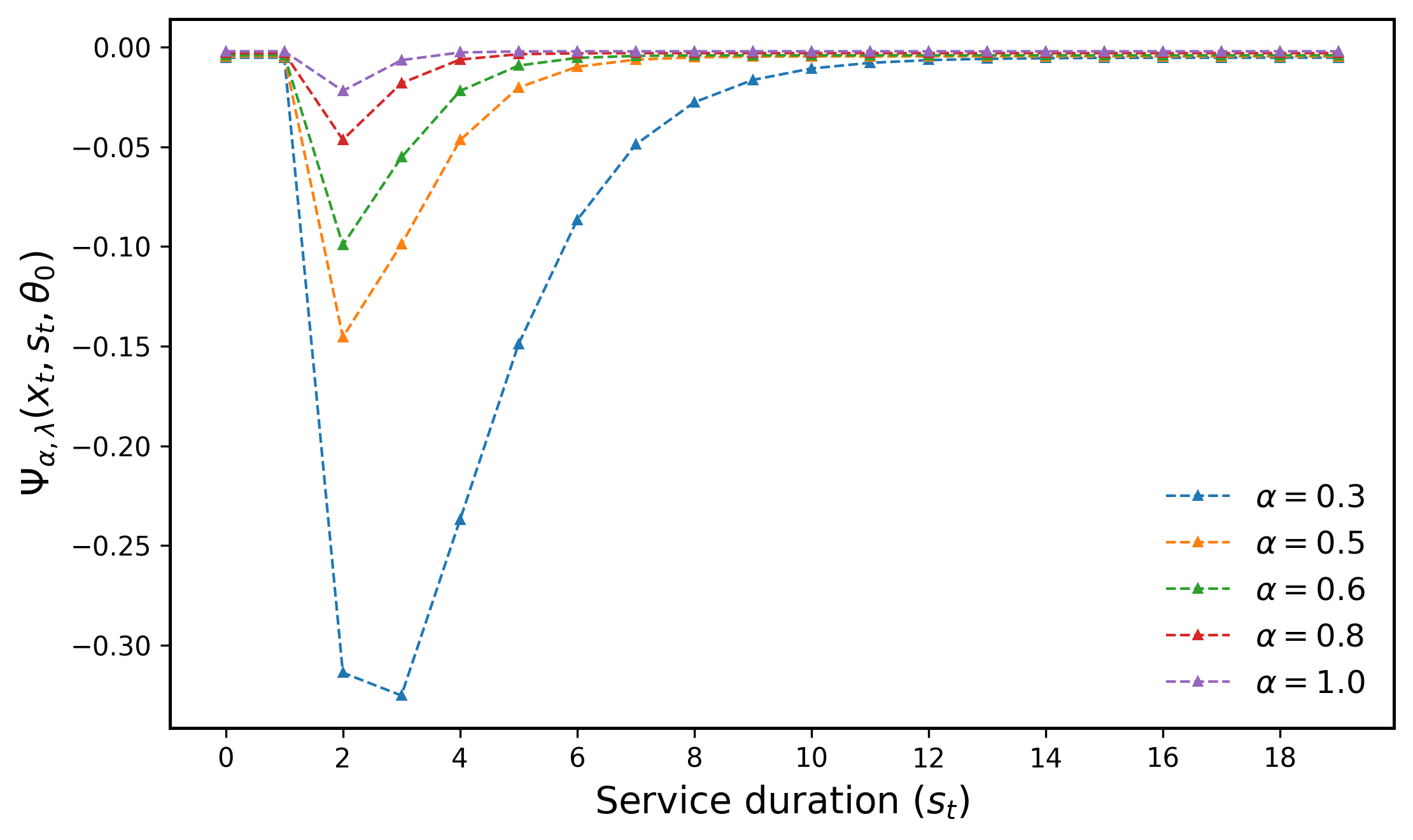}
     		\caption{$x_t=2.0$}
     		\label{FA_2}
     	\end{subfigure}
     	
     	\caption{Plots of $ \boldsymbol \psi(x_t,s_t;\bm\theta_0)$ against the number of arrivals $x_t$ for a fixed service duration, and against the service duration $s_t$ for a fixed number of arrivals.}
     	\label{Fig1}
     \end{figure}
 \noindent  Figure~\ref{FS_1} shows that, for a fixed service duration $s_t=1.5$, the estimating function $\boldsymbol\psi_{\alpha}(x_t,s_t;\boldsymbol{\theta}_0)$ for the MLE $\alpha=0$ increases without bound as the number of arrivals $x_t$ increases. In contrast, for positive values of $\alpha$, the estimating function remains bounded, as shown in Figure~\ref{FS_2}. Similarly, for a fixed number of arrivals $x_t=2$, the estimating function for the MLE is unbounded as the service duration $s_t$ increases, whereas it remains bounded for $\alpha>0$, as illustrated in Figures~\ref{FA_1} and~\ref{FA_2}. These results indicate that the proposed MDPDEs are more robust to extreme observations than the MLE. Moreover, increasing $\alpha$ generally strengthens the robustness of the MDPDEs by reducing the influence of observations that are unlikely under the assumed model.

    \begin{figure}[H]
    	\centering
    	
    	\begin{subfigure}{0.45\textwidth}
    		\centering
    		\includegraphics[width=\linewidth]{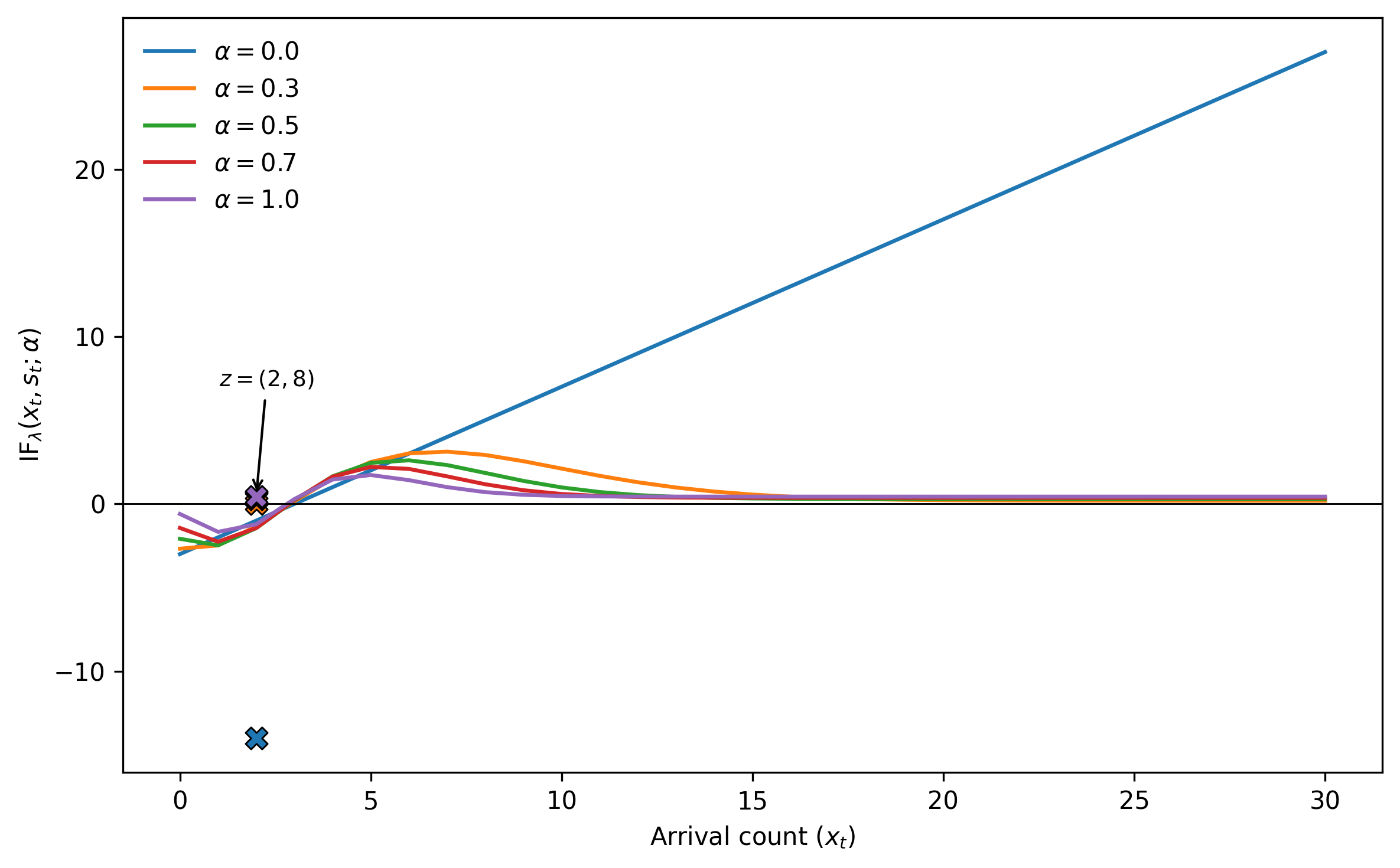}
    		\caption{$s_t=1.5$}
    		\label{fig:FTS_1}
    	\end{subfigure}
    	\hfill
    	\begin{subfigure}{0.45\textwidth}
    		\centering
    		\includegraphics[width=\linewidth]{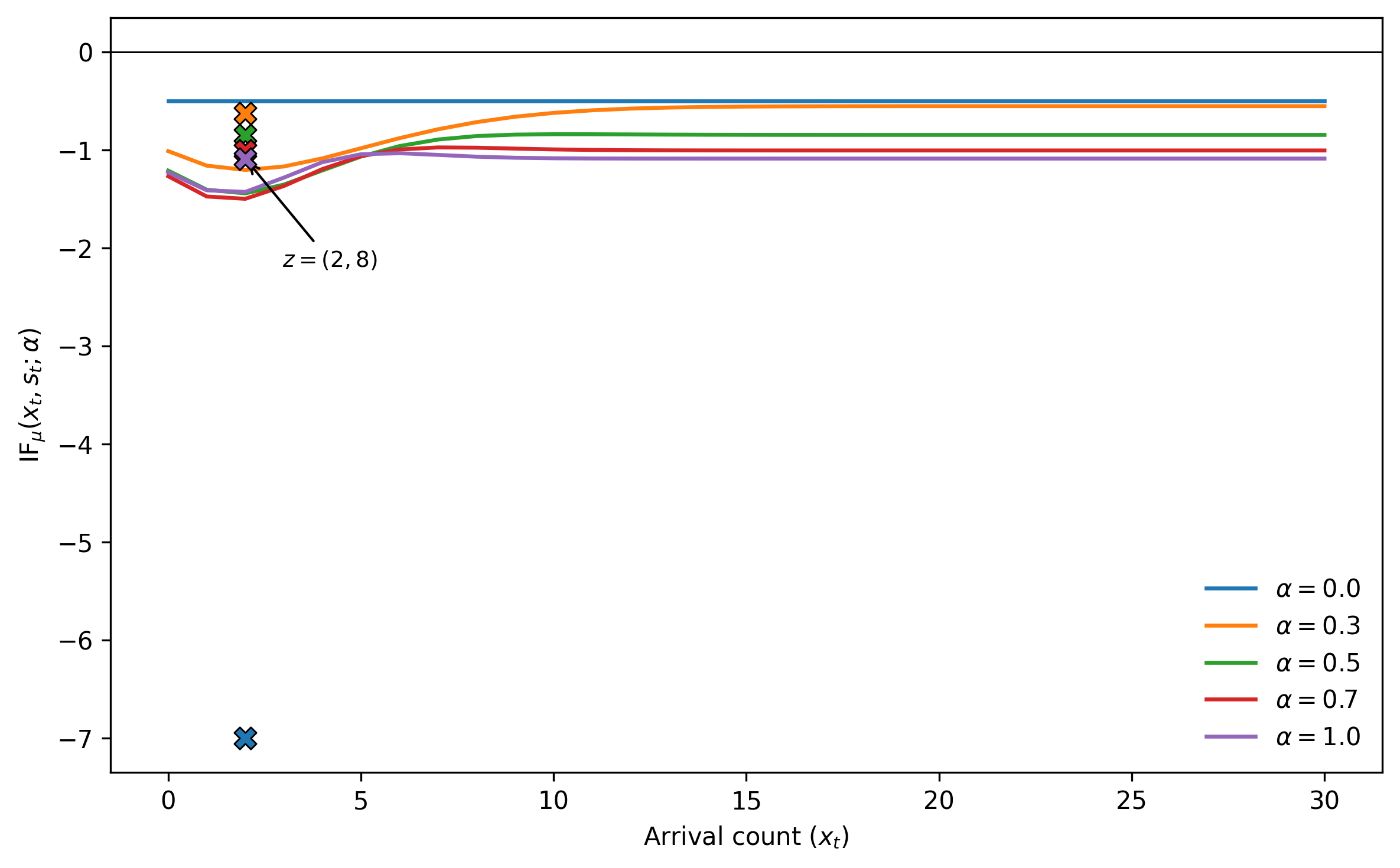}
    		\caption{$s_t=1.5$}
    		\label{fig:FST_2}
    	\end{subfigure}
    	
    	\vspace{0.5cm}
    	
    	\begin{subfigure}{0.45\textwidth}
    		\centering
    		\includegraphics[width=\linewidth]{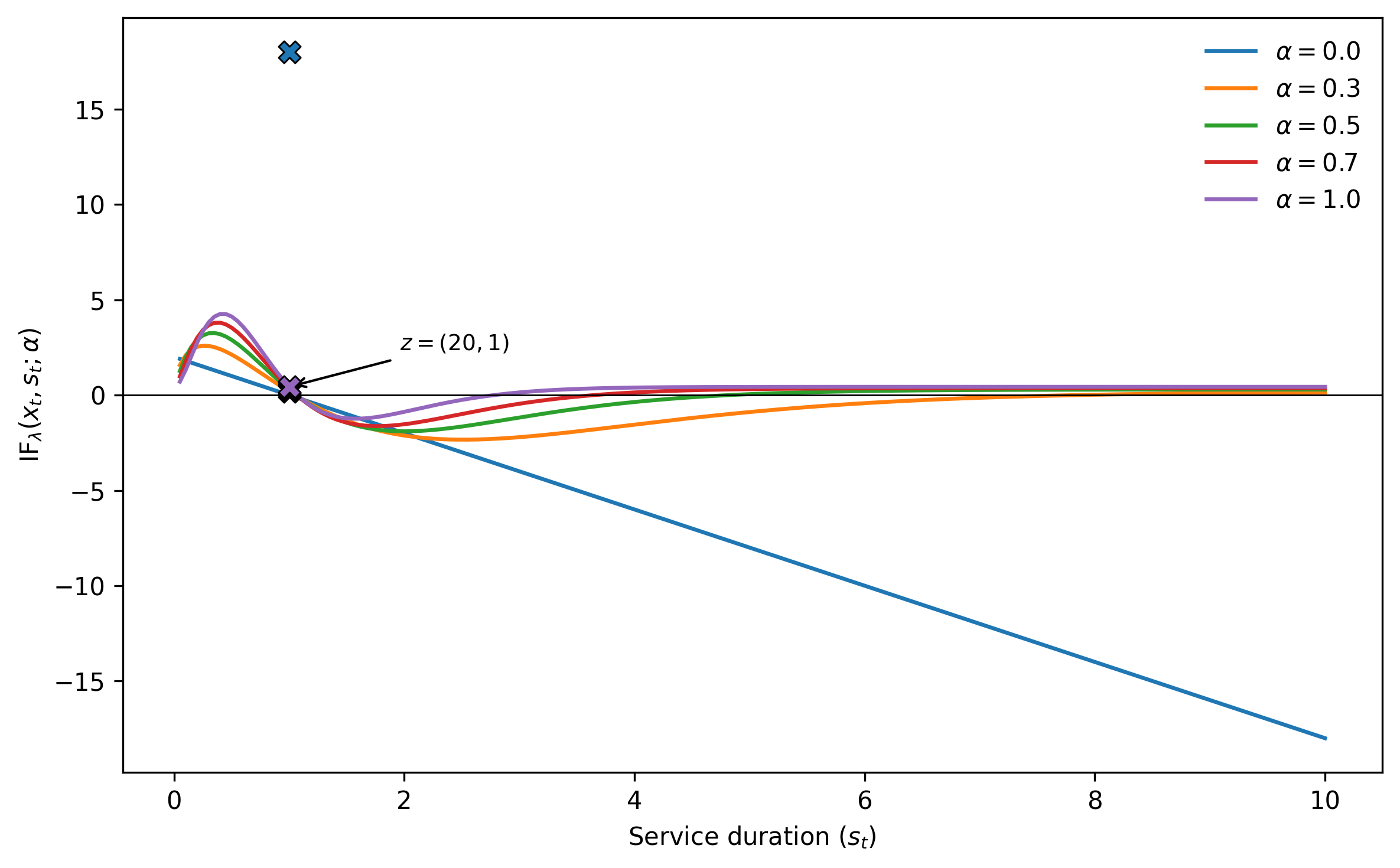}
    		\caption{$x_t=2.0$}
    		\label{fig:FAR_1}
    	\end{subfigure}
    	\hfill
    	\begin{subfigure}{0.45\textwidth}
    		\centering
    		\includegraphics[width=\linewidth]{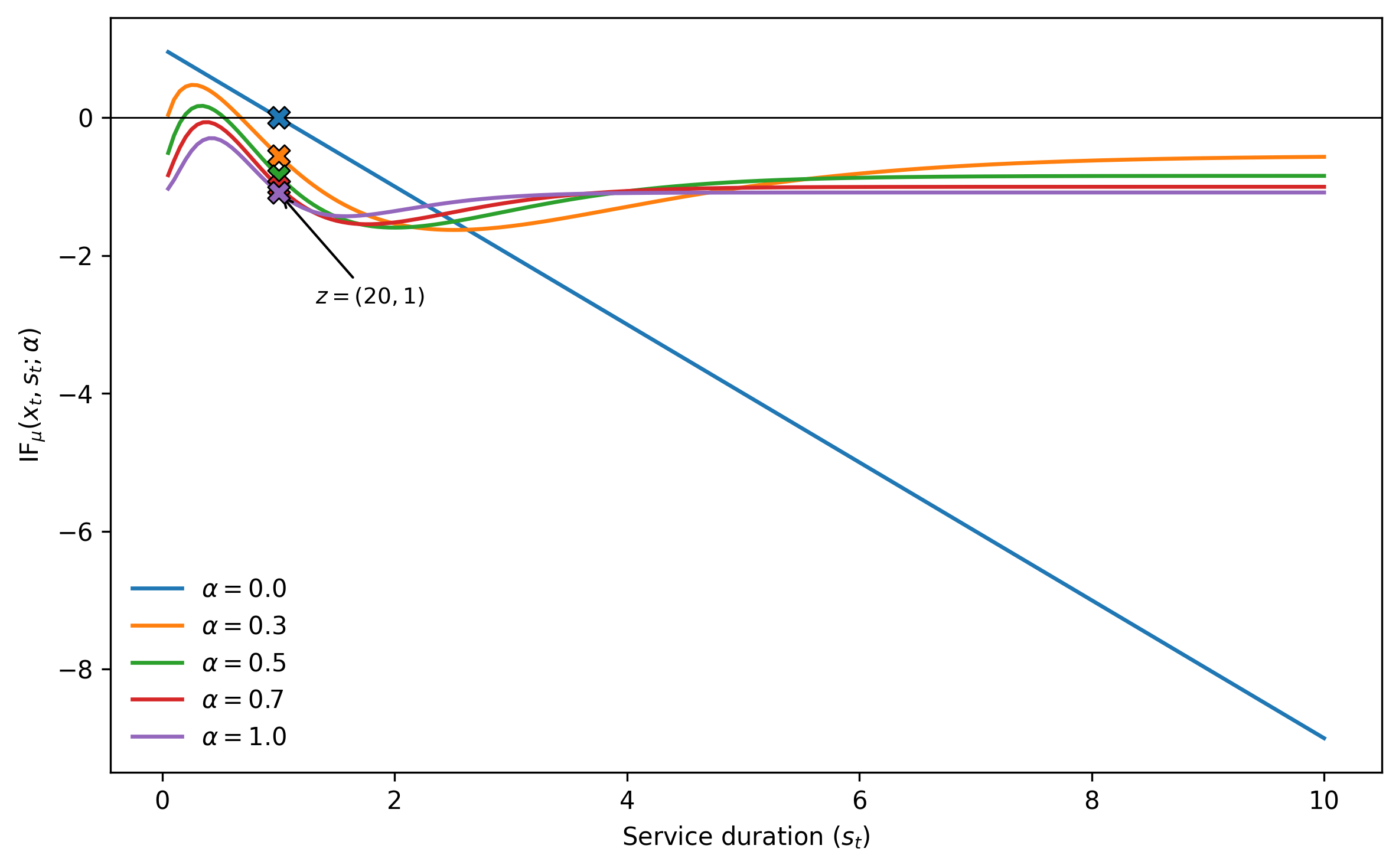}
    		\caption{$x_t=2.0$}
    		\label{fig:FAR_2}
    	\end{subfigure}
    	
    	\caption{Influence function of the MDPDE of the $M/M/1$ queueing model for different value of tuning parameters}
    	\label{Fig2}
    \end{figure}
  
 \noindent   Figure~\ref{Fig2} illustrates the influence functions of the minimum density power divergence estimators (MDPDEs) of the arrival rate $\lambda$ and the service rate $\mu$ in the $M/M/1$ queueing model for different values of the tuning parameter $\alpha$. The first two panels, Figures~\ref{fig:FTS_1} and \ref{fig:FST_2}, show the influence functions as the arrival count $x_t$ varies while the service duration is fixed at $s_t=1.5$. The remaining two panels, Figures~\ref{fig:FAR_1} and \ref{fig:FAR_2}, display the corresponding influence functions as the service duration $s_t$ varies while the arrival count is fixed at $x_t=2$. The marked points represent the influence-function values evaluated at two selected contamination observations. The first point $z=(2,8)$ , represents an observation with only two arrivals during an unusually long service period of eight time units. The second point $z=(20,1)$, represents an observation with twenty arrivals during a service period of one time unit. The plots reveal a clear contrast between the maximum likelihood estimator (MLE), corresponding to $\alpha=0$, and the MDPDEs with $\alpha>0$. For the MLE, the influence functions are unbounded. Specifically, for the parameter values $\lambda_0=2$ and $\mu_0=1$, they reduce to
    \[
    \operatorname{IF}{\lambda}(x_t,s_t;0)=x_t-2s_t,
    \qquad
    \operatorname{IF}{\mu}(x_t,s_t;0)=1-s_t.
    \]
    Consequently, the influence function for estimating $\lambda$ increases without bound in magnitude as $x_t$ increases, whereas the influence function for estimating $\mu$ decreases without bound in magnitude as $s_t$ increases. In contrast,  for positive values of $\alpha$, the density-weighting factor  $f_{\boldsymbol{\theta}}^\alpha(x_t,s_t)$ gives less importance to observations that have a low probability under the assumed model. Consequently, the influence functions of the MDPDEs remain bounded as the arrival count or service duration becomes extreme, provided the sensitivity matrix is non singular. The marked contamination points show that extreme observations can have a large effect on the MLE. In contrast, the MDPDE with $\alpha>0$ reduces the effect of such observations and provides more stable estimates. Thus, the MDPDE is more robust than the MLE under extreme contamination. The tuning parameter $\alpha$ controls the extent to which observations with low probability under the assumed model influence the estimates.
    
  We now establish mathematically that the influence function of the MDPDE is bounded for every $\alpha>0$ in the $M/M/1$ queueing model. The proof follows by first establishing the boundedness of the density-weighted score and then using the non singularity of the sensitivity matrix.
   
    \begin{theorem}\label{Th4.2} Consider the $M/M/1$ queueing model with parameter vector
    	$\boldsymbol{\theta}=(\lambda,\mu)^T$, where $\lambda,\mu>0$.
    	For a fixed $\alpha>0$, suppose that
    	$\boldsymbol J_\alpha(\boldsymbol{\theta}_0)$ is nonsingular at
    	$\boldsymbol{\theta}_0=(\lambda_0,\mu_0)^T$.
    	Then the influence function of the MDPDE, $\operatorname{IF}_{\alpha}(x,s)
    	=
    \boldsymbol	J_\alpha^{-1}(\boldsymbol{\theta}_0)
    {\boldsymbol\Psi}_{\alpha}
    	(x,s;\boldsymbol{\theta}_0),$ is bounded over the observation space
    	${Z}=\{0,1,2,\ldots\}\times(0,\infty)$. That is,
    	\[
    	\sup_{\substack{x\in\{0,1,2,\ldots\}\\s>0}}
    	\left\|
    	\operatorname{IF}_{\alpha}(x,s)
    	\right\|<\infty.
    	\]
    	\end{theorem}

  \begin{proof}
  Let $\boldsymbol{\theta}_0=(\lambda_0,\mu_0)^T$, where
  $\lambda_0,\mu_0>0$. Define $a=\lambda_0+\mu_0$ and
  $r=\lambda_0/a<1$. The influence function of the MDPDEs, is  $\operatorname{IF}_{\alpha}(x,s)
  =
  \boldsymbol J_\alpha^{-1}(\boldsymbol{\theta}_0)
  {\boldsymbol\Psi}_{\alpha}
  (x,s;\boldsymbol{\theta}_0)$, where $  {\boldsymbol\Psi}_{\alpha}
  (x,s;\boldsymbol{\theta}_0)= \boldsymbol{U}_{\boldsymbol{\theta}_0}(x_t,s_t)
  f_{\boldsymbol{\theta}_0}^{\alpha}(x_t,s_t)
  -\boldsymbol{\xi}_\alpha(\boldsymbol{\theta}_0) $. We now  prove that the influence function is bounded.  The joint mass density at the true parameter
  $\boldsymbol{\theta}_0$ is given by $f_{\boldsymbol{\theta}_0}(x,s)
  =\frac{\mu_0\lambda_0^x s^x}{x!}e^{-as}$.	The score vector is
  	\[
  	\mathbf{U}_{\boldsymbol{\theta}_0}(x,s)
  	=
  	\begin{pmatrix}
  		x/\lambda_0-s\\
  		1/\mu_0-s
  	\end{pmatrix}.
  	\]
  	\noindent	For $\alpha>0$, consider $Q_k(x,s)=
  	\frac{\lambda_0^{\alpha x}}{(x!)^\alpha}
  	s^{\alpha x+k}e^{-\alpha as},
  	\quad k=0,~1.$ For $x\geq1$, maximizing $Q_k(x,s)$ with respect to $s>0$ gives
  	\[
  	\sup_{s>0}Q_k(x,s)
  	=
  	\frac{\lambda_0^{\alpha x}}{(x!)^\alpha}
  	\left(\frac{x+k/\alpha}{a}\right)^{\alpha x+k}
  	e^{-\alpha x-k}.
  	\]
\noindent	Using Stirling's inequality
  	$x!\geq(x/e)^x$, we obtain
  	\[
  	\sup_{s>0}Q_k(x,s)
  	\leq
  	r^{\alpha x}
  	\left(\frac{x+k/\alpha}{a}\right)^k,
  	\qquad k=0,1.
  	\]
  	Since $0<r<1$, the sequences
  	$r^{\alpha x}$ and $(x+1/\alpha)r^{\alpha x}$
  	are bounded. For $x=0$, the corresponding functions
  	$e^{-\alpha as}$ and $se^{-\alpha as}$ are also bounded.
  	Consequently,
  	\[
  		\sup_{\substack{x \geq 0 \\ s > 0}}
  	\left\|
  	\mathbf{U}_{\boldsymbol{\theta}_0}(x,s)
  	f_{\boldsymbol{\theta}_0}^{\alpha}(x,s)
  	\right\|<\infty.
  	\]
  	
\noindent  	It follows that the centering vector
  	\[
  	\boldsymbol{\xi}_{\alpha}(\boldsymbol{\theta}_0)
  	=
  	E_{\boldsymbol{\theta}_0}
  	\left[
  	\mathbf{U}_{\boldsymbol{\theta}_0}(X,S)
  	f_{\boldsymbol{\theta}_0}^{\alpha}(X,S)
  	\right]
  	\]
  	is finite. Hence, by the definition of the estimating function,
  	\[
  		\sup_{\substack{x \geq 0 \\ s > 0}}
  	\left\|
  	{\bm\Psi}_{\alpha}
  	(x,s;\boldsymbol{\theta}_0)
  	\right\|<\infty.
  	\]
  	
  \noindent	Finally, since $\boldsymbol J_\alpha(\boldsymbol{\theta}_0)$ is
  	non singular, its inverse has finite norm. Therefore,
  	\[
  	\begin{aligned}
  	\sup_{\boldsymbol{\theta}_0\in \boldsymbol\Theta}	\sup_{\substack{x \geq 0 \\ s > 0}}
  		\left\|\operatorname{IF}_{\alpha}(x,s)\right\|
  		&=
  			\sup_{\substack{x \geq 0 \\ s > 0}}
  		\left\|
  		\bm J_\alpha^{-1}(\boldsymbol{\theta}_0)
  		{\bm\Psi}_{\alpha}(x,s;\boldsymbol{\theta}_0)
  		\right\|\\
  		&\leq
  		\left\|\bm J_\alpha^{-1}(\boldsymbol{\theta}_0)\right\|
  			\sup_{\substack{x \geq 0 \\ s > 0}}
  		\left\|{\bm\Psi}_{\alpha}
  		(x,s;\boldsymbol{\theta}_0)\right\|\\
  		&<\infty.
  	\end{aligned}
  	\]
  	Thus, the influence function of the MDPDE is bounded
  	over ${Z}=\{0,1,2,\ldots\}\times(0,\infty)$
  	for every fixed $\alpha>0$.
  \end{proof}
 
 \begin{remark}
 The influence-function approach has been widely used to study the robustness of estimators under contamination. Basu et al. \cite{basu2017wald} investigated the influence-function properties of the minimum density power divergence estimator in logistic regression. Related discussions on the interpretation of influence functions and the effects of response contamination can be found in Pregibon \cite{pregibon1982resistant}, Copas \cite{copas1988binary}, and Ghosh and Basu \cite{ghosh2013robust}.
 
 In the present $M/M/1$ queueing model, contamination can occur in the observed pair $(X,S)$, where $X$ denotes the number of arrivals during a service period and $S$ denotes the service duration. Since the arrival count can be arbitrarily large and
 the service duration can take any positive value, we examine
 the influence function under extreme arrival counts and
 unusually long service duration. The influence function of
 the MLE is unbounded, whereas that of the MDPDE remains
 bounded for $\alpha>0$, provided that the sensitivity matrix
 is non singular. Thus, the MDPDE offers a robustness advantage
 over the MLE under extreme contamination. The numerical
 results in Figure~\ref{Fig2} illustrate this difference for
 selected contamination points and different values of the
 tuning parameter $\alpha$.
 \end{remark}
    
   \subsection{Influence Function of the Wald-Type Test Statistics}
   
   We now investigate the robustness of the proposed Wald-type test statistic defined in this model in Definition~3.1 through influence-function analysis. This analysis examines the sensitivity of the test statistic to a small amount of contamination in the observed data. Influence functions have been widely used to study the robustness of estimators and hypothesis-testing procedures; see, for example, Hampel et al. \cite{hampel1986robust}, Rousseeuw and Ronchetti~\cite{ronchetti1979influence}, and Basu et al.\cite{basu2017wald}. Ignoring the multiplicative factor $2$, we define the statistical functional corresponding to the Wald-type test statistic as
   \begin{equation}
   	W_\alpha(G)
   	=
   	\bigl[ \bm M^T \bm T_\alpha(G)-\boldsymbol m\bigr]^T
   	\notag
   	\times
   	\bigl[ \bm M^T \bm\Sigma_\alpha(\bm T_\alpha(G)) \bm M\bigr]^{-1}
   	\notag\times
   	\bigl[\bm M^T \bm T_\alpha(G)-\boldsymbol m\bigr],
   	\label{rob31}
   \end{equation}
   where $G$ denotes the joint distribution of the observation $Z=(X,S)$, $\bm T_\alpha(G)$ is the minimum density power divergence estimator (MDPDE) functional and $\bm\Sigma_\alpha$ is the asymptotic covariance matrix associated with the MDPDE. Here, $X$ denotes the number of arrivals during a service period and $S$ denotes the corresponding service duration. To investigate the effect of contamination, consider the $\varepsilon$-contaminated distribution $ G_\varepsilon=(1-\varepsilon)G_0+\varepsilon\Delta_z,$ where $G_0$ is the model distribution under the null hypothesis, $\Delta_z$ is the point-mass distribution at the contamination point $z=(x,s)$, and $\varepsilon$ is the contamination proportion. The first-order influence function of the Wald-type test functional is defined as
  \begin{align}
  	\operatorname{IF}(z,W_\alpha,G)
  	&=
  	\left.
  	\frac{\partial W_\alpha(G_\varepsilon)}
  	{\partial\varepsilon}
  	\right|_{\varepsilon=0}
  	\notag\\
  	&=
  	2\bigl[\bm M\bm T_\alpha(G)-\boldsymbol m\bigr]^T
  	\bigl[\bm M^T\bm\Sigma_\alpha(\bm T_\alpha(G))\bm M\bigr]^{-1}
  	\bm M^T\operatorname{IF}(z,\bm T_\alpha,G)
  	\notag\\
  	&\quad+
  	\bigl[\bm M \bm T_\alpha(G)-\boldsymbol m\bigr]^T
  	\left. 
  	\frac{\partial \bm A_\alpha(\varepsilon)}
  	{\partial\varepsilon}
  	\right|_{\varepsilon=0}
  	\bigl[\bm M \bm T_\alpha(G)-\boldsymbol m\bigr],
  	\label{rob32}
  \end{align} where 
  $A_\alpha(\varepsilon)
  =
  \bigl[\bm M^T\Sigma_\alpha(\bm T_\alpha(G_\varepsilon))\bm M\bigr]^{-1}.$ Let $\boldsymbol\theta_0=(\lambda_0,\mu_0)^T$ denote the true parameter vector under the null hypothesis $ H_0:\bm M^T\boldsymbol\theta=\boldsymbol m,$
   so that $\bm M^T\boldsymbol\theta_0=\boldsymbol m$. Under the model distribution $G_0$, Fisher consistency gives $\bm T_\alpha(G_0)=\boldsymbol\theta_0$. Consequently, $\bm M^T\bm T_\alpha(G_0)-\boldsymbol m=\boldsymbol 0.$
   Since the Wald-type functional is quadratic in this difference, its first-order influence function vanishes at the null hypothesis
   \begin{equation}
   	\operatorname{IF}(z,W_\alpha,G_0)=0.
   	\label{rob33}
   \end{equation}
   This result holds for every admissible contamination point $z=(x,s)$, provided the functional is differentiable and the covariance matrix appearing in the Wald statistic is well-defined and non-singular.
   
 \noindent  The vanishing of the first-order influence function does not, however, establish the robustness of the proposed test. In particular, it cannot distinguish the MDPDE-based Wald-type test from the classical Wald test obtained when $\alpha=0$, for which the underlying estimator is the maximum likelihood estimator (MLE). This limitation of first-order influence-function analysis motivates the study of the second-order influence function, as discussed in the literature on robust hypothesis testing; see Rousseeuw and Ronchetti\cite{ronchetti1979influence}, Toma and Broniatowski \cite{toma2011dual}, and Basu et al.\cite{basu2017wald}.  The second-order influence function of the Wald-type test statistic
at the null model is defined as
\begin{align}
	\operatorname{IF}_2(z,W_\alpha,G)
	&=
	\left.
	\frac{\partial^2 W_\alpha(G_\varepsilon)}
	{\partial\varepsilon^2}
	\right|_{\varepsilon=0}
	\notag\\
	&=
	2\bigl[\bm M \bm T_\alpha(G)-\boldsymbol m\bigr]^T
	\bigl[\bm M^T \bm\Sigma_\alpha(\bm T_\alpha(G)) \bm M\bigr]^{-1}
\bm	M^T\operatorname{IF}_2(z,\bm T_\alpha,G)
	\notag\\
	&\quad+
	2\operatorname{IF}(z,\bm T_\alpha,G)^T
	\bm M\bigl[\bm M^T \bm \Sigma_\alpha(\bm T_\alpha(G))\bm M\bigr]^{-1}
\bm 	M^T\operatorname{IF}(z,\bm T_\alpha,G)
	\notag\\
	&\quad+
	4\bigl[\bm M^T\operatorname{IF}(z,\bm T_\alpha,G)\bigr]^T
	\left.
	\frac{\partial \bm  A_\alpha(\varepsilon)}
	{\partial\varepsilon}
	\right|_{\varepsilon=0}
	\bigl[\bm M \bm T_\alpha(G)-\boldsymbol m\bigr]
	\notag\\
	&\quad+
	\bigl[\bm M \bm T_\alpha(G)-\boldsymbol m\bigr]^T
	\left.
	\frac{\partial^2 \bm  A_\alpha(\varepsilon)}
	{\partial\varepsilon^2}
	\right|_{\varepsilon=0}
	\bigl[\bm M \bm T_\alpha(G)-\boldsymbol m\bigr],
	\label{eq:wald_if_second_general}
\end{align}
where $\boldsymbol A_\alpha(\varepsilon)
=
\bigl[
\bm M^T\Sigma_\alpha(\bm T_\alpha(G_\varepsilon))\bm M
\bigr]^{-1}.$  Under the null hypothesis $H_0:\bm M^T\boldsymbol{\bm \theta}_0=\boldsymbol m$,
where $\boldsymbol{\theta}_0=(\lambda_0,\mu_0)^T$ is the true parameter
vector of the $M/M/1$ queueing model. Fisher consistency implies that
$\bm T_\alpha(G_0)=\boldsymbol{\theta}_0$, and hence
$\bm M \bm T_\alpha(G_0)-\boldsymbol m=\boldsymbol 0$.
Consequently, the second-order influence function of the proposed
Wald-type test statistic simplifies to the expression stated in the
following theorem. This result provides a theoretical basis for
investigating the robustness of the proposed test through the
boundedness of its second-order influence function.

\begin{theorem}\label{Th4.1}
	Consider the Wald-type test statistic defined in Definition~3.1
	for the $M/M/1$ queueing model. Under the null hypothesis
	$H_0: \boldsymbol M^T\boldsymbol{\theta}_0=\boldsymbol m$, where
	$\boldsymbol{\theta}_0=(\lambda_0,\mu_0)^T$ is the true parameter
	vector, the second-order influence function of the Wald-type test
	statistic at the null model distribution $G_0$ is given by
	\begin{align}
		\operatorname{IF}_2(z,W_\alpha,G_0)
		={}&
		2\operatorname{IF}(z,\boldsymbol T_\alpha,G_0)^T \boldsymbol M
		\bigl[ \boldsymbol M^T\boldsymbol \Sigma_\alpha(\boldsymbol{\theta}_0)\boldsymbol M\bigr]^{-1}
		\notag\times \boldsymbol M^T\operatorname{IF}(z,\boldsymbol T_\alpha,G_0).
		\label{eq:wald_if_theorem}
	\end{align}
	Equivalently, using
	\[
	\operatorname{IF}(z,\boldsymbol T_\alpha,G_0)
	=
\boldsymbol	J_\alpha^{-1}(\boldsymbol{\theta}_0)
	\boldsymbol{\Psi}_\alpha(z;\boldsymbol{\theta}_0),
	\]
	we obtain
	\begin{align}
		\operatorname{IF}_2(z,W_\alpha,G_0)
		={}&
		2\boldsymbol{\Psi}_\alpha(z;\boldsymbol{\theta}_0)^T
		\boldsymbol J_\alpha^{-T}(\boldsymbol{\theta}_0) \boldsymbol M
		\notag\times
		\bigl[\boldsymbol M^T\boldsymbol\Sigma_\alpha(\boldsymbol{\theta}_0) \boldsymbol M\bigr]^{-1}
		\boldsymbol M^T \boldsymbol J_\alpha^{-1}(\boldsymbol{\theta}_0)
		\boldsymbol{\Psi}_\alpha(z;\boldsymbol{\theta}_0).
		\label{eq:wald_if_theorem_mdpde}
	\end{align}
\end{theorem}
\noindent Theorem \ref{Th4.1} provides an expression for the second-order influence function of the proposed Wald-type test statistic in terms of the influence function of the MDPDE. This expression allows us to investigate the robustness of the test against contamination. In particular, when the influence function of the MDPDE is bounded for a fixed $\alpha>0$, the second-order influence function of the corresponding Wald-type test statistic is also bounded, provided the relevant covariance matrix is nonsingular. This observation is formalized in the following corollary.
\begin{corollary}
	Consider the Wald-type test statistic for the $M/M/1$ queueing
	model defined in Definition~\ref{Df3.1}. Suppose that the null hypothesis
	$H_0:\boldsymbol M^T\boldsymbol{\theta}_0=\boldsymbol m$ holds.
	For any fixed $\alpha>0$, assume that the influence function of
	the MDPDE is bounded over the contamination space as established in \ref{Th4.2}, where
	\[
	\mathcal Z
	=
	\{(x,s):x\in\{0,1,2,\ldots\},\ s>0\}.
	\]
Furthermore, suppose that the matrices
	$\boldsymbol J_\alpha(\boldsymbol{\theta}_0)$ and
	$\boldsymbol M^T\boldsymbol\Sigma_\alpha(\boldsymbol{\theta}_0)
	\boldsymbol M$ are non-singular. Then the second-order influence function of the Wald-type test statistic is bounded over
	$\mathcal Z$, that is,
	\[
	\sup_{z\in\mathcal Z}
	\left|
	\operatorname{IF}_2(z,W_\alpha,G_0)
	\right|<\infty.
	\]
\end{corollary}

\begin{proof}
	By Theorem~4.2, the second-order influence function can be
	expressed as
	\begin{align*}
		\operatorname{IF}_2(z,W_\alpha,G_0)
		={}&
		2\operatorname{IF}(z,\boldsymbol T_\alpha,G_0)^T
		\boldsymbol B_\alpha
		\operatorname{IF}(z,\boldsymbol T_\alpha,G_0),
	\end{align*}
	where
	\[
	\boldsymbol B_\alpha
	=
	\boldsymbol M
	\left[
	\boldsymbol M^T
	\boldsymbol\Sigma_\alpha(\boldsymbol{\theta}_0)
	\boldsymbol M
	\right]^{-1}
	\boldsymbol M^T.
	\]
	For each fixed $\alpha>0$, the matrix
	$\boldsymbol B_\alpha$ is finite and does not depend on the
	contamination point $z$. By the matrix-norm inequality,
	\[
	\begin{aligned}
		\left|\operatorname{IF}_2(z,W_\alpha,G_0)\right|
		\leq{}&
		2\|\boldsymbol B_\alpha\|
		\left\|
		\operatorname{IF}(z,\boldsymbol T_\alpha,G_0)
		\right\|^2.
	\end{aligned}
	\]
	By the assumed boundedness of the MDPDE influence function,
	there exists a finite constant $C_\alpha$ such that
	\[
	\sup_{z\in\mathcal Z}
	\left\|
	\operatorname{IF}(z,\boldsymbol T_\alpha,G_0)
	\right\|
	\leq C_\alpha<\infty.
	\]
	Consequently,
	\[
	\sup_{z\in\mathcal Z}
	\left|
	\operatorname{IF}_2(z,W_\alpha,G_0)
	\right|
	\leq
	2\|\boldsymbol B_\alpha\|C_\alpha^2<\infty.
	\]
	This completes the proof.
\end{proof}
    
\begin{figure}[H]
    	\centering
    	
    	\begin{subfigure}{0.48\textwidth}
    		\centering
    		\includegraphics[width=\linewidth]{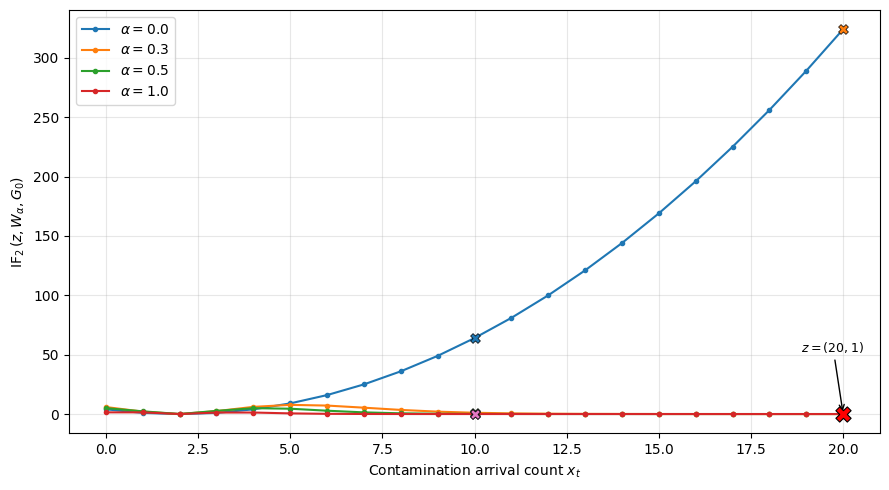}
    		\caption{The arrival count $x_t$ varies with service duration fixed at $s_t=1$}
    		\label{fig_3(a)}
    	\end{subfigure}
    	\hfill
    	\begin{subfigure}{0.48\textwidth}
    		\centering
    		\includegraphics[width=\linewidth]{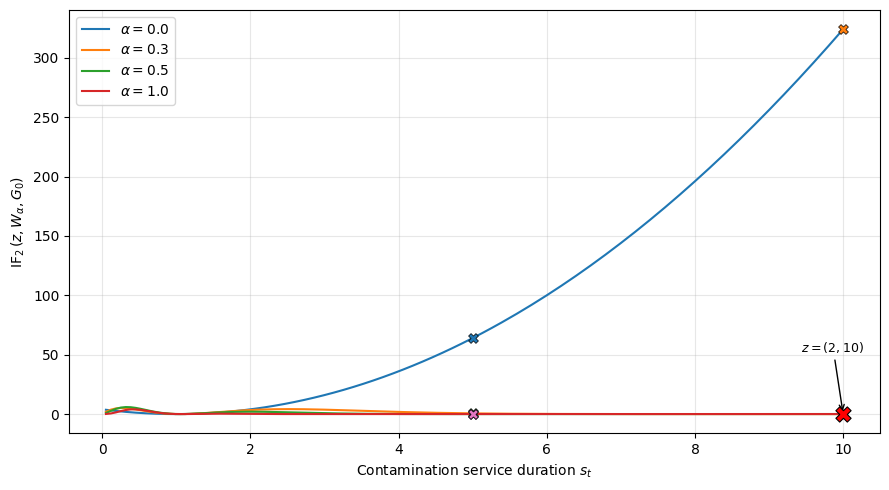}
    		\caption{The service duration $s_t$ varies with
    			arrival count fixed at $x_t=2$}
    		\label{fig_3(b)}
    	\end{subfigure}
    	
    	\caption{Second-order influence functions of the Wald-type test statistic for different values of $\alpha$ in the $M/M/1$ queueing
    		model.}
    	\label{fig:wald_second_order_if}
    \end{figure}

\noindent Note that the second-order influence function of the proposed Wald-type test statistic is a quadratic function of the influence function of the corresponding MDPDE. Consequently, under the regularity and non-singularity conditions stated in Theorem 4.2, the second-order influence function remains bounded over the contamination space $z=(x_t,s_t)$, where $x_t\in{0,1,2,\ldots}$ and $s_t>0$, for every $\alpha>0$. In contrast, the second-order influence function of the classical MLE-based Wald-type test, corresponding to $\alpha=0$, is unbounded as the arrival count $x_t$ or the service duration $s_t$ tends to infinity. Figures~$\mathrm{A}$ and~$\mathrm{B}$ illustrate these robustness properties by plotting the second-order influence function against the arrival count $x_t$, with $s_t=1$ fixed, and against the service duration $s_t$, with $x_t=2$ fixed, respectively. The curves corresponding to positive values of $\alpha$ remain bounded, whereas the curve corresponding to $\alpha=0$ increases markedly as the contamination becomes more extreme. The contamination points $z=(20,1)$ in Figure~\ref{fig_3(a)} and $z=(2,10)$ in Figure~\ref{fig_3(b)} are explicitly indicated by arrows on the $\alpha=0.5$ curves. These results illustrate the robustness of the proposed MDPDE-based Wald-type test compared with the classical MLE-based Wald test.   
    
  \subsection{Level and Power Influence Functions}
  \label{subsec:level_power_influence}
  
  We now investigate the robustness of the proposed MDPDE-based
  Wald-type tests for the $M/M/1$ queueing model through the stability
  of their Type-I and Type-II error probabilities, which are two
  important components in assessing the performance of a testing
  procedure. In particular, we study the local stability of the
  asymptotic level and power through the corresponding influence
  function analysis. The finite-sample level and power of the proposed
  Wald-type tests are generally difficult to evaluate explicitly.
  Moreover, although the tests are consistent against fixed
  alternatives, their asymptotic power under contiguous alternatives
  provides a useful framework for investigating local robustness.
  Accordingly, following the general approach of Hampel et al. \cite{hampel1986robust} and Ghosh et al. \cite{ghosh2016influence}, we study the influence function of the
  asymptotic level under the null hypothesis and the asymptotic power  under a sequence of contiguous alternatives.
  
  Let $\boldsymbol{\theta}=(\lambda,\mu)^T$ denote the parameter
  vector of the $M/M/1$ queueing model, where $\lambda$ and $\mu$
  represent the arrival and service rates, respectively. We consider the null hypothesis $ H_0:\boldsymbol{M}^T\boldsymbol{\theta}_0=\boldsymbol{m},$
  where $\boldsymbol{M}$ is a $2\times r$ matrix of rank $r$.
  Let $ \boldsymbol{\theta}_n
  =
  \boldsymbol{\theta}_0+\frac{\boldsymbol{d}}{\sqrt{n}},$ where $\boldsymbol{d}\in\mathbb{R}^2$ is a fixed vector, denote a
  sequence of contiguous alternatives approaching the null parameter
  $\boldsymbol{\theta}_0$ as $n\to\infty$.
  In particular, assuming that the contamination proportion tends to zero at the same rate as the contiguous alternatives approach the  null hypothesis, we consider the following contaminated
  distribution for studying the stability of power:
  \begin{equation}
  	G^P_{n,\varepsilon,w}
  	=
  	\left(1-\frac{\varepsilon}{\sqrt{n}}\right)
  	G_{\boldsymbol{\theta}_n}
  	+
  	\frac{\varepsilon}{\sqrt{n}}\Delta_w,
  	\label{rob34}
  \end{equation}
  where $\varepsilon\geq 0$ denotes the contamination magnitude,
  $\Delta_w$ is the point-mass distribution at the contamination
  point $w=(x_t,s_t)$, with
  $x_t\in\{0,1,2,\ldots\}$ and $s_t>0$, and
  $G_{\boldsymbol{\theta}_n}$ denotes the joint model distribution
  under the parameter $\boldsymbol{\theta}_n$. The contaminated distribution for studying the stability of the asymptotic level is obtained by setting $\boldsymbol{d}=\boldsymbol{0}$
  in \eqref{rob34}, yielding
  \begin{equation}
  	G^L_{n,\varepsilon,w}
  	=
  	\left(1-\frac{\varepsilon}{\sqrt{n}}\right)
  	G_{\boldsymbol{\theta}_0}
  	+
  	\frac{\varepsilon}{\sqrt{n}}\Delta_w.
  	\label{rob35}
  \end{equation}
   Let $W_{n,\alpha}$ denote the proposed Wald-type test statistic
  based on the MDPDE with tuning parameter $\alpha\geq 0$, and let
  $\gamma\in(0,1)$ denote the nominal significance level. The critical
  value is denoted by
  $c_\gamma=\chi^2_{r,1-\gamma}$, where
  $\chi^2_{r,1-\gamma}$ is the $(1-\gamma)$-quantile of the central
  chi-square distribution with $r$ degrees of freedom. We define the
  asymptotic level under contamination as
  \begin{equation}
  	\gamma_\alpha(\varepsilon,w)
  	=
  	\lim_{n\to\infty}
  	P_{G^L_{n,\varepsilon,w}}
  	\left(W_{n,\alpha}>c_\gamma\right),
  	\label{eq:asymptotic_level}
  \end{equation}
  and the asymptotic power under the sequence of contiguous
  alternatives as
  \begin{equation}
  	\pi_\alpha(\boldsymbol{\theta}_n,\varepsilon,w)
  	=
  	\lim_{n\to\infty}
  	P_{G^P_{n,\varepsilon,w}}
  	\left(W_{n,\alpha}>c_\gamma\right).
  	\label{eq:asymptotic_power}
  \end{equation}
  These quantities provide the basis for defining the level and power influence functions of the proposed MDPDE-based Wald-type tests for the $M/M/1$ queueing model.

 \begin{definition}
 	\label{def:LIF_PIF_MM1}
 	The level influence function (LIF) and the power influence
 	function (PIF) of the proposed MDPDE-based Wald-type test
 	statistic $W_{n,\alpha}$ for the $M/M/1$ queueing model
 	are defined, respectively, as
 	\begin{align}
 		&\operatorname{LIF}
 		\left(w;W_{n,\alpha},G_{\boldsymbol{\theta}_0}\right)
 		=
 		\left.
 		\frac{\partial}{\partial\varepsilon}
 		\gamma_\alpha(\varepsilon,w)
 		\right|_{\varepsilon=0},
 		\label{rob38}\\[6pt]
 		&\operatorname{PIF}
 		\left(w;W_{n,\alpha},G_{\boldsymbol{\theta}_0}\right)
 		=
 		\left.
 		\frac{\partial}{\partial\varepsilon}
 		\pi_\alpha(\boldsymbol{\theta}_n,\varepsilon,w)
 		\right|_{\varepsilon=0},
 		\label{rob39}
 	\end{align}
 	where $w=(x_t,s_t)$ denotes the contamination point,
 	$G_{\boldsymbol{\theta}_0}$ represents the joint
 	distribution of the $M/M/1$ queueing model under the
 	null hypothesis and $\varepsilon$ denotes the
 	contamination magnitude.
 \end{definition}
 \noindent The level influence function measures the first-order
 effect of infinitesimal contamination on the asymptotic
 Type-I error probability of the proposed Wald-type test.
 Similarly, the power influence function quantifies the
 local sensitivity of the asymptotic power under a
 sequence of contiguous alternatives. A detailed
 discussion of the interpretation of these influence
 functions and their relationship with the influence
 function of general Wald-type test statistics can be
 found in Ghosh et al.~\cite{ghosh2016influence}.
 In the following, we derive the expressions for the
 level and power influence functions of the proposed
 MDPDE-based Wald-type tests for the $M/M/1$ queueing
 model, under the regularity conditions required for
 establishing the asymptotic distribution of the MDPDE.

   \begin{theorem}
   	\label{thm:asymptotic_wald_mm1}
   	Suppose that the regularity conditions required for the asymptotic
   	normality of the MDPDE and the consistency of its estimated
   	asymptotic covariance matrix hold. Consider the sequence of
   	contiguous alternatives
   	\[
   	\boldsymbol{\theta}_n
   	=
   	\boldsymbol{\theta}_0+\frac{\boldsymbol{d}}{\sqrt{n}},
   	\]
   	together with the contaminated distribution defined equation (\ref{rob34}), the following results hold.

   	\begin{enumerate}
   		\item[(i)] Under $G^P_{n,\varepsilon,w}$, the Wald-type statistic
   		$W_{n,\alpha}$ converges in distribution to a noncentral
   		chi-square distribution with $r$ degrees of freedom and
   		non-centrality parameter
   		\[
   			\begin{aligned}
   				\delta_\alpha(\varepsilon,w)
   				={}&
   				\widetilde{\boldsymbol{d}}_{\varepsilon,w,\alpha}^{T}
   				\boldsymbol{M}
   				\left[
   				\boldsymbol{M}^{T}
   				\boldsymbol{\Sigma}_\alpha(\boldsymbol{\theta}_0)
   				\boldsymbol{M}
   				\right]^{-1}
   				\boldsymbol{M}^{T}
   				\widetilde{\boldsymbol{d}}_{\varepsilon,w,\alpha}.
   			\end{aligned}
   		\]
   		Consequently,
   		\[
   		W_{n,\alpha}
   		\xrightarrow{d}
   		\chi_r^2\big(\delta_\alpha(\varepsilon,w)\big).
   		\]
   		
   		\item[(ii)] The asymptotic power under the contaminated distribution
   		is given by
   		\[
   		\begin{aligned}
   			\pi_\alpha(\boldsymbol{\theta}_n,\varepsilon,w)
   			&=
   			P\left\{
   			\chi_r^2\big(\delta_\alpha(\varepsilon,w)\big)
   			>c_\gamma
   			\right\}\\
   			&=
   			\sum_{v=0}^{\infty}
   			C_v(\boldsymbol{t}_{\varepsilon,w,\alpha},
   			\boldsymbol{A}_\alpha)
   			P\left\{\chi_{r+2v}^2>c_\gamma\right\},
   		\end{aligned}
   		\]
   		where
   		\[
   		c_\gamma=\chi^2_{r,1-\gamma},
   		\qquad
   		\boldsymbol{t}_{\varepsilon,w,\alpha}
   		=
   		\boldsymbol{M}^{T}
   		\widetilde{\boldsymbol{d}}_{\varepsilon,w,\alpha},
   		\]
   		\[
   		\boldsymbol{A}_\alpha
   		=
   		\left[
   		\boldsymbol{M}^{T}
   		\boldsymbol{\Sigma}_\alpha(\boldsymbol{\theta}_0)
   		\boldsymbol{M}
   		\right]^{-1},
   		\]
   		and
   		\[
   		C_v(\boldsymbol{t},\boldsymbol{A})
   		=
   		\exp\left(-\frac12\boldsymbol{t}^{T}
   		\boldsymbol{A}\boldsymbol{t}\right)
   		\frac{\left(\frac12\boldsymbol{t}^{T}
   			\boldsymbol{A}\boldsymbol{t}\right)^v}{v!}.
   		\]
  	Here, $\chi_r^2(\delta)$ denotes a non-central chi-square random variable with $r$ degrees of freedom and non centrality parameter
   		$\delta$, whereas $\chi_{r+2v}^2$ denotes a central chi-square
   		random variable with $r+2v$ degrees of freedom.
   	\end{enumerate}
   \end{theorem}
  
   \begin{proof}
   	Under the null hypothesis
   	\[
   	H_0:\boldsymbol{M}^T\boldsymbol{\theta}_0=\boldsymbol{m},
   	\]
   	the Wald-type statistic defined in \eqref{ro19} is given by
   	\begin{align}
   		W_{n,\alpha}
   		={}&n
   		(\boldsymbol{M}^T\widehat{\boldsymbol{\theta}}_\alpha-\boldsymbol{m})^T
   		\left[
   		\boldsymbol{M}^T
   		\boldsymbol{\Sigma}_\alpha(\widehat{\boldsymbol{\theta}}_\alpha)
   		\boldsymbol{M}
   		\right]^{-1}
   		(\boldsymbol{M}^T\widehat{\boldsymbol{\theta}}_\alpha-\boldsymbol{m}).
   		\label{rob40}
   	\end{align}
   	Adding and subtracting the population MDPDE functional
   	$\boldsymbol{\theta}_n^*
   	=\boldsymbol T_\alpha(G^P_{n,\varepsilon,w})$, and using
   	$\boldsymbol{M}^T\boldsymbol{\theta}_0=\boldsymbol{m}$, we can write
   	\begin{align}
   		W_{n,\alpha}
   		={}&
   		\boldsymbol{Z}_n^T
   		\left[
   		\boldsymbol{M}^T
   		\boldsymbol{\Sigma}_\alpha(\widehat{\boldsymbol{\theta}}_\alpha)
   		\boldsymbol{M}
   		\right]^{-1}
   		\boldsymbol{Z}_n,
   		\label{rob41}
   	\end{align}
   	where
   	\[
   	\begin{aligned}
   		\boldsymbol{Z}_n
   		={}&
   		\sqrt{n}(\boldsymbol{M}^T
   		\widehat{\boldsymbol{\theta}}_\alpha-\boldsymbol{m}).
   	\end{aligned}
   	\]
 By the definition of the influence function and the contiguous
   	contamination scheme, we have
   	\begin{equation}
   		\sqrt{n}(\boldsymbol{\theta}_n^*-\boldsymbol{\theta}_0)
   		=
   		\boldsymbol{d}
   		+\varepsilon\operatorname{IF}
   		(w,\boldsymbol T_\alpha,G_{\boldsymbol{\theta}_0})+o(1).
   		\label{rob42}
   	\end{equation}
   	Let
   	\[
   	\widetilde{\boldsymbol{d}}_{\varepsilon,w,\alpha}
   	=
   	\boldsymbol{d}
   	+\varepsilon\operatorname{IF}
   	(w,\boldsymbol T_\alpha,G_{\boldsymbol{\theta}_0}).
   	\]
   	It follows that
   	\begin{equation}
   		\sqrt{n}(\boldsymbol{\theta}_n^*-\boldsymbol{\theta}_0)
   		=
   		\widetilde{\boldsymbol{d}}_{\varepsilon,w,\alpha}+o(1).
   		\label{rob43}
   	\end{equation}
  \noindent	Furthermore, under the contaminated sequence
   	$G^P_{n,\varepsilon,w}$, the asymptotic normality of the MDPDE gives
   	\[
   	\sqrt{n}
   	(\widehat{\boldsymbol{\theta}}_\alpha-\boldsymbol{\theta}_n^*)
   	\xrightarrow{d}
   	N_2\left(
   	\boldsymbol{0},
   	\boldsymbol{\Sigma}_\alpha(\boldsymbol{\theta}_0)
   	\right).
   	\]
   Consequently, by Slutsky's theorem \cite[Lemma 2.8]{van2000asymptotic}, we obtain,
  
   	\begin{align}
   		\sqrt{n}
   		(\widehat{\boldsymbol{\theta}}_\alpha-\boldsymbol{\theta}_0)
   		&=
   		\sqrt{n}
   		(\widehat{\boldsymbol{\theta}}_\alpha-\boldsymbol{\theta}_n^*)
   		+
   		\sqrt{n}
   		(\boldsymbol{\theta}_n^*-\boldsymbol{\theta}_0)
   		\nonumber\\
   		&\xrightarrow{d}
   		N\left(
   		\widetilde{\boldsymbol{d}}_{\varepsilon,w,\alpha},
   		\boldsymbol{\Sigma}_\alpha(\boldsymbol{\theta}_0)
   		\right).
   		\label{rob44}
   	\end{align}
   	Therefore,
   	\[
   	\boldsymbol{Z}_n
   	\xrightarrow{d}
   	N\left(
   	\boldsymbol{M}^T
   	\widetilde{\boldsymbol{d}}_{\varepsilon,w,\alpha},
   	\boldsymbol{M}^T
   	\boldsymbol{\Sigma}_\alpha(\boldsymbol{\theta}_0)
   	\boldsymbol{M}
   	\right).
   	\]
   	By the consistency of the estimated covariance matrix,
   	\[
   	\boldsymbol{\Sigma}_\alpha(\widehat{\boldsymbol{\theta}}_\alpha)
   	\xrightarrow{p}
   	\boldsymbol{\Sigma}_\alpha(\boldsymbol{\theta}_0).
   	\]
   	Hence, applying Slutsky's theorem to \eqref{rob41}, we obtain
   	\[
   	W_{n,\alpha}
   	\xrightarrow{d}
   	\boldsymbol{Z}^T
   	\left[
   	\boldsymbol{M}^T
   	\boldsymbol{\Sigma}_\alpha(\boldsymbol{\theta}_0)
   	\boldsymbol{M}
   	\right]^{-1}
   	\boldsymbol{Z},
   	\]
   	where
   	\[
   	\boldsymbol{Z}\sim
   	N\left(
   	\boldsymbol{M}^T
   	\widetilde{\boldsymbol{d}}_{\varepsilon,w,\alpha},
   	\boldsymbol{M}^T
   	\boldsymbol{\Sigma}_\alpha(\boldsymbol{\theta}_0)
   	\boldsymbol{M}
   	\right).
   	\]
   	The limiting quadratic form consequently follows a non-central chi-square distribution with $r$ degrees of freedom and non-centrality parameter
   	\[
   		\begin{aligned}
   			\delta_\alpha(\varepsilon,w)
   			={}&
   			\widetilde{\boldsymbol{d}}_{\varepsilon,w,\alpha}^T
   			\boldsymbol{M}
   			\left[
   			\boldsymbol{M}^T
   			\boldsymbol{\Sigma}_\alpha(\boldsymbol{\theta}_0)
   			\boldsymbol{M}
   			\right]^{-1}
   			\boldsymbol{M}^T
   			\widetilde{\boldsymbol{d}}_{\varepsilon,w,\alpha}.
   		\end{aligned}
   	\]
   	Thus,
   	\[
   	W_{n,\alpha}
   	\xrightarrow{d}
   	\chi_r^2\big(\delta_\alpha(\varepsilon,w)\big),
   	\]
   	which proves part (i).\\
  For part (ii), the asymptotic power under the contaminated
   	distribution is
   	\[
   	\begin{aligned}
   		\pi_\alpha(\boldsymbol{\theta}_n,\varepsilon,w)
   		&=
   		P\left\{
   		\chi_r^2\big(\delta_\alpha(\varepsilon,w)\big)>c_\gamma
   		\right\},
   	\end{aligned}
   	\]
   	where $c_\gamma=\chi^2_{r,1-\gamma}$. Using the Poisson-mixture
   	representation of the noncentral chi-square distribution, for
   	$\delta\geq0$,
   	\[
   	P\{\chi_r^2(\delta)>c_\gamma\}
   	=
   	\sum_{v=0}^{\infty}
   	e^{-\delta/2}\frac{(\delta/2)^v}{v!}
   	P\{\chi_{r+2v}^2>c_\gamma\}.
   	\]
   	Define
   	\[
   	\boldsymbol{t}_{\varepsilon,w,\alpha}
   	=
   	\boldsymbol{M}^T
   	\widetilde{\boldsymbol{d}}_{\varepsilon,w,\alpha}
   	\]
   	and
   	\[
   	\boldsymbol{A}_\alpha
   	=
   	\left[
   	\boldsymbol{M}^T
   	\boldsymbol{\Sigma}_\alpha(\boldsymbol{\theta}_0)
   	\boldsymbol{M}
   	\right]^{-1}.
   	\]
   	Then
   	\[
   	\delta_\alpha(\varepsilon,w)
   	=
   	\boldsymbol{t}_{\varepsilon,w,\alpha}^T
   	\boldsymbol{A}_\alpha
   	\boldsymbol{t}_{\varepsilon,w,\alpha}.
   	\]
   	Consequently,
   	\[
   	\begin{aligned}
   		\pi_\alpha(\boldsymbol{\theta}_n,\varepsilon,w)
   		&=
   		\sum_{v=0}^{\infty}
   		C_v(\boldsymbol{t}_{\varepsilon,w,\alpha},
   		\boldsymbol{A}_\alpha)
   		P\{\chi_{r+2v}^2>c_\gamma\},
   	\end{aligned}
   	\]
   	where
   	\[
   	C_v(\boldsymbol{t},\boldsymbol{A})
   	=
   	\exp\left(-\frac12\boldsymbol{t}^T
   	\boldsymbol{A}\boldsymbol{t}\right)
   	\frac{\left(\frac12\boldsymbol{t}^T
   		\boldsymbol{A}\boldsymbol{t}\right)^v}{v!}.
   	\]
   	This completes the proof.
   \end{proof}

  \begin{corollary}
  	\label{cor:power_mm1}
  	Under the assumptions of Theorem~\ref{thm:asymptotic_wald_mm1},
  	the asymptotic power under the uncontaminated contiguous alternatives
  	is
  	\[
  	\pi_\alpha(\boldsymbol{\theta}_n)
  	=
  	P\{\chi_r^2(\delta_{\alpha,0})>c_\gamma\},
  	\]
  	where
  	\[
  	\delta_{\alpha,0}
  	=
  	\boldsymbol{d}^{T}\boldsymbol{M}
  	\left[
  	\boldsymbol{M}^{T}
  	\boldsymbol{\Sigma}_\alpha(\boldsymbol{\theta}_0)
  	\boldsymbol{M}
  	\right]^{-1}
  	\boldsymbol{M}^{T}\boldsymbol{d}.
  	\]
  \end{corollary}
  
  \begin{proof}
  	Setting $\varepsilon=0$ in Theorem~\ref{thm:asymptotic_wald_mm1}
  	gives $\widetilde{\boldsymbol{d}}_{0,w,\alpha}=\boldsymbol{d}$.
  	The result follows directly from part (i) of the theorem and the
  	definition of asymptotic power.
  \end{proof}

  \begin{corollary}
  	\label{cor:level_mm1}
  	Under the assumptions of Theorem~\ref{thm:asymptotic_wald_mm1},
  	setting $\boldsymbol{d}=\boldsymbol{0}$ yields the asymptotic
  	distribution of $W_{n,\alpha}$ under the contaminated null
  	distribution
  	\[
  	G^L_{n,\varepsilon,w}
  	=
  	\left(1-\frac{\varepsilon}{\sqrt{n}}\right)
  	G_{\boldsymbol{\theta}_0}
  	+\frac{\varepsilon}{\sqrt{n}}\Delta_w
  	\]
  	as a non-central chi-square distribution with $r$ degrees of freedom
  	and non-centrality parameter
  	\[
  	\begin{aligned}
  		\delta_\alpha^L(\varepsilon,w)
  		={}&
  		\varepsilon^2
  		\operatorname{IF}(w,T_\alpha,G_{\boldsymbol{\theta}_0})^T
  		\boldsymbol{M}
  		\left[
  		\boldsymbol{M}^T
  		\boldsymbol{\Sigma}_\alpha(\boldsymbol{\theta}_0)
  		\boldsymbol{M}
  		\right]^{-1}
  		\boldsymbol{M}^T
  		\operatorname{IF}(w,T_\alpha,G_{\boldsymbol{\theta}_0}).
  	\end{aligned}
  	\]
  	Consequently, the asymptotic level under contiguous contamination is
  	\[
  	\begin{aligned}
  		\gamma_\alpha(\varepsilon,w)
  		&=
  		P\left\{
  		\chi_r^2\big(\delta_\alpha^L(\varepsilon,w)\big)>c_\gamma
  		\right\}\\
  		&=
  		\sum_{v=0}^{\infty}
  		C_v\left(
  		\varepsilon\boldsymbol{M}^T
  		\operatorname{IF}(w,T_\alpha,G_{\boldsymbol{\theta}_0}),
  		\boldsymbol{A}_\alpha
  		\right)
  		P\left\{\chi_{r+2v}^2>c_\gamma\right\},
  	\end{aligned}
  	\]
  	where
  	\[
  	c_\gamma=\chi^2_{r,1-\gamma},
  	\qquad
  	\boldsymbol{A}_\alpha
  	=
  	\left[
  	\boldsymbol{M}^T
  	\boldsymbol{\Sigma}_\alpha(\boldsymbol{\theta}_0)
  	\boldsymbol{M}
  	\right]^{-1}.
  	\]
  	In particular, as $\varepsilon\to0$, the non-centrality parameter
  	tends to zero, and the limiting distribution reduces to the central
  	chi-square distribution with $r$ degrees of freedom. Thus,
  	$\gamma_\alpha(0,w)=\gamma$.
  \end{corollary}

  \begin{theorem}
  	\label{thm:PIF_LIF_mm1}
  	Under the assumptions of Theorem~\ref{thm:asymptotic_wald_mm1},
  	the power influence function and the level influence function of
  	the Wald-type test statistic $W_{n,\alpha}$ are given by
  	\[
  		\begin{aligned}
  			&\operatorname{PIF}(w,W_{n,\alpha},G_{\boldsymbol{\theta}_0})\\
  			&\quad=
  			\boldsymbol{d}^{T}\boldsymbol{M}
  			\boldsymbol{A}_\alpha
  			\boldsymbol{M}^{T}
  			\operatorname{IF}(w,T_\alpha,G_{\boldsymbol{\theta}_0})
  			\left[
  			P\{\chi_{r+2}^{2}(\delta_{\alpha,0})>c_\gamma\}
  			-
  			P\{\chi_r^{2}(\delta_{\alpha,0})>c_\gamma\}
  			\right],
  		\end{aligned}
  	\]
  	where $
  	\boldsymbol{A}_\alpha
  	=
  	\left[
  	\boldsymbol{M}^{T}
  	\boldsymbol{\Sigma}_\alpha(\boldsymbol{\theta}_0)
  	\boldsymbol{M}
  	\right]^{-1}$ and $	\delta_{\alpha,0}
  	=
  	\boldsymbol{d}^{T}\boldsymbol{M}
  	\boldsymbol{A}_\alpha
  	\boldsymbol{M}^{T}\boldsymbol{d}.$
  	Here, $\chi_k^2(\delta_{\alpha,0})$ denotes a non-central
  	chi-square distribution with $k$ degrees of freedom and
  	non-centrality parameter $\delta_{\alpha,0}$. Moreover,
  	\[
  		\operatorname{LIF}(w,W_{n,\alpha},G_{\boldsymbol{\theta}_0})=0.
  	\]
  \end{theorem}
  
  \begin{proof}
  	By definition, the power influence function is
  	\[
  	\operatorname{PIF}(w,W_{n,\alpha},G_{\boldsymbol{\theta}_0})
  	=
  	\left.
  	\frac{\partial}{\partial\varepsilon}
  	\pi_\alpha(\boldsymbol{\theta}_n,\varepsilon,w)
  	\right|_{\varepsilon=0}.
  	\]
  	From Theorem~\ref{thm:asymptotic_wald_mm1}, the asymptotic power
  	is
  	\[
  	\pi_\alpha(\boldsymbol{\theta}_n,\varepsilon,w)
  	=
  	P\{\chi_r^2(\delta_\alpha(\varepsilon,w))>c_\gamma\},
  	\]
  	where
  	\[
  	\delta_\alpha(\varepsilon,w)
  	=
  	\widetilde{\boldsymbol{d}}_{\varepsilon,w,\alpha}^{T}
  	\boldsymbol{M}\boldsymbol{A}_\alpha\boldsymbol{M}^{T}
  	\widetilde{\boldsymbol{d}}_{\varepsilon,w,\alpha}.
  	\]
  	Differentiating with respect to $\varepsilon$ gives
  	\[
  	\left.
  	\frac{\partial}{\partial\varepsilon}
  	\delta_\alpha(\varepsilon,w)
  	\right|_{\varepsilon=0}
  	=
  	2\boldsymbol{d}^{T}\boldsymbol{M}
  	\boldsymbol{A}_\alpha\boldsymbol{M}^{T}
  	\operatorname{IF}(w,T_\alpha,G_{\boldsymbol{\theta}_0}).
  	\]
  	Furthermore, the derivative of the non-central chi-square upper-tail
  	probability satisfies
  	\[
  	\frac{\partial}{\partial\delta}
  	P\{\chi_r^2(\delta)>c_\gamma\}
  	=
  	\frac12\left[
  	P\{\chi_{r+2}^2(\delta)>c_\gamma\}
  	-
  	P\{\chi_r^2(\delta)>c_\gamma\}
  	\right].
  	\]
  	Applying the chain rule and evaluating at $\varepsilon=0$ yields
  	the stated expression for the power influence function.
 \noindent	For the level influence function, setting $\boldsymbol{d}=\boldsymbol{0}$
  	gives
  	\[
  	\delta_\alpha^L(\varepsilon,w)
  	=
  	\varepsilon^2
  	\operatorname{IF}(w,\bm T_\alpha,G_{\boldsymbol{\theta}_0})^T
  	\boldsymbol{M}\boldsymbol{A}_\alpha\boldsymbol{M}^T
  	\operatorname{IF}(w, \bm T_\alpha,G_{\boldsymbol{\theta}_0}).
  	\]
  	Consequently,
  	\[
  	\left.
  	\frac{\partial}{\partial\varepsilon}
  	\delta_\alpha^L(\varepsilon,w)
  	\right|_{\varepsilon=0}=0.
  	\]
  	By the chain rule, the first derivative of the asymptotic level
  	with respect to $\varepsilon$ at zero is zero. Hence,
  	\[
  	\operatorname{LIF}(w,W_{n,\alpha},G_{\boldsymbol{\theta}_0})=0.
  	\]
  	This completes the proof.
  \end{proof}
   
\noindent   It follows from the above theorem that the first-order asymptotic level influence function of the proposed Wald-type test statistic is zero for every $\alpha\geq 0$. However, this does not imply that the asymptotic level remains unaffected by contamination of nonzero magnitude, since its deviation from the nominal level may occur at second order. Furthermore, the power influence function is bounded whenever the influence function of the MDPDE is bounded, provided that the remaining quantities in its expression are finite and the relevant covariance matrix is non-singular. Under the usual regularity conditions, the influence function of the MDPDE is bounded for
   $\alpha>0$, whereas it may be unbounded at $\alpha=0$.
   Consequently, the robustness of the asymptotic power of the proposed Wald-type test is directly related to the robustness of the MDPDE used to construct the test. In particular, the classical maximum likelihood estimator-based Wald test ($\alpha=0$) may exhibit non-robust power under contiguous contamination, whereas choosing $\alpha>0$ can yield bounded power influence and thereby improve robustness. The extent of this robustness depends on the model and the tuning parameter and should be assessed through the derived influence functions or numerical investigation.

  \section{Numerical illustrations} 
 In this section, we examine the finite-sample performance and robustness of the proposed MDPDEs and associated Wald-type tests for the $M/M/1$ queueing model. Monte Carlo simulations are conducted to compare the MDPDEs for different values of $\alpha$ with the classical MLE under clean and contaminated sampling distributions. All numerical investigations are carried out using the theoretical results established in the preceding sections.
The simulations are implemented in Python using Google Colab, and the results are reported to six decimal places. The computations are accessed through a PC equipped with a 12th Gen Intel(R) Core(TM) i5-1235U processor and 16 GB RAM, running a 64-bit operating system.
  
   \subsection{Simulation design and parameter estimation}
 Let $\boldsymbol{\theta}_0=(\lambda_0,\mu_0)^T$ denote the true parameter vector. To generate a sample of size $n$, we first generate the service durations $S_i$ independently from an exponential distribution with rate $\mu_0$. Conditional on $S_i=s_i$, the corresponding arrival counts $X_i$ are generated from a Poisson distribution with mean $\lambda_0s_i$. Thus, the resulting independent observations $Z_i=(X_i,S_i)$, $i=1,\ldots,n$, follow the joint probability mass density function
$$
f_{\boldsymbol{\theta}_0}(x,s)
=
\frac{(\lambda_0s)^x}{x!}\mu_0
e^{-(\lambda_0+\mu_0)s},
\quad x=0,1,2,\ldots,\quad s>0.$$
This sampling procedure is based on standard Monte Carlo simulation and random-variate generation methods; see Robert and Casella \cite{robert1999monte} and Gentle \cite{gentle2003random} for further details. Throughout the simulation study, we consider $\lambda_0=2$ and $\mu_0=3$, corresponding to the traffic intensity $\rho_0=\lambda_0/\mu_0=2/3$. For $\alpha=0$, the resulting estimator coincides with the MLE, whereas positive values of $\alpha$ correspond to the proposed MDPDEs.
\subsubsection{Finite-sample performance under the uncontaminated model}
 The numerical estimates are obtained using the explicit MLE expressions and numerical solutions of the MDPDE estimating equations. The estimation performance is evaluated in terms of the empirical mean, bias and standard deviation (SD) of the arrival-rate and service-rate estimators. The corresponding results under clean data are presented in the following tables.

  \begin{table}[H] \small
  	\centering
  	\caption{Monte Carlo performance of the MDPDEs for estimating the arrival rate under the uncontaminated model.}
  	\label{tab1}
  	\small
  	\begin{tabular}{|cccccc|}
  		\hline
  		$n$ & $\alpha$ &$\lambda_0$ &
  		Average estimate $(\widehat{\lambda}_0)$ & Bias & SD \\
  		\hline
  		100 & 0.0 & 2.0 & 1.997745 & -0.002255 & 0.240696 \\
  		100 & 0.1 & 2.0 & 1.999231 & -0.000769 & 0.247411 \\
  		100 & 0.2 & 2.0 & 1.999796 & -0.000204 & 0.260776  \\
  		100 & 0.3 & 2.0 & 2.000176 &  0.000176 & 0.278335  \\
  		100 & 0.5 & 2.0 & 2.002319 &  0.002319 & 0.320952  \\
  		100 & 1.0 & 2.0 & 2.028369 &  0.028369 & 0.481238  \\
  		\hline
  		250 & 0.0 & 2.0 & 1.995777 & -0.004223 & 0.159922  \\
  		250 & 0.1 & 2.0 & 1.996207 & -0.003793 & 0.162738  \\
  		250 & 0.2 & 2.0 & 1.996665 & -0.003335 & 0.169558 \\
  		250 & 0.3 & 2.0 & 1.997344 & -0.002656 & 0.178888\\
  		250 & 0.5 & 2.0 & 1.999903 & -0.000097 & 0.202664  \\
  		250 & 1.0 & 2.0 & 2.017838 &  0.017838 & 0.297723  \\
  		\hline
  		500 & 0.0 & 2.0 & 2.002816 &  0.002816 & 0.106269 \\
  		500 & 0.1 & 2.0 & 2.004096 &  0.004096 & 0.107710  \\
  		500 & 0.2 & 2.0 & 2.005028 &  0.005028 & 0.112304  \\
  		500 & 0.3 & 2.0 & 2.005786 &  0.005786 & 0.118928 \\
  		500 & 0.5 & 2.0 & 2.007370 &  0.007370 & 0.136159\\
  		500 & 1.0 & 2.0 & 2.016199 &  0.016199 & 0.201125 \\
  		\hline
  		1000 & 0.0 & 2.0 & 1.999864 & -0.000136 & 0.075989  \\
  		1000 & 0.1 & 2.0 & 1.999788 & -0.000212 & 0.077002  \\
  		1000 & 0.2 & 2.0 & 1.999743 & -0.000257 & 0.080359  \\
  		1000 & 0.3 & 2.0 & 1.999780 & -0.000220 & 0.085161  \\
  		1000 & 0.5 & 2.0 & 2.000154 &  0.000154 & 0.097308  \\
  		1000 & 1.0 & 2.0 & 2.003025 &  0.003025 & 0.141377  \\
  		\hline
  	\end{tabular}
  \end{table}

  \begin{table}[H]\small
  	\centering
  	\caption{Monte Carlo performance of the MDPDEs for estimating the service rate under the uncontaminated model.}
  	\label{tab2}
  	\small
  	\begin{tabular}{|cccccc|}
  		\hline
  		$n$ & $\alpha$ & $\mu_0$ &
  		Average estimate $(\widehat {\mu})$ & Bias & SD \\
  			\hline
  		100 & 0.0 & 3.0 & 3.045880 & 0.045880 & 0.315827 \\
  		100 & 0.1 & 3.0 & 3.042433 & 0.042433 & 0.323216  \\
  		100 & 0.2 & 3.0 & 3.044334 & 0.044334 & 0.343839  \\
  		100 & 0.3 & 3.0 & 3.048912 & 0.048912 & 0.371863  \\
  		100 & 0.5 & 3.0 & 3.059219 & 0.059219 & 0.431403  \\
  		100 & 1.0 & 3.0 & 3.078493 & 0.078493 & 0.550861  \\
  		\hline
  		250 & 0.0 & 3.0 & 3.010013 & 0.010013 & 0.191301  \\
  		250 & 0.1 & 3.0 & 3.007780 & 0.007780 & 0.195686 \\
  		250 & 0.2 & 3.0 & 3.007472 & 0.007472 & 0.208556  \\
  		250 & 0.3 & 3.0 & 3.008278 & 0.008278 & 0.225971  \\
  		250 & 0.5 & 3.0 & 3.011446 & 0.011446 & 0.263193 \\
  		250 & 1.0 & 3.0 & 3.021877 & 0.021877 & 0.338689 \\
  			\hline
  		500 & 0.0 & 3.0 & 3.002024 & 0.002024 & 0.136994  \\
  		500 & 0.1 & 3.0 & 3.001061 & 0.001061 & 0.139796 \\
  		500 & 0.2 & 3.0 & 3.001124 & 0.001124 & 0.147978 \\
  		500 & 0.3 & 3.0 & 3.001769 & 0.001769 & 0.158940  \\
  		500 & 0.5 & 3.0 & 3.003819 & 0.003819 & 0.182179  \\
  		500 & 1.0 & 3.0 & 3.009779 & 0.009779 & 0.228675  \\
  		\hline
  		1000 & 0.0 & 3.0 & 3.000655 & 0.000655 & 0.095095  \\
  		1000 & 0.1 & 3.0 & 3.000559 & 0.000559 & 0.097801  \\
  		1000 & 0.2 & 3.0 & 3.000755 & 0.000755 & 0.104368  \\
  		1000 & 0.3 & 3.0 & 3.001040 & 0.001040 & 0.112866 \\
  		1000 & 0.5 & 3.0 & 3.001595 & 0.001595 & 0.130535  \\
  		1000 & 1.0 & 3.0 & 3.002895 & 0.002895 & 0.165169  \\
  			\hline
  	\end{tabular}
  \end{table}

  \begin{figure}[H]
  	\centering
  	\begin{subfigure}{0.48\textwidth}
  		\centering
  		\includegraphics[width=\textwidth]{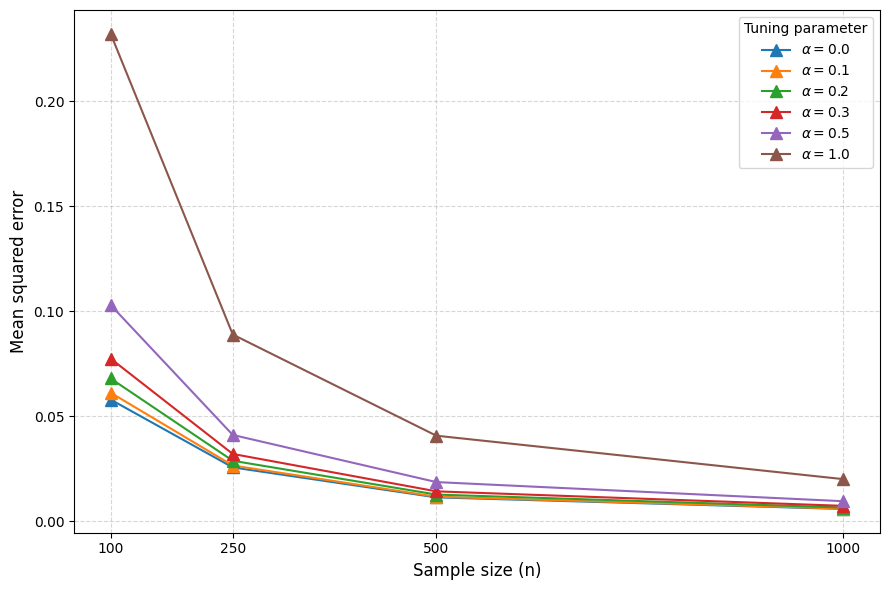}
  		\caption{MSE of the arrival-rate estimator.}
  		\label{fig4}
  	\end{subfigure}
  	\hfill
  	\begin{subfigure}{0.48\textwidth}
  		\centering
  		\includegraphics[width=\textwidth]{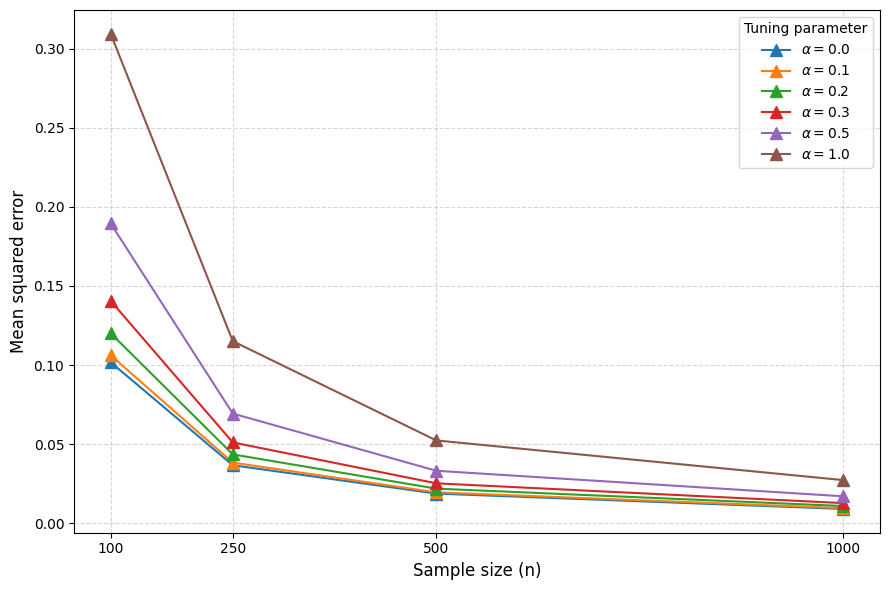}
  		\caption{MSE of the service-rate estimator.}
  		\label{fig5}
  	\end{subfigure}
  	\caption{Comparison of the mean squared errors of the MLE and MDPDEs for estimating the arrival and service rates under the uncontaminated model.}
  	\label{Fig_4}
  \end{figure}
  
  \begin{figure}[H]
  	\centering
  	\begin{subfigure}{0.48\textwidth}
  		\centering
  		\includegraphics[width=\textwidth]{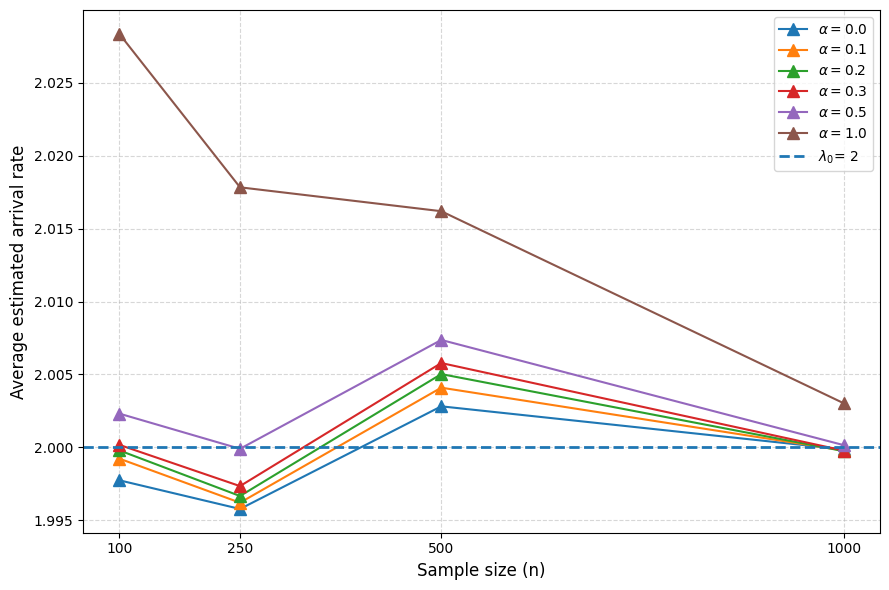}
  		\caption{Average arrival-rate estimates.}
  		\label{fig6}
  	\end{subfigure}
  	\hfill
  	\begin{subfigure}{0.48\textwidth}
  		\centering
  		\includegraphics[width=\textwidth]{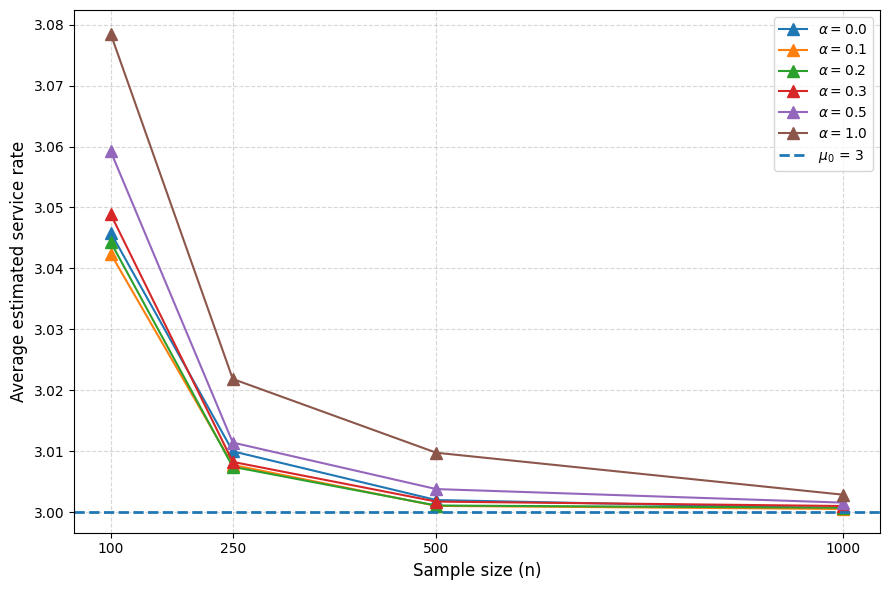}
  		\caption{Average service-rate estimates.}
  		\label{fig7}
  	\end{subfigure}
  	\caption{Comparison of the average estimates of the arrival and service rates obtained using the MLE and MDPDEs under the uncontaminated model.}
  	\label{fig8}
  \end{figure}
  Tables~\ref{tab1} and~\ref{tab2} present the Monte Carlo performance of the proposed minimum density power divergence estimators (MDPDEs) for estimating the arrival rate $\lambda_0=2$ and the service rate $\mu_0=3$, respectively, under the uncontaminated model. The results indicate that the empirical mean estimates are generally close to their corresponding true parameter values, with relatively small biases. Moreover, the standard deviations decrease as the sample size increases, indicating improved estimation precision. As expected, the MLE ($\alpha=0$) generally exhibits the smallest variability under the correctly specified model. The graphical results are presented in Figures~\ref{Fig_4} and~\ref{fig8}. Figure~\ref{fig8} illustrates the empirical mean estimates of the arrival and service rates for different sample sizes and tuning parameter values. The estimates generally approach their respective true values as the sample size increases, although some deviations are observed for smaller sample sizes and larger values of $\alpha$. Figure~\ref{Fig_4} displays the corresponding MSEs. The MSEs generally decrease with increasing sample size, while the MLE tends to exhibit smaller MSEs than the MDPDEs with positive tuning parameter values. These findings illustrate the efficiency--robustness trade-off associated with the tuning parameter, as discussed by Basu et al. \cite{basu1998robust}. Although the MLE performs efficiently under the uncontaminated model, positive values of $\alpha$ are designed to provide greater robustness against contaminated observations. We investigate this property further under different contamination mechanisms.

   \subsubsection{Finite-sample performance under the contaminated model}
  To investigate the robustness of the proposed MDPDEs for the $M/M/1$ queueing model, we conduct an additional Monte Carlo study using contaminated observations. We consider the contaminated distribution $ G_{\epsilon,w}
   =
   (1-\epsilon)G_{\boldsymbol{\theta}_0}
   +\epsilon\Delta_w,$
   where $G_{\boldsymbol{\theta}_0}$ denotes the true joint distribution of $(X,S)$, $\epsilon$ represents the proportion of contaminated observations, $w=(x_t,s_t)$ is the contamination point, and $\Delta_w$ denotes a point mass at $w$. We consider the following two types of contamination:
   
   \begin{itemize}
   	\item \textbf{Arrival-count contamination:}
   	A proportion of the observations is replaced by the point $(x_t,s_t)=(20,1)$, representing an unusually large arrival count over a relatively short service duration.
   	
   	\item \textbf{Service-duration contamination:}
   	A proportion of the observations is replaced by the point $(x_t,s_t)=(2,10)$, representing an unusually long service duration for a fixed arrival count.
   \end{itemize}
 The contamination proportions are chosen as $\epsilon\in\{0.01,0.05,0.10\}$. For each sample size, we first generate observations from the specified joint distribution of the $M/M/1$ queueing model, as given in equation~\ref{ro1}. We then randomly select a contaminated proportion $\epsilon$ of the observations and replace them with the corresponding contamination point.
 Both the MLE and MDPDEs are computed from the resulting contaminated samples. The estimation procedures remain unchanged from those described in the previous subsection; only the observed data are modified through contamination. Their performance is compared in terms of mean squared error (MSE) of the arrival-rate and service-rate estimators.
   
   \begin{table}[H]
   	\centering
   	\caption{Mean squared errors of the arrival and service rate estimators under arrival-count contamination at $(20,1)$.}
   	\label{tab3}
   	\scriptsize
   	\setlength{\arrayrulewidth}{0.6pt}
   	\resizebox{\textwidth}{!}{%
   		\begin{tabular}{|cc|ccccc|ccccc|}
   			\hline
   			& & \multicolumn{5}{c|}{$\operatorname{MSE}(\widehat{\lambda}_{\alpha})$}
   			& \multicolumn{5}{c|}{$\operatorname{MSE}(\widehat{\mu}_{\alpha})$}\\
   			\hline
   			$n$ & $\epsilon$
   			& $\alpha=0$ & $\alpha=0.1$ & $\alpha=0.2$ & $\alpha=0.5$ & $\alpha=1.0$
   			& $\alpha=0$ & $\alpha=0.1$ & $\alpha=0.2$ & $\alpha=0.5$ & $\alpha=1.0$\\
   			\hline
   			100 & 0.01
   			& 0.340747 & \textbf{0.068338} & 0.070999 & 0.105085 & 0.237117
   			& \textbf{0.083972} & 0.097079 & 0.111136 & 0.177523 & 0.291472\\
   			100 & 0.05
   			& 6.228826 & 0.127325 & \textbf{0.076019} & 0.108819 & 0.259878
   			& 0.127911 & \textbf{0.103355} & 0.118538 & 0.185430 & 0.299882\\
   			100 & 0.10
   			& 20.789508 & 0.388209 & \textbf{0.085765} & 0.118486 & 0.269664
   			& 0.268339 & \textbf{0.103555} & 0.123957 & 0.205558 & 0.308409\\
   			\hline
   			250 & 0.01
   			& 0.430622 & 0.027533 & \textbf{0.026715} & 0.038884 & 0.084230
   			& \textbf{0.034866} & 0.036865 & 0.042213 & 0.066495 & 0.106640\\
   			250 & 0.05
   			& 6.538200 & 0.075646 & \textbf{0.031385} & 0.045564 & 0.099116
   			& 0.100285 & \textbf{0.039548} & 0.045558 & 0.076722 & 0.120621\\
   			250 & 0.10
   			& 20.360536 & 0.290619 & \textbf{0.037013} & 0.052987 & 0.117050
   			& 0.263920 & \textbf{0.048097} & 0.058142 & 0.125256 & 0.191235\\
   			\hline
   			500 & 0.01
   			& 0.290777 & 0.014664 & \textbf{0.014385} & 0.020595 & 0.043754
   			& 0.018548 & \textbf{0.018140} & 0.020973 & 0.033797 & 0.054743\\
   			500 & 0.05
   			& 6.069353 & 0.051830 & \textbf{0.014318} & 0.021148 & 0.045396
   			& 0.084327 & \textbf{0.020480} & 0.024340 & 0.045883 & 0.071378\\
   			500 & 0.10
   			& 20.359193 & 0.259828 & \textbf{0.019236} & 0.029411 & 0.066393
   			& 0.254007 & \textbf{0.028219} & 0.034666 & 0.093465 & 0.146913\\
   			\hline
   			1000 & 0.01
   			& 0.284708 & 0.007556 & \textbf{0.007003} & 0.010289 & 0.021238
   			& 0.011623 & \textbf{0.009596} & 0.010791 & 0.016469 & 0.025664\\
   			1000 & 0.05
   			& 6.060835 & 0.045433 & \textbf{0.008488} & 0.013105 & 0.028065
   			& 0.078913 & \textbf{0.010979} & 0.013235 & 0.030045 & 0.048138\\
   			1000 & 0.10
   			& 20.264614 & 0.241833 & \textbf{0.011475} & 0.019114 & 0.043718
   			& 0.254158 & \textbf{0.019770} & 0.024593 & 0.080754 & 0.126780\\
   			\hline
   	\end{tabular}}
   \end{table}
 \noindent  Table~\ref{tab3} presents the MSEs of the MDPDEs under arrival-count contamination at the point $(20,1)$ for three contamination proportions, namely, $\epsilon=0.01$, $0.05$, and $0.10$, corresponding to $1\%$, $5\%$, and $10\%$ contamination, respectively. The results indicate that the MLE ($\alpha=0$) is highly sensitive to this type of contamination, particularly in estimating the arrival rate $\lambda$, with its MSE increasing considerably as the contamination proportion increases. In contrast, the MDPDEs with positive tuning parameter values generally exhibit substantially smaller MSEs. Specifically, $\alpha=0.2$ yields the smallest MSE for estimating $\lambda$ in most cases, whereas $\alpha=0.1$ generally performs best for estimating $\mu$. Furthermore, the MSEs generally decrease as the sample size increases. These findings demonstrate the advantage of the MDPDEs in reducing the impact of unusually large arrival counts, particularly in the estimation of the arrival rate.

  \begin{table}[H]
  	\centering
  	\caption{Mean squared errors of the arrival and service rate estimators under service-duration contamination at $(2,10)$.}
  	\label{tab4}
  	\scriptsize
  	\setlength{\tabcolsep}{3pt}
  	\resizebox{\textwidth}{!}{%
  		\begin{tabular}{|cc|ccccc|ccccc|}
  			\hline
  			& & \multicolumn{5}{c|}{$\operatorname{MSE}(\widehat{\lambda}_{\alpha})$}
  			& \multicolumn{5}{c|}{$\operatorname{MSE}(\widehat{\mu}_{\alpha})$}\\
  			\hline
  			$n$ & $\epsilon$
  			& $\alpha=0$ & $\alpha=0.1$ & $\alpha=0.2$ & $\alpha=0.5$ & $\alpha=1.0$
  			& $\alpha=0$ & $\alpha=0.1$ & $\alpha=0.2$ & $\alpha=0.5$ & $\alpha=1.0$\\
  			\hline
  			100 & 0.01
  			& 0.211476 & \textbf{0.062353} & 0.068463 & 0.101614 & 0.231587
  			& 0.479660 & \textbf{0.104054} & 0.118128 & 0.187109 & 0.296123\\
  			100 & 0.05
  			& 1.226182 & \textbf{0.070876} & 0.072651 & 0.109228 & 0.266978
  			& 3.156257 & 0.117064 & \textbf{0.115104} & 0.184365 & 0.295774\\
  			100 & 0.10
  			& 1.923679 & 0.090959 & \textbf{0.073953} & 0.112374 & 0.259415
  			& 4.973785 & 0.189918 & \textbf{0.126765} & 0.209853 & 0.322415\\
  			\hline
  			250 & 0.01
  			& 0.244232 & \textbf{0.025747} & 0.027726 & 0.040597 & 0.087123
  			& 0.601464 & \textbf{0.038763} & 0.043284 & 0.067843 & 0.109136\\
  			250 & 0.05
  			& 1.262627 & 0.030436 & \textbf{0.029657} & 0.045392 & 0.099926
  			& 3.249458 & 0.050779 & \textbf{0.043455} & 0.072974 & 0.114951\\
  			250 & 0.10
  			& 1.917553 & 0.046962 & \textbf{0.032027} & 0.052762 & 0.120021
  			& 4.976899 & 0.118081 & \textbf{0.056368} & 0.120801 & 0.186949\\
  			\hline
  			500 & 0.01
  			& 0.183114 & \textbf{0.012968} & 0.013959 & 0.020126 & 0.042118
  			& 0.458920 & \textbf{0.020652} & 0.022853 & 0.035024 & 0.055389\\
  			500 & 0.05
  			& 1.218214 & 0.016858 & \textbf{0.015409} & 0.023752 & 0.051117
  			& 3.153361 & 0.033187 & \textbf{0.024944} & 0.045746 & 0.071042\\
  			500 & 0.10
  			& 1.917690 & 0.030539 & \textbf{0.016824} & 0.030797 & 0.068057
  			& 4.974939 & 0.091815 & \textbf{0.034361} & 0.090989 & 0.141981\\
  			\hline
  			1000 & 0.01
  			& 0.179155 & \textbf{0.006464} & 0.006997 & 0.010171 & 0.020964
  			& 0.457604 & \textbf{0.010193} & 0.011211 & 0.017794 & 0.028050\\
  			1000 & 0.05
  			& 1.215616 & 0.009252 & \textbf{0.007570} & 0.012528 & 0.028729
  			& 3.152658 & 0.022445 & \textbf{0.013638} & 0.030563 & 0.048769\\
  			1000 & 0.10
  			& 1.919122 & 0.023057 & \textbf{0.008475} & 0.018827 & 0.044164
  			& 4.975584 & 0.082701 & \textbf{0.024302} & 0.078682 & 0.124713\\
  			\hline
  	\end{tabular}}
  \end{table}
  
 \noindent Table~\ref{tab4} reports the MSEs of the MDPDEs under service-duration contamination at the point $(2,10)$ for three contamination proportions, namely, $\epsilon=0.01$, $0.05$, and $0.10$, corresponding to $1\%$, $5\%$, and $10\%$ contamination, respectively. Similar to the arrival-count contamination scenario, the MLE ($\alpha=0$) exhibits considerable sensitivity to contaminated observations, particularly in estimating the service rate $\mu$, with its MSE increasing substantially as the contamination proportion increases. In contrast, the MDPDEs with positive tuning parameter values generally yield smaller MSEs. Specifically, $\alpha=0.1$ generally provides the smallest MSE at the $1\%$ contamination level, whereas $\alpha=0.2$ performs better in most cases at the $5\%$ and $10\%$ contamination levels for both parameters. Moreover, the MSEs generally decrease as the sample size increases. These findings illustrate the robustness--efficiency trade-off of the MDPDEs, which is consistent with the theoretical properties of density power divergence estimation discussed by Basu et al. \cite{basu1998robust}.
  
\begin{figure}[H]
	\centering
	\begin{subfigure}{0.48\textwidth}
		\centering
		\includegraphics[width=\textwidth]{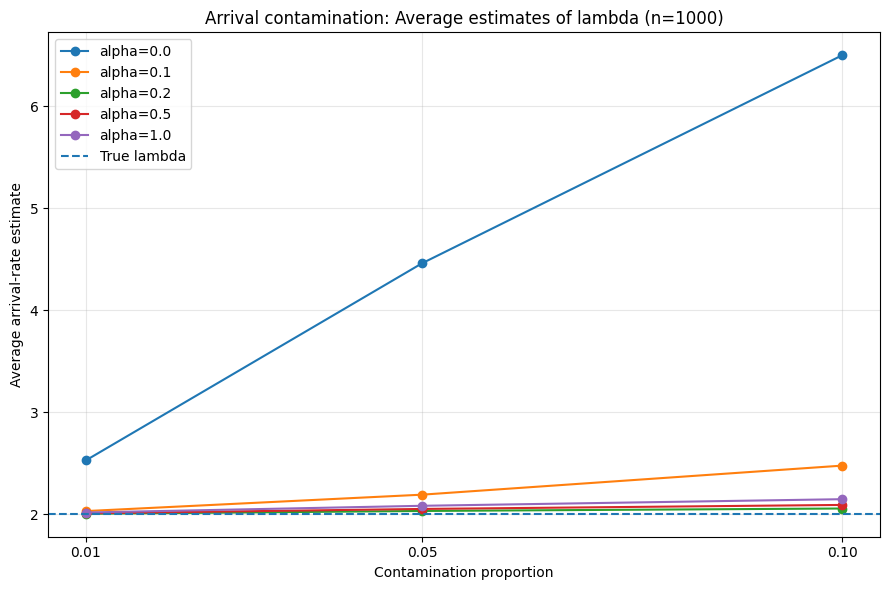}
		\caption{Arrival-count contamination at $(20,1)$.}
		\label{fig_sub1}
	\end{subfigure}
	\hfill
	\begin{subfigure}{0.48\textwidth}
		\centering
		\includegraphics[width=\textwidth]{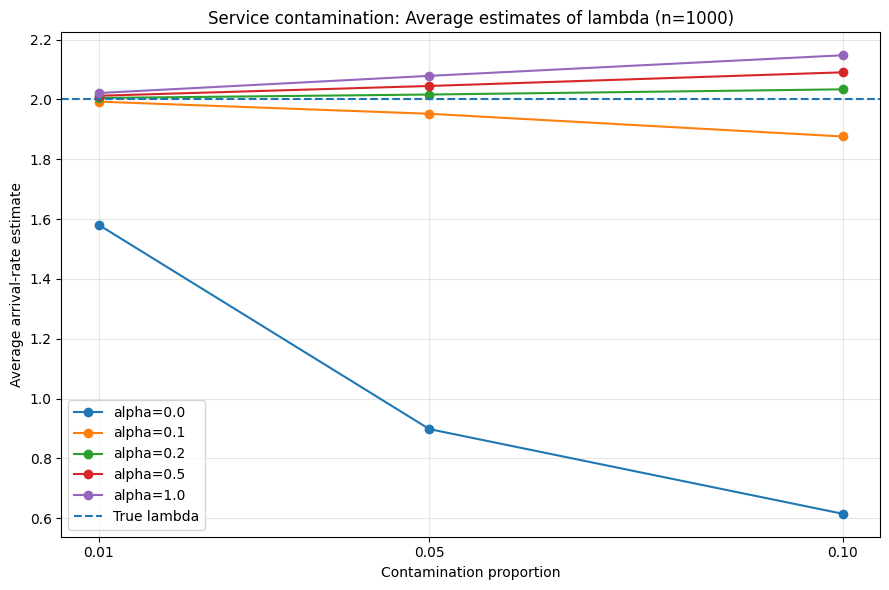}
		\caption{Service-duration contamination at $(2,10)$.}
		\label{fig_sub2}
	\end{subfigure}
	\caption{Average estimates of the arrival rate under different contamination proportions for a sample size of $n=1000$.}
	\label{fig13}
\end{figure}
\noindent Figure~\ref{fig_sub1} shows the average estimates of the arrival rate under arrival-count contamination at $(20,1)$. The MLE increasingly overestimates the true arrival rate as the contamination proportion increases. In contrast, the MDPDEs with positive tuning parameter values provide estimates closer to the true value $\lambda_0=2$.
\noindent Figure~\ref{fig_sub2} presents the results under service-duration contamination at $(2,10)$. In this case, the MLE underestimates the true arrival rate and the deviation becomes larger as the contamination proportion increases. However, the MDPDEs provide estimates closer to the true value. Thus, the MDPDEs show better resistance to both types of contamination.

\begin{figure}[H]
	\centering
	\begin{subfigure}{0.48\textwidth}
		\centering
		\includegraphics[width=\textwidth]{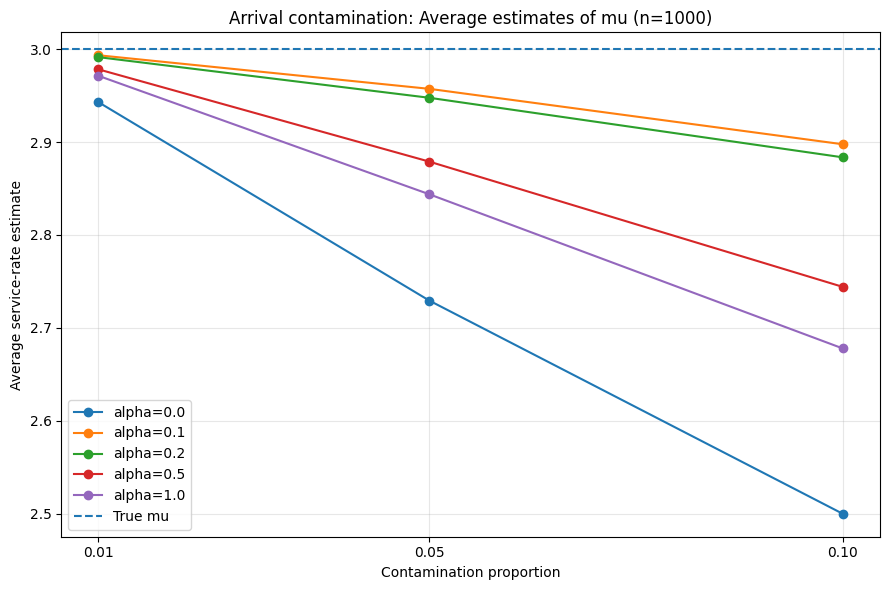}
		\caption{Arrival-count contamination at $(20,1)$.}
		\label{figsub3}
	\end{subfigure}
	\hfill
	\begin{subfigure}{0.48\textwidth}
		\centering
		\includegraphics[width=\textwidth]{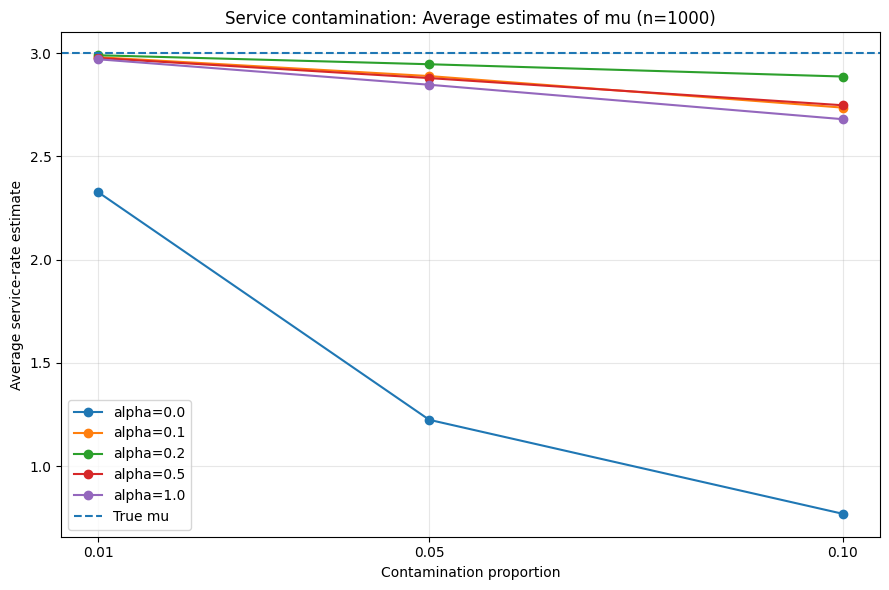}
		\caption{Service-duration contamination at $(2,10)$.}
		\label{figsub4}
	\end{subfigure}
	\caption{Average estimates of the service rate under different contamination proportions for a sample size of $n=1000$.}
	\label{fig:cont_avg_mu}
\end{figure}
\noindent Figure~\ref{figsub3} presents the average estimates of the service rate under arrival-count contamination at $(20,1)$. The MLE increasingly underestimates the true service rate $\mu_0=3$ as the contamination proportion increases. In contrast, the MDPDEs provide estimates closer to the true value. In particular, $\alpha=0.1$ and $\alpha=0.2$ show better performance.
Figure~\ref{figsub4} shows the results under service-duration contamination at $(2,10)$. The MLE exhibits a substantial downward deviation from the true service rate, even at a contamination proportion of $0.01$. The MDPDEs with positive tuning parameter values provide estimates considerably closer to the true value. Among them, $\alpha=0.2$ gives particularly stable estimates across the considered contamination proportions.
Overall, the results indicate that the MDPDEs are less sensitive than the MLE to both types of contamination when estimating the service rate.

\subsection{Numerical assessment of the Wald-type tests}
To assess the robustness of the proposed Wald-type tests, we numerically investigate the level and power influence functions, following the robust statistical framework of Hampel et al. \cite{hampel1986robust} and Basu et al. \cite{basu1998robust,basu2013testing}. We examine the effects of infinitesimal contamination on the asymptotic significance level and power for different values of the tuning parameter $\alpha$. Two contamination schemes are considered: arrival-count contamination at $w=(20,1)$ and service-duration contamination at $w=(2,10)$. The results illustrate the influence of $\alpha$ on the robustness of the proposed tests.

\subsubsection{Empirical size under the uncontaminated model}
\label{subsec:empirical_size}

We first investigate the finite-sample size properties of the proposed MDPDE-based Wald-type tests under the uncontaminated model. The objective is to examine whether the empirical rejection probabilities are close to the prescribed nominal significance level when the null hypotheses are true. We consider the following hypotheses separately:
\[
H_{0,\lambda}:\lambda=\lambda_0=2,
\qquad
H_{0,\mu}:\mu=\mu_0=3.
\]
The nominal significance level is fixed at $\gamma=0.05$. We consider sample sizes $n\in\{100,250,500,1000\}$ and tuning parameter values $\alpha\in\{0,0.1,0.2,0.3,0.5,1.0\}$. Here, $\alpha=0$ corresponds to the MLE-based Wald test, whereas positive values of $\alpha$ yield the MDPDE-based Wald-type tests.
For each combination of $n$ and $\alpha$, we generate $N=2000$ independent Monte Carlo samples from the joint distribution of $(X,S)$ under the null model. Specifically, the observations are generated according to
\[
S\sim\operatorname{Exp}(\mu_0),
\qquad
X\mid S=s\sim\operatorname{Poisson}(\lambda_0s).
\]
For each generated sample, the corresponding MDPDE and plug-in sandwich covariance estimator are computed. The null hypothesis is rejected whenever the Wald statistic exceeds the $95\%$ quantile of the chi-square distribution with one degree of freedom, namely, $\chi^2_{1,0.95}=3.841459$. The empirical size is calculated as $$\widehat{\gamma}_{n,\alpha}
=
\frac{1}{N}\sum_{b=1}^{N}
I\left(W_{n,\alpha}^{(b)}>3.841459\right),$$
where $W_{n,\alpha}^{(b)}$ denotes the Wald statistic obtained from the $b$-th Monte Carlo replication and $I(\cdot)$ is the indicator function. The empirical sizes of the arrival-rate and service-rate tests are reported in Tables~\ref{tab5} and~\ref{tab6}, respectively.

\begin{table}[H]
	\centering
	\caption{Empirical sizes of the Wald-type test for
		$H:\lambda=2$ under the uncontaminated model.}
	\label{tab5}
	\begin{tabular}{|c|cccccc|}
		\hline
		\(n\backslash\alpha\)
		& 0 & 0.1 & 0.2 & 0.3 & 0.5 & 1.0\\
		\hline
		100  & 0.0655 & 0.0655 & 0.0630 & 0.0630 & 0.0620 & 0.0705\\
		250  & 0.0520 & 0.0525 & 0.0510 & 0.0490 & 0.0485 & 0.0515\\
		500  & 0.0525 & 0.0500 & 0.0455 & 0.0440 & 0.0460 & 0.0505\\
		1000 & 0.0555 & 0.0520 & 0.0485 & 0.0495 & 0.0535 & 0.0585\\
		\hline
	\end{tabular}
\end{table}

\begin{table}[H]
	\centering
	\caption{Empirical sizes of the Wald-type test for
		$H:\mu=3$ under the uncontaminated model.}
	\label{tab6}
	\begin{tabular}{|c|cccccc|}
		\hline
		$n\backslash\alpha$
		& 0 & 0.1 & 0.2 & 0.3 & 0.5 & 1.0\\
		\hline
		100  & 0.0530 & 0.0540 & 0.0570 & 0.0560 & 0.0535 & 0.0520\\
		250  & 0.0475 & 0.0525 & 0.0520 & 0.0550 & 0.0510 & 0.0555\\
		500  & 0.0505 & 0.0515 & 0.0470 & 0.0430 & 0.0420 & 0.0465\\
		1000 & 0.0465 & 0.0460 & 0.0495 & 0.0495 & 0.0460 & 0.0415\\
		\hline
	\end{tabular}
\end{table}

\noindent The results in Table~\ref{tab5} show that the empirical sizes of the arrival-rate test exhibit noticeable over-rejection for $n=100$, with values ranging from $0.0620$ to $0.0705$. For $n=250$, the empirical sizes are closer to the nominal level, particularly for $\alpha=0.3$ and $\alpha=0.5$, yielding $0.0490$ and $0.0485$, respectively. For $n=500$, the value corresponding to $\alpha=0.1$ is exactly $0.0500$, while for $n=1000$, the empirical size is closest to the nominal level at $\alpha=0.3$, with a value of $0.0495$. Similarly, Table~\ref{tab6} indicates that the empirical sizes of the service-rate test are generally close to the nominal level. The closest agreement is observed at $n=100$ for $\alpha=0$, with an empirical size of $0.0530$, and at $n=250$ for $\alpha=0$, with a value of $0.0475$. For $n=500$, the empirical size at $\alpha=0$ is $0.0505$, while at $n=1000$, the values for $\alpha=0.2$ and $\alpha=0.3$ are both $0.0495$. Some conservative behaviour is observed for larger values of $\alpha$ in certain configurations. Overall, both tables indicate reasonably good finite-sample size calibration in most settings, although the arrival-rate test shows greater over-rejection for the smallest sample size.
Since the simulation study is based on $N=2000$ Monte Carlo replications, the Monte Carlo standard error of the empirical size near the nominal level of $\gamma=0.05$ is approximately $0.00487$. Thus, minor deviations of the empirical sizes from $0.05$ should be interpreted with caution, as they may partly reflect Monte Carlo variability rather than genuine differences in size calibration.

\begin{figure}[H]
	\centering
	\includegraphics[width=\textwidth]{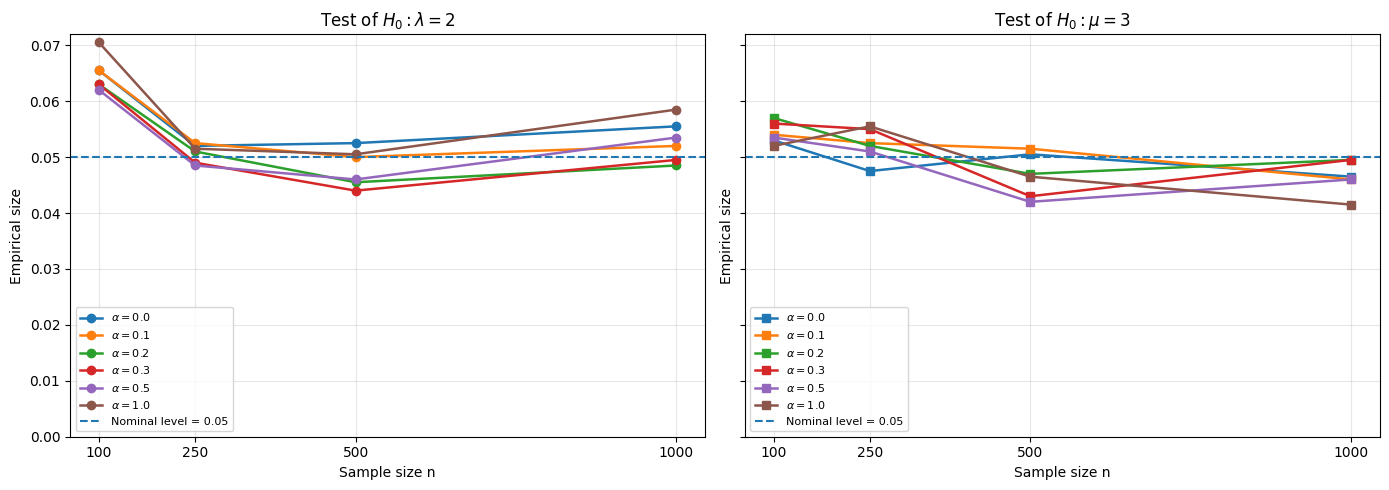}
	\caption{Empirical sizes of the Wald-type tests for
		$H_0:\lambda=2$ and $H_0:\mu=3$
		across different sample sizes and tuning parameters.
		}
	\label{fig15}
\end{figure}
\noindent Figure~\ref{fig15} illustrate the finite-sample size behaviour of both tests across different sample sizes and tuning parameter values. The horizontal dashed line indicates the nominal significance level, facilitating a visual assessment of the agreement between the empirical and nominal sizes.

\subsubsection{Empirical power under contiguous alternatives}
We next investigate the empirical power of the proposed MDPDE-based Wald-type tests under contiguous alternatives. The objective is to examine the ability of the tests to detect departures from the null hypotheses under alternatives that approach the null at the rate of $n^{-1/2}$. Specifically, consider the null parameter vector
$
\boldsymbol{\theta}_0=(\lambda_0,\mu_0)^T=(2,3)^T
$
and the sequence of alternative parameter vectors
$
\boldsymbol{\theta}_n
=
\boldsymbol{\theta}_0+\frac{\boldsymbol d}{\sqrt n},
$
where $\boldsymbol d$ represents the direction and magnitude of departure from the null parameter. For testing the arrival rate, we consider
$$
H_0:\lambda=2
\quad\text{against}\quad
H_1:\lambda_n=2+\frac{c}{\sqrt n},
\qquad \mu_n=3.
$$
In this case, the departure direction is $\boldsymbol d_\lambda=(c,0)^T.$  Similarly, for testing the service rate, we consider
$$
H_0:\mu=3
\quad\text{against}\quad
H_1:\lambda_n=2,
\qquad
\mu_n=3+\frac{c}{\sqrt n},
$$
with departure direction
$
\boldsymbol d_\mu=(0,c)^T.
$
The values of $c$ are chosen as $1,2,$ and $3$ to investigate different magnitudes of departure from the null hypotheses. For each sample size $n$, observations are generated from the joint distribution of $(X_i,S_i)$, according to
$$
S_i\sim\operatorname{Exp}(\mu_n),
\qquad
X_i\mid S_i=s_i
\sim\operatorname{Poisson}(\lambda_n s_i).
$$
For each generated sample, the corresponding MDPDE and sandwich covariance estimator are computed and the Wald-type test statistics are obtained. The empirical powers of the arrival-rate and service-rate tests are calculated, respectively, as
$$
\widehat{\pi}_{n,\alpha,\lambda}(c)
=
\frac{1}{B_{\mathrm{succ}}}
\sum_{b=1}^{B_{\mathrm{succ}}}
{I}
\left(
W_{n,\alpha,\lambda}^{(b)}
>
\chi^2_{1,1-\gamma}
\right),
$$
and
$$
\widehat{\pi}_{n,\alpha,\mu}(c)
=
\frac{1}{B_{\mathrm{succ}}}
\sum_{b=1}^{B_{\mathrm{succ}}}
{I}
\left(
W_{n,\alpha,\mu}^{(b)}
>
\chi^2_{1,1-\gamma}
\right),
$$
where $B_{\mathrm{succ}}$ denotes the number of successful Monte Carlo replications and $W_{n,\alpha,\lambda}^{(b)}$ and $W_{n,\alpha,\mu}^{(b)}$ denote the corresponding Wald statistics obtained from the $b$-th successful replication.

\begin{figure}[H]
	\centering
	\includegraphics[width=\textwidth]
	{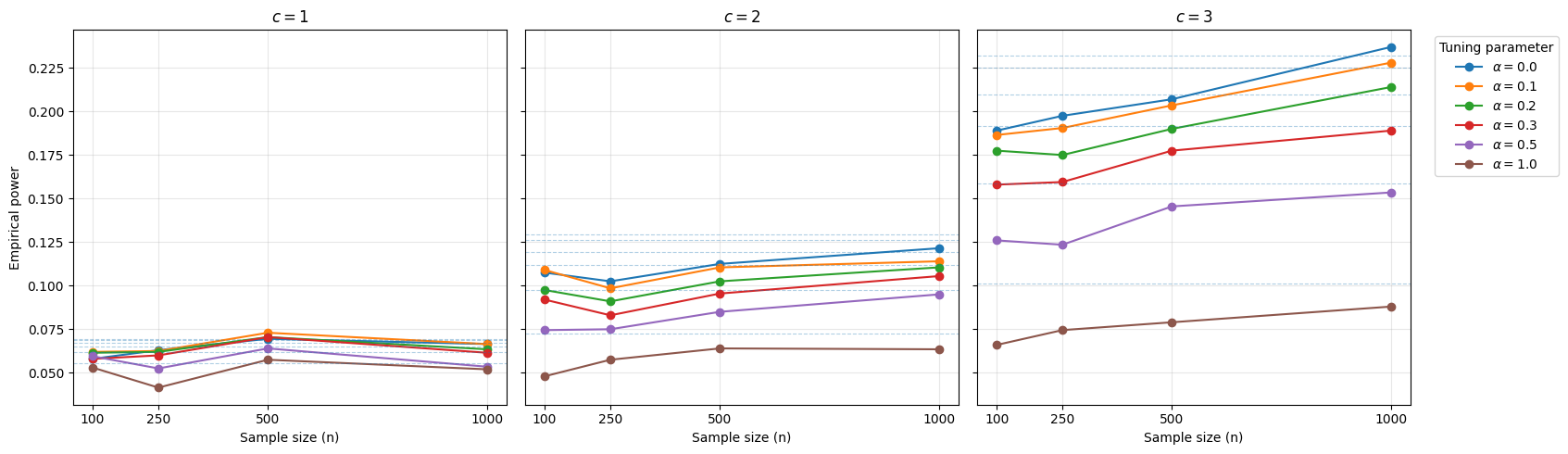}
	\caption{Empirical and theoretical local power of the Wald test for the arrival rate under contiguous alternatives.}
	\label{figN14}
\end{figure}

\begin{figure}[h!]
	\centering
	\includegraphics[width=\textwidth]
	{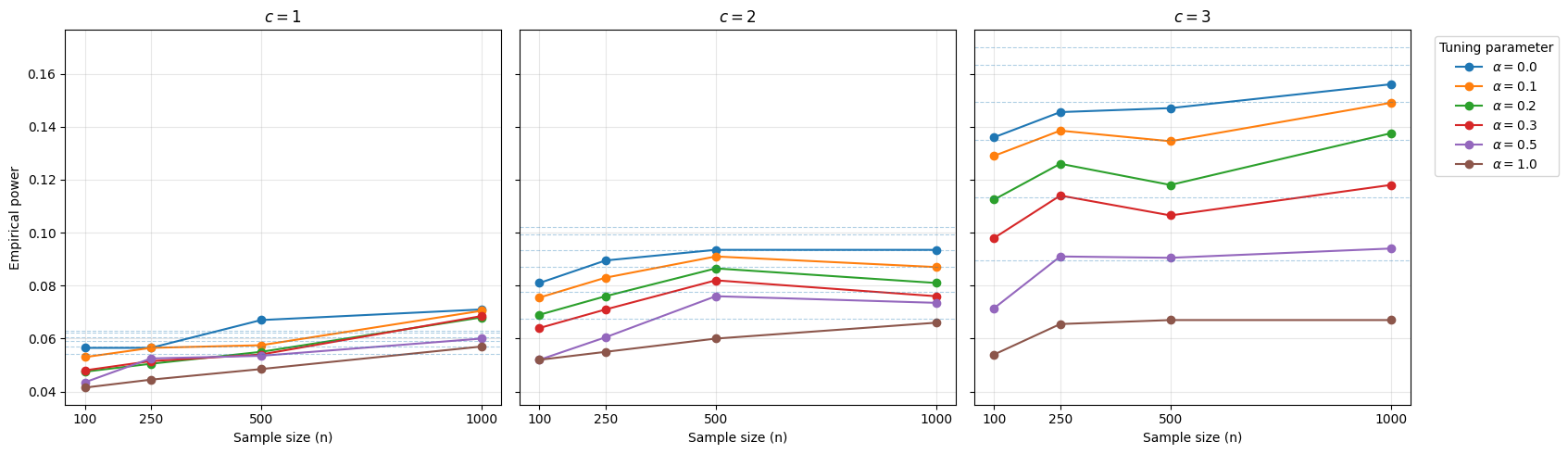}
	\caption{Empirical and theoretical local power of the Wald test for the service rate under contiguous alternatives.}
	\label{figN15}
\end{figure}

\noindent The experiments are conducted at the null parameter $\boldsymbol{\theta}_0=(2,3)^T$, considering sample sizes $n\in\{100,250,500,1000\}$, tuning parameter values $\alpha\in\{0,0.1,0.2,0.3,0.5,1.0\}$, and departure constants $c\in\{1,2,3\}$. The nominal significance level is fixed at $\gamma=0.05$ and the total number of Monte Carlo replications is $N=2000$ for each configuration. The empirical power estimates obtained from the Monte Carlo simulations are reported in Tables~\ref{tabN7} and~\ref{tabN8} for the arrival-rate and service-rate tests, respectively. For further assessment, Figures~\ref{figN14} and~\ref{figN15} display the empirical power estimates (solid curves) together with their corresponding theoretical local-power values (dashed horizontal lines) obtained from the non-central chi-square distribution under contiguous alternatives. This graphical comparison provides insight into the finite-sample performance of the proposed tests and their agreement with the asymptotic local-power behaviour (see, for example, Lehmann and Romano \cite{lehmann2005testing} and van der Vaart \cite{vd1998asymptotic}).

\begin{table}[H]\small
	\centering
	\caption{Empirical power of the MDPDE-based Wald test for the arrival rate under contiguous alternatives.}
	\label{tabN7}
	\resizebox{\textwidth}{!}{%
		\begin{tabular}{|c| c| c c c c c c|}
			\hline
			$c$ & $n$ & $\alpha=0$ & $\alpha=0.1$ & $\alpha=0.2$
			& $\alpha=0.3$ & $\alpha=0.5$ & $\alpha=1.0$ \\
			\hline
			\multirow{4}{*}{1}
			& 100  & 0.0580 & 0.0620 & 0.0615 & 0.0580 & 0.0595 & 0.0530 \\
			& 250  & 0.0630 & 0.0625 & 0.0620 & 0.0600 & 0.0525 & 0.0415 \\
			& 500  & 0.0695 & 0.0730 & 0.0705 & 0.0705 & 0.0640 & 0.0575 \\
			& 1000 & 0.0665 & 0.0665 & 0.0635 & 0.0615 & 0.0535 & 0.0520 \\
			\hline
			\multirow{4}{*}{2}
			& 100  & 0.1075 & 0.1090 & 0.0975 & 0.0920 & 0.0745 & 0.0480 \\
			& 250  & 0.1025 & 0.0985 & 0.0910 & 0.0830 & 0.0750 & 0.0575 \\
			& 500  & 0.1125 & 0.1105 & 0.1025 & 0.0955 & 0.0850 & 0.0640 \\
			& 1000 & 0.1215 & 0.1140 & 0.1105 & 0.1055 & 0.0950 & 0.0635 \\
			\hline
			\multirow{4}{*}{3}
			& 100  & 0.1890 & 0.1865 & 0.1775 & 0.1580 & 0.1260 & 0.0660 \\
			& 250  & 0.1975 & 0.1905 & 0.1750 & 0.1595 & 0.1235 & 0.0745 \\
			& 500  & 0.2070 & 0.2035 & 0.1900 & 0.1775 & 0.1455 & 0.0790 \\
			& 1000 & 0.2370 & 0.2280 & 0.2140 & 0.1890 & 0.1535 & 0.0880 \\
			\hline
		\end{tabular}%
	}
\end{table}
\begin{table}[H]\small
	\centering
	\caption{Empirical power of the MDPDE-based Wald test for the service rate under contiguous alternatives.}
	\label{tabN8}
	\resizebox{\textwidth}{!}{%
		\begin{tabular}{|c |c| c c c c c c|}
			\hline
			$c$ & $n$ & $\alpha=0$ & $\alpha=0.1$ & $\alpha=0.2$
			& $\alpha=0.3$ & $\alpha=0.5$ & $\alpha=1.0$ \\
		    \hline
			\multirow{4}{*}{1}
			& 100  & 0.0565 & 0.0530 & 0.0475 & 0.0480 & 0.0435 & 0.0415 \\
			& 250  & 0.0565 & 0.0565 & 0.0505 & 0.0515 & 0.0525 & 0.0445 \\
			& 500  & 0.0670 & 0.0575 & 0.0550 & 0.0540 & 0.0535 & 0.0485 \\
			& 1000 & 0.0710 & 0.0705 & 0.0680 & 0.0685 & 0.0600 & 0.0570 \\
				\hline
			\multirow{4}{*}{2}
			& 100  & 0.0810 & 0.0755 & 0.0690 & 0.0640 & 0.0520 & 0.0520 \\
			& 250  & 0.0895 & 0.0830 & 0.0760 & 0.0710 & 0.0605 & 0.0550 \\
			& 500  & 0.0935 & 0.0910 & 0.0865 & 0.0820 & 0.0760 & 0.0600 \\
			& 1000 & 0.0935 & 0.0870 & 0.0810 & 0.0760 & 0.0735 & 0.0660 \\
			\hline
			\multirow{4}{*}{3}
			& 100  & 0.1360 & 0.1290 & 0.1125 & 0.0980 & 0.0715 & 0.0540 \\
			& 250  & 0.1455 & 0.1385 & 0.1260 & 0.1140 & 0.0910 & 0.0655 \\
			& 500  & 0.1470 & 0.1345 & 0.1180 & 0.1065 & 0.0905 & 0.0670 \\
			& 1000 & 0.1560 & 0.1490 & 0.1375 & 0.1180 & 0.0940 & 0.0670 \\
			\hline
		\end{tabular}%
	}
\end{table}
The empirical power results for the arrival-rate and service-rate Wald tests are presented in Tables~\ref{tabN7} and~\ref{tabN8}, respectively. For both tests, the empirical power increases consistently with the departure constant $c$. For example, at $n=1000$ and $\alpha=0.2$, the power increases from $0.0635$ to $0.2140$ for the arrival-rate test and from $0.0680$ to $0.1375$ for the service-rate test as $c$ increases from $1$ to $3$. In contrast, the power generally decreases as the tuning parameter $\alpha$ increases. For $c=3$ and $n=1000$, it decreases from $0.2370$ to $0.0880$ for the arrival-rate test and from $0.1560$ to $0.0670$ for the service-rate test as $\alpha$ increases from $0$ to $1$. The effect of sample size is less uniform, with some fluctuations across configurations.
\noindent Figures~\ref{figN14} and~\ref{figN15} further illustrate these findings for the arrival-rate and service-rate tests, respectively. The solid curves represent the empirical power, whereas the horizontal dashed lines indicate the corresponding theoretical local-power values obtained from the noncentral chi-square distribution. The empirical results are broadly consistent with the theoretical local-power results. However, some differences arise in finite samples. For a general discussion of asymptotic power and finite-sample behaviour, see Lehmann and Romano\cite{lehmann2005testing} and van der Vaart \cite{vd1998asymptotic}.

\noindent These findings highlight the efficiency--robustness trade-off associated with the proposed MDPDE-based Wald tests. The MLE-based test generally exhibits higher power under the considered clean contiguous alternatives, whereas positive tuning parameter values lead to some loss of power. This behaviour is consistent with the efficiency--robustness trade-off discussed by Basu et al. \cite{basu1998robust}. However, the robustness benefits of positive tuning parameter values are demonstrated through the influence-function analysis and contaminated-data experiments presented in the preceding sections.
\subsubsection{Empirical size under local contamination}

To investigate the robustness of the proposed MDPDE-based Wald-type tests against small deviations from the assumed model, we examine their empirical size under local contamination. Let $G_{\boldsymbol{\theta}_0}$ denote the joint distribution of $(X,S)$ under the null parameter $\boldsymbol{\theta}_0=(\lambda_0,\mu_0)^T$. We consider the following sequence of contaminated distributions:

$$
G_{n,\epsilon,w}
=
\left(1-\frac{\epsilon}{\sqrt n}\right)
G_{\boldsymbol{\theta}_0}
+
\frac{\epsilon}{\sqrt n}\Delta_w,
$$

\noindent where $\epsilon\geq 0$ controls the magnitude of contamination, $w=(x_w,s_w)$ denotes the contamination point, and $\Delta_w$ represents the degenerate distribution concentrated at $w$. We assume that $\epsilon/\sqrt n\leq 1$. Such contamination models are commonly used in robust statistics to study the sensitivity of statistical procedures to deviations from the assumed model; see Hampel et al. \cite{hampel1986robust}.

\noindent For each sample size $n$, observations are generated independently from $G_{n,\epsilon,w}$. Specifically, an observation is generated from the nominal $M/M/1$ model with probability $1-\epsilon/\sqrt n$ and is replaced by the contamination point $w$ with probability $\epsilon/\sqrt n$. The null parameter $\boldsymbol{\theta}_0=(\lambda_0,\mu_0)^T$ is kept fixed throughout the experiment. We consider two contamination points, namely $w_1=(20,1)$ and $w_2=(2,10)$, to examine the effects of unusually large arrival counts and unusually long service durations, respectively. For testing the arrival and service rates, respectively, we consider the hypotheses

$$
H_{0}:\lambda=\lambda_0,
\qquad
H_{0}:\mu=\mu_0.
$$

\noindent For each combination of $n$, $\alpha$, $\epsilon$, and $w$, we generate $B$ independent Monte Carlo samples. For each sample, we calculate the corresponding MDPDEs and evaluate the Wald-type test statistics using their sandwich covariance estimators. The use of Wald-type tests based on MDPDEs is motivated by the general framework developed by Basu et al. \cite{basu2016generalized}. The empirical sizes are computed as

$$
\widehat{\operatorname{Size}}_{\lambda}
=
\frac{1}{B_{\mathrm{succ}}}
\sum_{b=1}^{B_{\mathrm{succ}}}
I\left(
W_{n,\alpha,\lambda}^{(b)}
>
\chi^2_{1,1-\gamma}
\right),
$$

and

$$
\widehat{\operatorname{Size}}_{\mu}
=
\frac{1}{B_{\mathrm{succ}}}
\sum_{b=1}^{B_{\mathrm{succ}}}
I\left(
W_{n,\alpha,\mu}^{(b)}
>
\chi^2_{1,1-\gamma}
\right),
$$
where $\gamma$ is the nominal significance level and $B_{\mathrm{succ}}$ denotes the number of successful estimation runs. In the numerical study, we take $\gamma=0.05$.
 The empirical sizes are compared across different tuning parameter values and contamination levels $\epsilon$. In particular, we investigate whether increasing $\alpha$ reduces the sensitivity of the tests to contamination and compare the results with those of the MLE-based Wald test corresponding to $\alpha=0$. The tuning parameter $\alpha$ controls the trade-off between statistical efficiency and robustness, as discussed by Basu et al. \cite{basu1998robust}. This experiment provides a finite-sample assessment of the robustness of the proposed testing procedures under local contamination.

\begin{table}[H]\small
	\centering
	\caption{Empirical size of the arrival-rate $\lambda$ Wald-type test
		under local contamination at $w_1=(20,1)$ and $w_2=(2,10)$.}
	\label{tab:arrival_contamination}
	\resizebox{\textwidth}{!}{
		\begin{tabular}{|c|c|c|rrrrrr|}
			\hline
			$w$ & $\epsilon$ & $n$ & $\alpha=0$ & $\alpha=0.1$
			& $\alpha=0.2$ & $\alpha=0.3$ & $\alpha=0.5$ & $\alpha=1.0$\\
			\hline
			\multirow{12}{*}{$w_1=(20,1)$}
			& \multirow{4}{*}{0.5}
			& 100  & 0.9815 & 0.1498 & 0.0631 & 0.0551 & 0.0591 & 0.0555\\
			& & 250  & 0.9960 & 0.1208 & 0.0551 & 0.0535 & 0.0545 & 0.0470\\
			& & 500  & 0.9975 & 0.1117 & 0.0535 & 0.0530 & 0.0595 & 0.0535\\
			& & 1000 & 1.0000 & 0.1066 & 0.0550 & 0.0570 & 0.0521 & 0.0525\\
			\cline{2-9}
			& \multirow{4}{*}{1.0}
			& 100  & 1.0000 & 0.4335 & 0.0726 & 0.0676 & 0.0605 & 0.0485\\
			& & 250  & 1.0000 & 0.3552 & 0.0690 & 0.0655 & 0.0620 & 0.0585\\
			& & 500  & 1.0000 & 0.3161 & 0.0556 & 0.0565 & 0.0575 & 0.0560\\
			& & 1000 & 1.0000 & 0.3043 & 0.0625 & 0.0615 & 0.0670 & 0.0660\\
			\cline{2-9}
			& \multirow{4}{*}{2.0}
			& 100  & 1.0000 & 0.9343 & 0.1313 & 0.1086 & 0.1156 & 0.0860\\
			& & 250  & 1.0000 & 0.8813 & 0.0960 & 0.0856 & 0.0960 & 0.0770\\
			& & 500  & 1.0000 & 0.8322 & 0.0925 & 0.0845 & 0.0960 & 0.0950\\
			& & 1000 & 1.0000 & 0.7895 & 0.0791 & 0.0751 & 0.0895 & 0.0850\\
			\hline
			\multirow{12}{*}{$w_2=(2,10)$}
			& \multirow{4}{*}{0.5}
			& 100  & 0.9845 & 0.0870 & 0.0625 & 0.0625 & 0.0640 & 0.0605\\
			& & 250  & 0.9945 & 0.0812 & 0.0610 & 0.0565 & 0.0590 & 0.0545\\
			& & 500  & 0.9995 & 0.0565 & 0.0495 & 0.0465 & 0.0480 & 0.0435\\
			& & 1000 & 1.0000 & 0.0580 & 0.0440 & 0.0475 & 0.0505 & 0.0500\\
			\cline{2-9}
			& \multirow{4}{*}{1.0}
			& 100  & 1.0000 & 0.1853 & 0.0620 & 0.0631 & 0.0595 & 0.0505\\
			& & 250  & 1.0000 & 0.1103 & 0.0625 & 0.0640 & 0.0675 & 0.0530\\
			& & 500  & 1.0000 & 0.1031 & 0.0620 & 0.0615 & 0.0665 & 0.0605\\
			& & 1000 & 1.0000 & 0.0796 & 0.0501 & 0.0465 & 0.0545 & 0.0535\\
			\cline{2-9}
			& \multirow{4}{*}{2.0}
			& 100  & 1.0000 & 0.7752 & 0.1045 & 0.1026 & 0.1107 & 0.0815\\
			& & 250  & 1.0000 & 0.3600 & 0.0770 & 0.0885 & 0.1055 & 0.0795\\
			& & 500  & 1.0000 & 0.2497 & 0.0690 & 0.0735 & 0.0905 & 0.0915\\
			& & 1000 & 1.0000 & 0.1740 & 0.0605 & 0.0670 & 0.0850 & 0.0865\\
			\hline
	\end{tabular}}
\end{table}

\begin{table}[H]\small
	\centering
	\caption{Empirical size of the service-rate $\mu$ Wald-type test
		under local contamination at $w_1=(20,1)$ and $w_2=(2,10)$.}
	\label{tab:service_contamination}
	\resizebox{\textwidth}{!}{
		\begin{tabular}{|c|c|c|rrrrrr|}
			\hline
			$w$ & $\epsilon$ & $n$ & $\alpha=0$ & $\alpha=0.1$
			& $\alpha=0.2$ & $\alpha=0.3$ & $\alpha=0.5$ & $\alpha=1.0$\\
			\hline
			\multirow{12}{*}{$w_1=(20,1)$}
			& \multirow{4}{*}{0.5}
			& 100  & 0.1860 & 0.0581 & 0.0631 & 0.0686 & 0.0786 & 0.0765\\
			& & 250  & 0.1740 & 0.0591 & 0.0657 & 0.0700 & 0.0775 & 0.0765\\
			& & 500  & 0.1910 & 0.0664 & 0.0705 & 0.0715 & 0.0800 & 0.0775\\
			& & 1000 & 0.1735 & 0.0510 & 0.0545 & 0.0595 & 0.0681 & 0.0650\\
			\cline{2-9}
			& \multirow{4}{*}{1.0}
			& 100  & 0.5030 & 0.0813 & 0.0941 & 0.1191 & 0.1446 & 0.1550\\
			& & 250  & 0.4940 & 0.0626 & 0.0760 & 0.0910 & 0.1181 & 0.1230\\
			& & 500  & 0.5155 & 0.0698 & 0.0746 & 0.0930 & 0.1180 & 0.1155\\
			& & 1000 & 0.5035 & 0.0705 & 0.0755 & 0.0870 & 0.1120 & 0.1170\\
			\cline{2-9}
			& \multirow{4}{*}{2.0}
			& 100  & 0.9625 & 0.3882 & 0.2029 & 0.2896 & 0.4022 & 0.4010\\
			& & 250  & 0.9575 & 0.1517 & 0.1565 & 0.2327 & 0.3287 & 0.3235\\
			& & 500  & 0.9685 & 0.1292 & 0.1391 & 0.2015 & 0.2890 & 0.2990\\
			& & 1000 & 0.9650 & 0.1013 & 0.1136 & 0.1767 & 0.2575 & 0.2665\\
			\hline
			\multirow{12}{*}{$w_2=(2,10)$}
			& \multirow{4}{*}{0.5}
			& 100  & 0.9905 & 0.1146 & 0.0605 & 0.0675 & 0.0800 & 0.0870\\
			& & 250  & 0.9970 & 0.0942 & 0.0675 & 0.0705 & 0.0765 & 0.0800\\
			& & 500  & 1.0000 & 0.0735 & 0.0525 & 0.0590 & 0.0695 & 0.0715\\
			& & 1000 & 1.0000 & 0.0730 & 0.0510 & 0.0580 & 0.0680 & 0.0700\\
			\cline{2-9}
			& \multirow{4}{*}{1.0}
			& 100  & 1.0000 & 0.2814 & 0.0940 & 0.1202 & 0.1556 & 0.1621\\
			& & 250  & 1.0000 & 0.1920 & 0.0900 & 0.1041 & 0.1355 & 0.1375\\
			& & 500  & 1.0000 & 0.1431 & 0.0765 & 0.0925 & 0.1190 & 0.1231\\
			& & 1000 & 1.0000 & 0.1406 & 0.0706 & 0.0890 & 0.1130 & 0.1126\\
			\cline{2-9}
			& \multirow{4}{*}{2.0}
			& 100  & 1.0000 & 0.8424 & 0.2060 & 0.2861 & 0.3966 & 0.3925\\
			& & 250  & 1.0000 & 0.5613 & 0.1560 & 0.2186 & 0.3055 & 0.3110\\
			& & 500  & 1.0000 & 0.4660 & 0.1395 & 0.1925 & 0.2860 & 0.2890\\
			& & 1000 & 1.0000 & 0.3905 & 0.1220 & 0.1876 & 0.2806 & 0.2870\\
			\hline
	\end{tabular}}
\end{table}



\noindent The simulation results demonstrate substantial size distortions of the MLE-based Wald tests $\alpha=0$ under local contamination. In contrast, the MDPDE-based Wald tests with positive tuning parameters considerably reduce these distortions, often bringing the empirical sizes closer to the nominal level of $0.05$. These findings are consistent with the general robustness properties of density power divergence methods discussed by Basu et al. \cite{basu1998robust}.

\paragraph{Contamination at $w=(20,1)$:}

For the arrival-rate test, $\alpha=0.2$ and $\alpha=0.3$ generally provide better size control than the other tuning parameter values. For example, when $\epsilon=2$ and $n=1000$, the empirical size is reduced from $1.0000$ for the MLE-based test to $0.0751$ for $\alpha=0.3$. For the service-rate test, $\alpha=0.1$ performs particularly well. When $\epsilon=2$ and $n=1000$, the empirical size decreases from $0.9650$ to $0.1013$.

\paragraph{Contamination at $w=(2,10)$:}

For both the arrival-rate and service-rate tests, $\alpha=0.2$ generally provides the best size control among the considered positive tuning parameters. For example, when $\epsilon=2$ and $n=1000$, the empirical sizes decrease from $1.0000$ to $0.0605$ for the arrival-rate test and from $1.0000$ to $0.1220$ for the service-rate test.

\paragraph{Effect of the tuning parameter:}

The results indicate that the choice of $\alpha$ plays an important role in controlling size distortion. Moderate tuning parameter values, particularly $\alpha=0.1$ and $\alpha=0.2$, provide good performance in several configurations, while $\alpha=0.3$ is also effective for the arrival-rate test under contamination at $w=(20,1)$. However, increasing $\alpha$ does not necessarily improve size control monotonically. This behaviour highlights the dependence of the test performance on the contamination location, contamination magnitude and parameter being tested. It also illustrates the robustness-efficiency trade-off associated with density power divergence methods \cite{basu1998robust}.

\paragraph{Overall assessment:}

Overall, the simulation results provide numerical evidence that appropriately tuned MDPDE-based Wald tests are substantially more robust than their MLE-based counterparts under the considered local contamination schemes. The preferred tuning parameter depends on the type of contamination and the parameter under investigation. The results therefore suggest that moderate positive values of $\alpha$, particularly $\alpha=0.1$ or $0.2$, offer a useful balance for the considered testing problems.

\paragraph{Monte Carlo uncertainty:}

Since the simulation study is based on $B=2000$ Monte Carlo replications, the Monte Carlo standard error (MCSE) of an empirical rejection proportion $\widehat p$ is estimated by
$$
\sqrt{\frac{\widehat p(1-\widehat p)}{B}}.
$$

\noindent This expression follows from the binomial variance of an empirical rejection proportion; see Koehler et al. \cite{koehler2009assessment} for a discussion of Monte Carlo error in simulation studies. At the nominal significance level $\gamma=0.05$, the corresponding MCSE is approximately

$$
\sqrt{\frac{0.05(1-0.05)}{2000}}
\approx 0.00487.
$$

Therefore, small differences between empirical rejection proportions should be interpreted with caution, as they may partly reflect Monte Carlo variability rather than genuine differences in test performance.

\section{Managerial Implications}
The proposed robust estimation and Wald-type testing procedures have potential applications in hospital service systems, particularly in blood-collection units with a single collection counter. Patient arrivals and blood-collection times directly affect waiting times, service capacity, and staffing requirements, as discussed by Toomukuntla et al. \cite{toomukuntla2023assessment}. Previous studies have also employed queueing models to analyse waiting times and improve the operation of blood-collection facilities; see van Brummelen et al. \cite{van2015waiting} and Chen et al. \cite{chen2022evaluating}. Similarly, queueing theory has been applied to investigate patient arrival and service rates in hospital outpatient departments by Cho et al. \cite{cho2017application}.

Consider a hospital blood-collection unit where patients arrive according to a Poisson process and are served by a single technician on a first-come, first-served (FCFS) basis. Let $\lambda$ denote the patient arrival rate and $\mu$ denote the technician's service rate. For the $i$th patient, let $S_i$ represent the blood-collection time and $X_i$ denote the number of additional patients arriving during that service period. Under the assumed $M/M/1$ model, the observations $(X_i,S_i)$ follow the joint distribution considered in this study. Estimating these parameters accurately helps hospital administrators assess patient demand, service capacity, and the potential for congestion.
For illustrative purposes, suppose that the hospital specifies a target arrival rate of $\lambda_0=2$ patients per hour and a required service rate of $\mu_0=3$ patients per hour. These values are hypothetical operational benchmarks rather than estimates obtained from actual hospital data. The proposed MDPDE-based Wald-type tests can be used to examine whether the observed arrival and service rates differ significantly from these benchmarks. Accordingly, the hypotheses are formulated as

$$
H_{0}:\lambda=\lambda_0
\quad\text{versus}\quad
H_{1}:\lambda\neq\lambda_0,
$$
and
$$
H_{0}:\mu=\mu_0
\quad\text{versus}\quad
H_{1}:\mu\neq\mu_0.
$$

\noindent At the $5\%$ significance level, the corresponding null hypotheses are rejected when the calculated Wald statistics exceed the critical value $\chi^2_{1,0.95}=3.8415$. Otherwise, there is insufficient statistical evidence to conclude that the corresponding operational rate differs from its benchmark. If the arrival-rate hypothesis is rejected and the estimated arrival rate exceeds $\lambda_0$, the hospital administration may consider revising appointment schedules, introducing staggered patient arrivals, or increasing collection capacity. Conversely, if the estimated arrival rate is below the benchmark, the administration may reconsider staffing allocation and resource utilisation. Similarly, rejection of the service-rate hypothesis requires examining the estimated service rate. If $\widehat{\mu}_{\alpha}<\mu_0$, possible measures include providing additional staff training, improving collection equipment, or reviewing the collection procedure. If $\widehat{\mu}_{\alpha}>\mu_0$, the hospital may be able to accommodate patient demand more efficiently.

The numerical findings provide further motivation for adopting the proposed robust procedures in such operational settings. Under the correctly specified model, the simulation results generally indicate reasonable control of the nominal significance level. The experiments under contiguous alternatives further illustrate the ability of the proposed tests to detect departures from the specified operational benchmarks. More importantly, the local-contamination experiments demonstrate that MLE-based Wald tests can exhibit substantial size distortions in the presence of atypical observations. In contrast, MDPDE-based tests with positive tuning parameters considerably reduce these distortions in several investigated configurations. For example, under contamination at $w=(2,10)$, with $\epsilon=0.5$ and $n=1000$, the empirical size of the service-rate test decreases from $1.0000$ for the MLE-based test to $0.0510$ for the MDPDE-based test with $\alpha=0.2$. This result illustrates how robust testing can reduce the risk of falsely identifying a change in the service rate because of unusual observations. Such protection is important in hospital operations, where atypical collection durations or unusual patient-arrival patterns may otherwise lead to inappropriate staffing or capacity decisions. Furthermore, the estimated traffic intensity,

$$
\widehat{\rho}_{\alpha}
=
\frac{\widehat{\lambda}_{\alpha}}
{\widehat{\mu}_{\alpha}},
$$

\noindent provides an additional measure of the balance between patient demand and service capacity. In an $M/M/1$ system, values of $\rho$ approaching one indicate increasing congestion and potentially longer patient waiting times, whereas a lower value indicates greater service capacity relative to patient demand. Thus, the proposed methodology can help hospital administrators assess operational performance, identify possible capacity constraints, and make informed decisions in the presence of unusual observations. These managerial implications illustrate the potential usefulness of the proposed statistical framework, subject to the suitability of the assumed $M/M/1$ model for the actual hospital service system.

\section{ Concluding remarks}

This paper develops a robust estimation and hypothesis-testing framework for the $M/M/1$ queueing model based on the minimum density power divergence estimator (MDPDE). The asymptotic properties of the proposed estimator are established and Wald-type tests are developed for the arrival rate, service rate and traffic intensity. The corresponding asymptotic distributions are derived under the null hypothesis and contiguous alternatives. Furthermore, the robustness properties of the MDPDE and the associated Wald-type test statistics are investigated through influence-function analysis. In particular, the influence functions of the estimators and test statistics, together with the level and power influence functions, are derived and examined.

\noindent The numerical studies evaluate the proposed methods under both uncontaminated and contaminated settings. Under the uncontaminated model, the MLE and MDPDE provide estimates with small biases, while the variability generally increases with the tuning parameter $\alpha$. The empirical sizes of the Wald-type tests are generally close to the nominal significance level, particularly for moderate and large sample sizes. The empirical power increases with the magnitude of the contiguous alternatives, while larger values of $\alpha$ generally involve some loss of power. Under contamination, the MDPDE provides more reliable estimation than the MLE for suitable choices of the tuning parameter. Similarly, the local-contamination experiments show that MLE-based Wald tests can exhibit substantial size distortions, whereas MDPDE-based tests considerably reduce these distortions in several investigated configurations. However, the extent of improvement depends on the contamination location, contamination magnitude and choice of $\alpha$. These findings illustrate the trade-off between statistical efficiency and robustness, which is a well-established property of density power divergence methods (see Basu et al. \cite{basu1998robust}; Ghosh and Basu \cite{ghosh2015robust}). They also complement the general robustness analysis of MDPDE-based Wald-type tests discussed by Basu et al. \cite{basu2016generalized,basu2018robust}.

\noindent From a practical perspective, the proposed methodology has potential applications in single-server service systems, including hospital blood-collection units, cloud computing platforms and online service systems. The proposed estimation and testing procedures can help service providers assess arrival rates, service capacity and potential congestion. In particular, the estimated traffic intensity provides information about the balance between demand and service capacity, while robust hypothesis testing can help identify changes in operational rates without being excessively influenced by atypical observations. These features may support resource allocation, staffing decisions and service-capacity planning.

\noindent Overall, this study extends robust statistical inference to the $M/M/1$ queueing model by integrating MDPDE-based estimation, Wald-type hypothesis testing and influence-function analysis. The theoretical and numerical findings demonstrate the potential advantages of robust inference when queueing data contain atypical observations. Future research may extend the proposed framework to more general queueing models, such as $M/G/1$, $M^X/G/1$, and bulk-service queueing systems. Further extensions could also investigate dependent observations, alternative contamination structures, and applications using real-world service-system data.

\vspace{0.5cm}

\noindent \textbf{Acknowledgement:} The author gratefully acknowledges the Indian Institute of Science Education and Research (IISER) Mohali, Punjab, India, for providing the opportunity and financial support to carry out this research. The author is sincerely grateful to Dr. Neeraja Sahasrabudhe, postdoctoral mentor at IISER Mohali, for her valuable encouragement and support.

\bibliography{References}

\end{document}